\documentclass[a4paper, 12pt, reqno]{amsart}
\usepackage{amsmath,amsthm,amssymb,latexsym,mathrsfs,stmaryrd,color,mathtools, tikz-cd}
\usepackage[all]{xy}
\usepackage{url}
\usepackage[a4paper, margin=1.2in]{geometry}
\usepackage{enumerate}
\usepackage[utf8]{inputenc}
\usepackage[T1]{fontenc}

\usepackage{relsize}
\usepackage[bbgreekl]{mathbbol}
\usepackage{amsfonts}

\DeclareSymbolFontAlphabet{\mathbb}{AMSb}
\DeclareSymbolFontAlphabet{\mathbbl}{bbold}

\usepackage{enumitem}
\usepackage[colorlinks=true, hyperindex, linkcolor=magenta, pagebackref=false, citecolor=cyan, pdfpagelabels]{hyperref}
\usepackage[capitalize]{cleveref}
\setlist[enumerate]{itemsep=2pt,parsep=2pt,before={\parskip=2pt}}

\newcommand{\cosimp}[3]{\xymatrix@1{#1 \ar@<.4ex>[r] \ar@<-.4ex>[r] & {\ }#2 \ar@<0.8ex>[r] \ar[r] \ar@<-.8ex>[r] & {\ } #3 \ar@<1.2ex>[r] \ar@<.4ex>[r] \ar@<-.4ex>[r] \ar@<-1.2ex>[r] & \cdots }}

\newcommand{\adjunction}[4]{\xymatrix@1{#1{\ } \ar@<0.3ex>[r]^{ {\scriptstyle #2}} & {\ } #3 \ar@<0.3ex>[l]^{ {\scriptstyle #4}}}}

\numberwithin{equation}{section}

\DeclareMathOperator{\crys}{crys}

\DeclareMathOperator{\Hom}{Hom}

\DeclareMathOperator{\Fil}{Fil}

\DeclareMathOperator{\GL}{GL}

\DeclareMathOperator{\rig}{rig}

\DeclareMathOperator{\Rep}{Rep}

\DeclareMathOperator{\unr}{unr}

\DeclareMathOperator{\diag}{diag}

\DeclareMathOperator{\Gal}{Gal}
\DeclareMathOperator{\gr}{gr}
\DeclareMathOperator{\Ext}{Ext}

\DeclareMathOperator{\op}{op}

\DeclareMathOperator{\Sh}{Sh}

\DeclareMathOperator{\an}{an}

\DeclareMathOperator{\la}{la}
\DeclareMathOperator{\sm}{sm}

\DeclareMathOperator{\sep}{sep}
\DeclareMathOperator{\pr}{pr}
\DeclareMathOperator{\Vect}{Vect}
\DeclareMathOperator{\fs}{fs}
\DeclareMathOperator{\ebd}{ebd}
\DeclareMathOperator{\pro}{pro}
\DeclareMathOperator{\Ind}{Ind}
\DeclareMathOperator{\lalg}{lalg}
\DeclareMathOperator{\alg}{alg}
\DeclareMathOperator{\lp}{lp}

\newtheorem{theorem}{Theorem}[section]
\newtheorem*{theorem*}{Theorem}
\newtheorem*{definition*}{Definition}
\newtheorem{proposition}[theorem]{Proposition}
\newtheorem{lemma}[theorem]{Lemma}
\newtheorem{corollary}[theorem]{Corollary}

\theoremstyle{definition}
\newtheorem{definition}[theorem]{Definition}

\newtheorem{remark}[theorem]{Remark}

\newtheorem{example}[theorem]{Example}

\newtheorem{assumption}[theorem]{Assumption}

\crefname{assumption}{assumption}{assumptions}
\crefname{construction}{construction}{constructions}

\title[A partial adjunction for $(\varphi, \Gamma)$-modules]{A partial adjunction for $(\varphi, \Gamma)$-modules}
\author{Kensuke Aoki}
\address{Tohoku University%Department of Mathematics, Faculty of Science, Kyoto University, Kyoto, 606-8502, Japan
}
\email{kensuke.aoki.a1@tohoku.ac.jp}

\begin{document}

\begin{abstract} 
%Locally analytic $p$-adic Langlands program studies relations between $p$-adic Galois representations and locally analytic representations of $p$-adic Lie groups.
%Locally analytic representations $\Pi(\rho)^{\mathrm{la}}$ of $\mathrm{GL}_n (K)$ are associated with $n$-dimensional $p$-adic representations $\rho$ of the absolute Galois group $\mathrm{Gal}_K$ of a $p$-adic field $K$ by global constructions.
%If $\rho$ is regular crystalline and $\varphi$-generic, their subrepresentations $\Pi(\rho)^{\mathrm{fs}}$, which consist of Orlik--Strauch representations as their Jordan--H\"older factors, were constructed by Breuil--Herzig.
%More recently, new finite slope components of locally algebraic representations have been discovered in $\Pi(\rho)^{\mathrm{la}}$ when $n \geq 3$, which recover the $p$-adic Hodge-theoretic data of $\rho$ in many cases for $K = \mathbb{Q}_p$.
We show some new cases of representability results for images of functors which send locally analytic representations to presheaves on generalized $(\varphi, \Gamma)$-modules defined by Breuil--Ding.
We also show that obtained generalized $(\varphi, \Gamma)$-modules over the integral Robba ring from a very strongly admissible locally analytic representation $\pi$ functorially recover the datum of locally analytic extension classes between components in $\pi$. 
The datum is related to information of an irreducible regular crystalline $\varphi$-generic noncritical representation $\rho$ of the absolute Galois group $\Gal_{\mathbb{Q}_p}$ of the $p$-adic field $\mathbb{Q}_p$ when $\pi = \Pi(\rho)^{\mathrm{la}}$, which is a globally constructed object and considered to be a corresponding locally analytic representation to the $p$-adic Galois representation $\rho$. 
\end{abstract}

\maketitle

\tableofcontents

\maketitle

\section{Introduction}

%Bre15bの結果の部分的な一般化を行う。
%locally analytic caseではpsigammaからphiへのactionのextensionの議論により非自明である。
%integral Robba上で見ないとsplitして上手くいかないこと。
%完璧なfunctorialityのためにはやはりさらなるcomponentの寄与が必要そうであること。

%p-adic Langlandsの概要
%global construction, \rho, D
%BH19, BD25の結果を簡単に解説

%\cite[3.4.3]{BD25}は実質的にnoncriticalな場合についてのものであることに注意。

Let $p$ be a prime and $E/\mathbb{Q}_p$ be a finite extension. 

\subsection{Background}
Let $G$ be a unitary group over a totally real number field $F^+$ associated with a CM extension $F/F^+$ such that $G(F^+ \otimes_{\mathbb{Q}} \mathbb{R})$ is compact. 
Fix a sufficiently small open compact subgroup $U^p \subset G(\mathbb{A}_{F^+}^{\infty, p})$. 
For an associated tower of compact unitary Shimura varieties $(\Sh_{U_p U^p})_{U_p}$ of $U^p$-level, we consider the following Banach space 
\[
\widehat{S}(U^p, E) \coloneqq \{ f \colon G(F^+) \backslash G(\mathbb{A}_{F^+}^{\infty})/U^p \to E \ | \ f \ \text{is continuous} \}. 
\]
We may associate any absolutely irreducible automorphic Galois representation $r \colon \Gal(\overline{F}/F) \to \GL_n (E)$ with a closed $G(F^+ \otimes_{\mathbb{Q}} \mathbb{R})$-invariant subspace $\widehat{S}(U^p, E)[\mathfrak{m}_r]$. 
Fix a place $\widetilde{\wp}$ of $F$ over $p$ and assume that each place of $F^+$ over $p$ split in $F$. 
For the $p$-adic Galois representation 
\[
\rho \coloneqq r_{\widetilde{\wp}} = r|_{\Gal(\overline{F}_{\widetilde{\wp}}/F_{\widetilde{\wp}})} \colon \Gal(\overline{F}_{\widetilde{\wp}}/F_{\widetilde{\wp}}) \to \GL_n (E), 
\]
it has been expected that the subspace of locally analytic vectors $\Pi(\rho)^{\la} \coloneqq \widehat{S}(U^p, E)^{\la} [\mathfrak{m}_r] \subset \widehat{S}(U^p, E)[\mathfrak{m}_r]$ as a representation of $\GL_n (F_{\widetilde{\wp}})$ reflects the $p$-adic Hodge-theoretic information about $\rho$. 
In fact, in the case of $\GL_2 (\mathbb{Q}_p)$, the corresponding assertion is the locally analytic $\Ext^1$-conjecture \cite[Conjecture 1.1]{Bre19} for $\GL_2 (\mathbb{Q}_p)$. 
This is proved (for the first locally analytic completed cohomology of modular curve) in \cite[Th\'eor\`eme 5.4.2]{BD19} for de Rham trianguline case and in \cite{Din23} for de Rham non-trianguline case, combining with the results of (locally analytic) $p$-adic Langlands correspondence for $\GL_2 (\mathbb{Q}_p)$ \cite{Col10}, \cite{Pas13}, \cite{CDP14}, \cite{CD13}, \cite{Col18}, etc., and those of local-global compatibility \cite{Eme11}, \cite{CEG+16}. 

Suppose that $F_{\widetilde{\wp}} = \mathbb{Q}_p$ and that $\rho$ is Hodge--Tate regular, crystalline, and $\varphi$-generic. 
We also assume some conditions as for global settings (Assumption \ref{asm_TW}). 
Breuil--Herzig \cite{BH19} has constructed from $\rho$ a finite length admissible locally analytic representation $\Pi(\rho)^{\fs}$ of $\GL_n (\mathbb{Q}_p)$, whose Jordan--H\"older factors are Orlik--Strauch representations. 
Let $D \coloneqq D_{\rig} (\rho)$ be the attached $(\varphi, \Gamma)$-module over the Robba ring by Fontaine equivalence. Let $\pi^{\lalg} (D)$ be the corresponding locally algebraic representation to $D$ (Definition \ref{def_OS_subquot}). 
Then \cite[Theorem 5.3.3]{BHS17} and \cite[Corollary 5.16]{BH19} have shown the existence of injective continuous $\GL_n (\mathbb{Q}_p) \times \Gal(\overline{\mathbb{Q}}_p/\mathbb{Q}_p)$-equivariant morphism 
\begin{equation}
\label{eq_intro_BH19_embedding}
(\Pi(\rho)^{\fs} \otimes \varepsilon^{n-1})^{\oplus m} \hookrightarrow \Pi(\rho)^{\la}, 
\end{equation}
where $m$ is a positive integer and $\varepsilon$ is the $p$-adic cyclotomic character. 
By construction, $\Pi(\rho)^{\fs}$ has the following closed subrepresentation 
\[
%\label{eq_intro_sec_layer_inclusion}
\pi_R (D) \coloneqq \left( \pi^{\lalg}(D) \ - \ \bigoplus_I C(I, \lambda) \right) \subset \Pi(\rho)^{\la}, 
\]
which is a locally analytic extension of the direct sum of Orlik--Strauch representations $C(I, \lambda)$ (Definition \ref{def_OS_subquot}) associated with subset $I \subset \{ \varphi_0, \ldots, \varphi_{n-1} \}$ of the set of Frobenius eigenvalues on $D_{\crys} (\rho)$ such that $1 \leq |I| \leq n-1$. 

More recently, new locally algebraic subquotients isomorphic to $\pi^{\lalg} (D)$ of $\Pi(\rho)^{\la}$ not belonging to $\Pi(\rho)^{\fs}$ has been discovered by Hellmann--Hernandez--Schraen \cite{HHS24}, Ding \cite{Din24a} in the case $n = 3$ and by Ding \cite{Din24c}, Breuil--Ding \cite{BD25} in the case $n \geq 3$. 
The result of Breuil--Ding shows that under a milder condition of $\rho$ than noncriticality, there exists a continuous $\GL_n (\mathbb{Q}_p) \times \Gal_{\mathbb{Q}_p}$-equivariant injective morphism 
\[
%\label{eq_BD25_main_thm}
\pi(D)^{\oplus m} \otimes \varepsilon^{n-1} \coloneqq \left( \pi^{\lalg} (D) - \bigoplus_I C(I, \lambda) - \pi^{\lalg}(D)^{\oplus \left( 2^n - 1- \frac{n(n+1)}{2}\right)} \right)^{\oplus m} \otimes \varepsilon^{n-1} \hookrightarrow \Pi(\rho)^{\la}, 
\]
where $m$ is the one in (\ref{eq_intro_BH19_embedding}). 

\subsection{Main results}
We introduce the main results in this paper. 
While the most crucial result is Theorem \ref{thm_intro_partial_adjunction}, for contextual reasons, we will present preliminary theorems first. 
In this paper, we will functorially attach $\pi(D)$ to generalized $(\varphi, \Gamma)$-modules and show that they can functorially recover $\pi(D)$. 
%まずはmain theoremのために$D_{\alpha_i}^+$から重点的に説明する。

For this, we use the functors $F_{\alpha_i}$ defined in \cite{BD19}, which is a locally analytic version of the one for smooth representations with torsion coefficients \cite{Bre15b} that may be considered a generalization of functors of Colmez for $\GL_2 (\mathbb{Q}_p)$ \cite{Col10}. 
Let $B, B^- \subset \GL_n$ be the standard and the opposite Borel subgroups and $\alpha_i \coloneqq e_i - e_{i+1}$ be the set of simple roots for each integer $i \in [1, n-1]$ and the standard basis $\{ e_1, \ldots, e_n \}$ of the character group $X^{\ast} (T)$ of the standard maximal split torus $T \subset B$. 
Breuil--Ding \cite{BD19} has defined functors $F_{\alpha_i}$ from the category of locally analytic representations $\pi$ of $B(\mathbb{Q}_p)$ to a category 
%of presheaves on generalized $(\varphi, \Gamma)$-modules 
$F(\varphi, \Gamma) = F(\varphi, \Gamma)_{\infty}$. 
We will consider its variants $F(\varphi, \Gamma)_m$ for $m \in \{ + \} \cup \mathbb{Z}_{\geq 1} \cup \{ \infty \}$. 
Here $F(\varphi, \Gamma)_m$ is the category of functors from the categories of generalized $(\varphi, \Gamma)$-modules to the category of vector spaces over an extension of the field $E$ (with some actions). 
An object $\mathcal{M}$ in $F(\varphi, \Gamma)_m$ is said to be \emph{representable} (resp.\ \emph{pro-representable}) if there is a generalized $(\varphi, \Gamma)$-module (resp.\ pro-object in the pro-category of generalized $(\varphi, \Gamma)$-modules) $D$ which is defined over $E$ and represents $\mathcal{M}$. 

Constructions of $F_{\alpha_i} (\pi)$ goes through attached \emph{Fr\'echet $(\psi, \Gamma)$-modules} $M_{\alpha_i} (\pi)$ (Definition \ref{def_Fpsigamma}, Definition \ref{def_functors_Falpha}). 
Let $\mathcal{R}_E^+ = \mathcal{R}^{[0, 1)}$ be the integral Robba ring and $\mathcal{R}_E^r = \mathcal{R}^{[p^{-1/r}, 1)}$ for $r \in \mathbb{Q}_{> p-1}$. They are subrings of the Robba ring $\mathcal{R}_E \coloneqq \varinjlim \mathcal{R}_E^r$. 
Let $R$ be the ring $\mathcal{R}_E^+$ or $\mathcal{R}_E^r$. 
For Fr\'echet $(\psi, \Gamma)$-modules $M$ over $R$, we may define \emph{(pro-)representability} of $M$ by (pro-)generalized $(\varphi, \Gamma)$-modules (Definition \ref{def_Fpsigamma_prorep}). 
A first goal is to show the pro-representability of Fr\'echet $(\psi, \Gamma)$-modules. 

\begin{theorem}[Theorem \ref{thm_Fpsigamma_prorep}]
\label{thm_intro_Fpsigamma_prorep}
%pro-representability of Fr\'echet psigamma over \mathcal{R}^+
%Robbaはcoherentなのでcompact object (f.g. obj.)がextensionで保たれる。
Any Fr\'echet $(\psi, \Gamma)$-module $M$ over $R$ is pro-representable. 
\end{theorem}

To show Theorem \ref{thm_intro_Fpsigamma_prorep}, we introduce \emph{embeddable Fr\'echet $(\psi, \Gamma)$-modules} (Definition \ref{def_embpsigamma}) and their \emph{$\varphi$-envelops} (Definition \ref{def_embpsigamma_phienv}), and examine the properties in detail in Section \ref{subsec_prorep_Fpsigamma}. 

%Then the pro-representability of $F_{\alpha_i} (\pi(D))$ follows from Theorem \ref{thm_intro_Fpsigamma_prorep}. 
%Let $D_{\alpha_i} (\pi)$ denote the pro-representing pro-object of generalized $(\varphi, \Gamma)$-modules of $F_{\alpha_i} (\pi)$. 

%For a subset $I \subset \{ \varphi_0, \ldots,\varphi_{n-1} \}$ of , l
%$I$は前に少し説明したのでよさそうか。
Let $\overline{D}(\alpha_i, \lambda)$, $D(I, \lambda)$, $D(\alpha, \lambda)$ be generalized $(\varphi, \Gamma)$-modules as defined before Proposition \ref{prop_ext_BDPS1_compare}. 
We have the following theorem as for representability of $F_{\alpha_i} (\pi(D))$ obtained from Theorem \ref{thm_intro_Fpsigamma_prorep} and a result of $F_{\alpha_i}$ of Emerton inductions (Theorem \ref{thm_intro_Emeindcharext_representable}). 

%partial adjunctionの前にこちらを持ってきた方がわかりやすそう。
\begin{theorem}[Theorem \ref{thm_Dalphai_piD} (1)]
\label{thm_intro_Dalphai_piD}
Suppose that $\rho$ is noncritical. 
Then $F_{\alpha_i} (\pi(D))$ is representable by an extension of genuine generalized $(\varphi, \Gamma)$-modules of the form 
\[
%\label{eq_intro_Dalphai_piD}
%((\mathcal{R}_E (\delta_{\alpha_i}) / t^{1 + \langle \lambda, \alpha_i^{\vee} \rangle})^{\oplus \left( 2^n - 1 - \frac{n(n+1)}{2} \right)} \ - \ \mathcal{R}_E (\delta_{\alpha_i})). 
D_{\alpha_i} (\pi(D)) \coloneqq \left( \overline{D}(\alpha_i, \lambda)^{\oplus \left( 2^n - 1 - \frac{n(n+1)}{2} \right)} \ - \ D(\alpha_i, \lambda) \ - \ \overline{D}(\alpha_i, \lambda) \right). 
\]
%\item Fix an additive character $\eta \colon \mathbb{Q}_p \to E_{\infty}^{\ast}$. For each positive integer $1 \leq i \leq n-1$ and $m \geq 1$, there exist surjective morphisms of objects in $\pro$-$\Phi\Gamma_{E_m}$
%\[
%D_{\alpha_i, m} (\Pi(\rho)^{\la}) \twoheadrightarrow D_{\alpha_i, m} (\pi(D)) \twoheadrightarrow D_{\alpha_i} (\pi(D)) \widehat{\otimes}_E E_m = D_{\alpha_i} (\pi(D)) \otimes_E E_m. 
%\widehatでなくても成立。
%D_{\alpha_i, m} (\Pi(\rho)^{\la}) \twoheadrightarrow D_{\alpha_i, m} (\pi(D)) \twoheadrightarrow D_{\alpha_i} (\pi(D)) \otimes_E E_m. 
%\]
\end{theorem}

Now we would like to show that it is possible to reconstruct $\pi(D)$ from its associated generalized $(\varphi, \Gamma)$-modules. 
The idea is motivated by the philosophy of $p$-adic Langlands program. 
However, Theorem \ref{thm_intro_Epsilon_prime} to be explained later says that $D_{\alpha_i} (\pi(D))$ forgets some crucial information for locally analytic extensions in $\pi(D)$ so that it is not able to recover $\pi(D)$. 
Thus, we formulate a main theorem (Theorem \ref{thm_intro_partial_adjunction}) of this paper over the integral Robba ring $\mathcal{R}_E^+ = \mathcal{R}_E \cap E[[X]]$ instead of the Robba ring $\mathcal{R}_E$. 
We also have another advantage of formulating over $\mathcal{R}_E^+$ that employ a more simplified structure than over $\mathcal{R}_E$, because structures over $\mathcal{R}_E^+$ extract only finite slope parts, which concerns with reductions modulo the maximal ideal $(X) \subset \mathcal{R}_E^+$, not infinite slope parts. 
Hence, the formulation over $\mathcal{R}_E^+$ is both suitable and sufficient for showing the main theorem. 

%逆の主張を示すということ。
%It follows that $F_{\alpha_i}^+$ are pro-representable by a pro-generalized $(\varphi, \Gamma)$-module by Theorem \ref{thm_intro_Fpsigamma_prorep}. 
We will define an analog $F_{\alpha_i}^+$ over $\mathcal{R}_E^+$ of $F_{\alpha_i}$ at the beginning of Section \ref{subsec_partial_adjunction}. 
The associated functor $F_{\alpha_i}^+ (\pi)$ with a locally analytic representation $\pi$ of $B(\mathbb{Q}_p)$ is shown to be pro-representable by Theorem \ref{thm_intro_Fpsigamma_prorep}. 
%S-diagramの簡単な説明。
For disjointly reflecting information of a (pro-)generalized $(\varphi, \Gamma)$ module at each simple root $\alpha_i$, we also define \emph{$S$-diagrams} $S[\pi]$ for locally analytic representations $\pi$ of $B(\mathbb{Q}_p)$ to be 
\[
S[\pi] \coloneqq \left[ \vcenter{
\xymatrix{
D_{\alpha_1}^+ (\pi) \ar@{.}[r] \ar[rd] & D_{\alpha_i}^+ (\pi) \ar@{.}[r] \ar[d] & D_{\alpha_{n-1}}^+ (\pi) \ar[ld] \\ 
{} & D_0^+ (\pi) 
}} \right],   
\]
where $D_0^+ (\pi)$ is a common quotient of generalized $(\varphi, \Gamma)$-modules $D_{\alpha_i}^+ (\pi)$ over $\mathcal{R}_E^+$. 
%$D_0^+ (\pi) \coloneqq \bigoplus_{M_{\alpha_i} (\pi), \ i} D_{\alpha_i}^+ (\pi)$ is the pushout. 
Morphisms of $S$-diagrams are naturally defined with commutativity of maps of diagrams. 
Although a goal of the paper is to recover $\pi(D)$ from the associated ($S$-diagram of pro-)generalized $(\varphi, \Gamma)$-modules, it suffices to formulate the main theorem using not the whole $\pi(D)$ but
\[
\pi_{R, s} (D) = \left( \pi^{\lalg}(D) \ - \ \bigoplus_I C(I, \lambda) \ - \ \pi^{\lalg}(D) \right)
\]
corresponding to $s \in \Ext_{\GL_n (\mathbb{Q}_p)}^1 (\pi^{\lalg} (D), \pi_R (D))$ to do that. 
Then the main theorem of this paper is as follows:

\begin{theorem}[{Theorem \ref{thm_partial_adjunction}}]
\label{thm_intro_partial_adjunction}
%折角global settingを導入したため、$\pi = \Pi(\rho)^{\la}$の場合の主張も詳しく書いておく。
Suppose that $\rho$ is noncritical. 
%$\Pi$はvery strongly admissibleである必要がありそう。
%Let $\Pi$ be an object in $\Rep_E^{\la, c} (\GL_n (\mathbb{Q}_p))$ 
Let $\Pi$ be a very strongly admissible locally analytic representation of $\GL_n (\mathbb{Q}_p)$ over $E$. Let 
\[
s \in \Ext_{\GL_n (\mathbb{Q}_p)}^1 (\pi^{\lalg} (D), \pi_R (D))
\]
be a locally analytic extension class and $\pi_{R, s} (D)$ be the corresponding locally analytic extension. 
Assume that there is an injective morphism of locally analytic representations $\iota \colon \pi_R (D) \hookrightarrow \Pi$. 
There exists a surjective morphism of $S$-diagrams $S[\Pi] \to S[\pi_{R, s}(D)]$ which is compatible with the induced map $S[\Pi] \to S[\pi_R (D)]$ from $\iota$ if and only if there exists an injective map of locally analytic representations $\pi_{R, s}(D) \hookrightarrow \Pi$ which is an extension of $\iota$. 
%embeddabilityの仮定のみでも、mod Xによってembeddable objectからそのphi envelopへの埋め込みが同型になるため有効であるという2136あたりの記述の参照先になっているが、この議論がされているかcheck. 
\end{theorem}

Although the finiteness of $D_{\alpha_i}^+ (\pi_R (D))$, $D_{\alpha_i}^+ (\pi_R (D))$ has not been shown, Theorem \ref{thm_intro_partial_adjunction} can also be formulated by using compact objects $\overline{D}_{\alpha_i}^+ (\pi_R (D))$, $\overline{D}_{\alpha_i}^+ (\pi_R (D))$ instead. 
The last half part of the proof of Theorem \ref{thm_intro_partial_adjunction} uses that of \cite[Proposition 4.8]{BH19}. 
We also have the following corollary by Theorem \ref{thm_intro_partial_adjunction} and the result of \cite{BD25}. 

\begin{corollary}[{Corollary \ref{cor_partial_adjunction}}]
\label{cor_intro_partial_adjunction}
Suppose that $\rho$, $\rho'$ are Hodge--Tate regular crystalline, $\varphi$-generic, and noncritical $n$-dimensional representations of $\Gal_{\mathbb{Q}_p}$ as in Section \ref{subsec_global_settings}. 
Let $D \coloneqq D_{\rig} (\rho)$ and $D' \coloneqq D_{\rig} (\rho')$. 
Then there exists a surjective morphism of $S$-diagrams $S[\Pi(\rho)^{\la}] \twoheadrightarrow S[\pi(D')]$ if and only if $\rho \cong \rho'$. 
\end{corollary}

%ここからは$D^+$ではなく$D$を考える。1.2の証明においても必要である。
\subsection{Other main ingredients and fundamental results}
The argument of Section \ref{sec_partial_adjunction} relies largely on the computation of $F_{\alpha_i}$ of some locally analytic representations in Section \ref{sec_representability}. 
We present other key results of the paper in this subsection. 
For a locally analytic character $\delta \colon \mathbb{Q}_p^{\ast} \to E^{\ast}$, let $\mathcal{R}_E (\delta)$ denote the corresponding rank one $(\varphi, \Gamma)$-module. 
Let $I_{B^- (\mathbb{Q}_p)}^{\GL_n (\mathbb{Q}_p)} (-)$ be the Emerton induction functor \cite{Eme06c}. 
In particular, the following proposition which identifies the representing object of $F_{\alpha}$ of some Emerton inductions is necessary for the proof of Theorem \ref{thm_intro_Dalphai_piD}. 

\begin{theorem}[Theorem \ref{thm_Emeindcharext_representable}]
\label{thm_intro_Emeindcharext_representable}
Fix a refinement $\phi = (\varphi_{j_1}, \ldots, \varphi_{j_n})$ of $\{ \varphi_0, \ldots, \varphi_{n-1} \}$ and let $\delta = \delta_{\phi}$ be the locally algebraic character in (\ref{eq_lalg_char_delta}). 
Suppose that $\widetilde{\delta}$ be the universal extension in $\Ext_{T(\mathbb{Q}_p)}^1 (\delta, \delta \otimes_E \Ext_{T(\mathbb{Q}_p)}^1 (\delta, \delta))$. 
%of $\delta$ by $\delta \otimes_E \Ext_{\varphi, \Gamma}^1 (\delta, \delta)$ in .       $ \in \Ext_{T(\mathbb{Q}_p)}^1 (\delta, \delta)$ be an extension. 
The associated functor $F_{\alpha_i} (I_{B^- (\mathbb{Q}_p)}^{\GL_n (\mathbb{Q}_p)} \widetilde{\delta})$ of the Emerton induction $I_{B^- (\mathbb{Q}_p)}^{\GL_n (\mathbb{Q}_p)} \widetilde{\delta}$ is representable by a generalized $(\varphi, \Gamma)$-module, which is a quotient of $\mathcal{R}_E \otimes_E (\widetilde{\delta}^{-1} \circ \lambda_{\alpha_i^{\vee}})$ and is an extension class of generalized $(\varphi, \Gamma)$-modules in 
%\begin{align*}
%&\Ext_{\varphi, \Gamma}^1 (\mathcal{R}_E (\delta_{\alpha_i}), \Ext_{\varphi, \Gamma}^1 (\mathcal{R}_E (\delta_{\alpha_i}), \mathcal{R}_E (\delta_{\alpha_i})) \otimes_E \mathcal{R}_E (\delta_{\alpha_i}) / t^{1 + \langle \lambda, \alpha_i^{\vee} \rangle}) \\ 
%\cong &\Ext_{\varphi, \Gamma}^1 (\mathcal{R}_E (\delta_{\alpha_i}), \Hom(\mathbb{Q}_p^{\ast}, E) \otimes_E \overline{D}(\alpha_i, \lambda)). 
%\end{align*}
\[
\Ext_{\varphi, \Gamma}^1 (\mathcal{R}_E (\delta_{\alpha_i}), \Ext_{\varphi, \Gamma}^1 (\mathcal{R}_E (\delta_{\alpha_i}), \mathcal{R}_E (\delta_{\alpha_i})) \otimes_E \mathcal{R}_E (\delta_{\alpha_i}) / t^{1 + \langle \lambda, \alpha_i^{\vee} \rangle}). 
\]
\end{theorem}

Let $V_I$ be a locally analytic representation of $\GL_n (\mathbb{Q}_p)$ whose isomorphism class is associated with a nontrivial element of $\Ext_{\GL_n (\mathbb{Q}_p)}^1 (C(I, \lambda), \pi^{\lalg}(D))$. 
By Theorem \ref{thm_intro_Emeindcharext_representable}, we may show the following theorem, which can be seen as the opposite analog of \cite[Th\'eor\`eme 5.4.4]{BD19}. 

\begin{theorem}[Corollary \ref{cor_Epsilon_prime}]
\label{thm_intro_Epsilon_prime}
Let $I \subset \{ \varphi_0, \ldots, \varphi_{n-1} \}$ be a subset such that $|I| = i$. 
\begin{enumerate}
\item $D_{\alpha_i}$ induces the following zero map
\[
\mathcal{E}'_I \colon \Ext_{\GL_n (\mathbb{Q}_p)}^1 (\pi^{\lalg}(D), C(I, \lambda)) \twoheadrightarrow \Ext_{\varphi, \Gamma}^1 (D(I, \lambda), \overline{D}(\alpha_i, \lambda)) = 0
\]
\item $D_{\alpha_i}$ induces the following surjective homomorphism
\[
\mathcal{E}'_{\alpha_i} \colon \Ext_{\GL_n (\mathbb{Q}_p)}^1 (\pi^{\lalg}(D), V_I) \twoheadrightarrow \Ext_{\varphi, \Gamma}^1 (\mathcal{R}_E (\delta_{\alpha_i}), \overline{D}(\alpha_i, \lambda)), 
\]
%which passes through a surjective homomorphism 
%\[
%\label{eq_Epsilon_prime_pass}
%\Ext_{\GL_n (\mathbb{Q}_p)}^1 (\pi^{\lalg}(D), V_I) / \Ext_{\GL_n (\mathbb{Q}_p)}^1 (\pi^{\lalg}(D), \pi^{\lalg}(D)) \twoheadrightarrow \Ext_{\varphi, \Gamma}^1 (\mathcal{R}_E (\delta_{\alpha_i}), \overline{D}(\alpha_i, \lambda))
%\]
%which is inserted into the following exact sequence
%間違い。unrなどが消える。
%\begin{multline*}
%0 \to \Hom_{\cont} (\mathbb{Z}_p^{\ast}, E) \to \Ext^1 (\pi^{\lalg}(D), V_I) \\ 
%\xrightarrow{\mathcal{E}'_{\alpha_i}} \Ext^1 (\mathcal{R}_E (\delta_{\alpha_i}), \mathcal{R}_E (\delta_{\alpha_i})) \to 0. 
%\end{multline*}
%where the image of the second map is genera
\end{enumerate}
\end{theorem}

%Let $\overline{\Ext}_{\varphi, \Gamma}^1 (\overline{D}, \overline{D})$ be the $E$-vector space of extension classes of generalized $(\varphi, \Gamma)$-modules which are finite free as a $\mathcal{R}_E / t^{1 + \langle \lambda, \alpha_i^{\vee} \rangle}$-module. 
For a generalized $(\varphi, \Gamma)$-module $\overline{D}$, we may define an $E$-vector subspace $\overline{\Ext}_{\varphi, \Gamma}^1 (\overline{D}, \overline{D}) \subset \Ext_{\varphi, \Gamma}^1 (\overline{D}, \overline{D})$. 
We also show We will also show an analogous result for the case where $|I| \neq j$ in Theorem \ref{thm_intro_Epsilon_prime}. 

\begin{theorem}[Theorem \ref{thm_Epsilon_prime_ineqj}]
\label{thm_intro_Epsilon_prime_ineqj}
Let $1 \leq i, j \leq n-1$ be positive integers such that $i \neq j$ and $I \subset \{ \varphi_0, \ldots, \varphi_{n-1} \}$ be a subset such that $|I| = i$. 
%\item $D_{\alpha_j}$ induces the following zero map
%\[
%\Ext_{\GL_n (\mathbb{Q}_p)}^1 (\pi^{\lalg}(D), C(I, \lambda)) \twoheadrightarrow \Ext_{\varphi, \Gamma}^1 (D(I, \lambda), \overline{D}(\alpha_i, \lambda)) = 0
%\]
%zero mapだった方は縮約が起こるためよくわかっていない。
Then $D_{\alpha_j}$ induces the following surjective homomorphism
\[
\Ext_{\GL_n (\mathbb{Q}_p)}^1 (\pi^{\lalg}(D), V_I) \twoheadrightarrow \overline{\Ext}_{\varphi, \Gamma}^1 (\overline{D}(\alpha_j, \lambda), \overline{D}(\alpha_j, \lambda)). 
\]
\end{theorem}

\subsection{Organization of the paper}

In Section \ref{sec_Falpha_genphigamma}, we recall preliminary constructions. 
In Section \ref{subsec_Robba_genphigamma}, we recall the Robba ring $\mathcal{R}_E = \mathcal{R}_{E, \mathbb{Q}_p}$ for $\mathbb{Q}_p$ with coefficient $E$ and its subrings $\mathcal{R}_E^+$ and $\mathcal{R}_E^r$. 
We also introduce generalized $(\varphi, \Gamma)$-modules over the above rings, which was defined in \cite{Liu07} over the Robba ring $\mathcal{R}_E$. 
%$\mathcal{R}_E$, $\mathcal{R}_E^+$, $\mathcal{R}_E^r$. 
We introduce Fr\'echet $(\varphi, \Gamma)$-modules over $\mathcal{R}_E^+$ or $\mathcal{R}_E^r$ in Section \ref{subsec_Fpsigamma_etc}. In this subsection, we recall functors $M_{\alpha}$ and $F_{\alpha}$ for each simple root $\alpha$, which are defined in \cite{BD19}. 
%For a locally analytic representation $\pi$ of $B(\mathbb{Q}_p)$ of compact type, $M_{\alpha}(\pi)$ is naturally equipped with a structure of a Fr\'echet $(\varphi, \Gamma)$-module. 
We explain a relation between $M_{\alpha}$ and Emerton--Jacquet functors \cite{Eme06a}, \cite{Eme06c} in Section \ref{subsec_relation_EJ}. 

In Section \ref{sec_Fpsigamma}, we examine properties of Fr\'echet $(\psi, \Gamma)$-modules in detail. 
We show pro-representability of general Fr\'echet $(\psi, \Gamma)$-modules in Section \ref{subsec_prorep_Fpsigamma} and show what is required for the next sections in Section \ref{subsec_prorep_Falpham}. 

In Section \ref{sec_representability}, we show representability of $F_{\alpha}(\pi)$ for some locally analytic representations $\pi$. 
We recall generalities of locally analytic extensions of locally analytic induced representations of continuous characters of Borel subgroups and associated generalized $(\varphi, \Gamma)$-modules in Section \ref{subsec_laext_genphigamma}. 
We show representability of $F_{\alpha}$ of Emerton induction \cite{Eme06c} of some finite dimensional locally analytic representations in Section \ref{subsec_rep_Emeind}. 

In Section \ref{sec_partial_adjunction}, we show the main theorem. 
We explain global settings in Section \ref{subsec_global_settings} and recall notations for example $\Pi(\rho)^{\la}$ and $\pi(D)$. 
We also show representability of $F_{\alpha}(\pi(D))$ in the subsection. 
We show the main theorem (Theorem \ref{thm_intro_partial_adjunction}) of this paper in Section \ref{subsec_partial_adjunction}. 
\subsection{Notation}

%We fix a prime number $p$. 
For a finite set $J$, let $|J|$ be the cardinal of $J$. 
For a ring $R$, write $R^{\ast}$ for the group of units of $R$. 
For a category $\mathcal{C}$, write $\mathcal{C}^{\op}$ for the opposite category of $\mathcal{C}$. 
A diagram $\mathfrak{J}$ in the category $\mathcal{C}$ is a functor $\mathcal{J} \to \mathcal{C}$, where $\mathcal{J}$ is a category. 
If $\mathcal{J}$ is a finite category, we say that $\mathfrak{J}$ is a finite diagram. 
If $\mathfrak{J}$ has a limit (resp.\ colimit) in $\mathcal{C}$, let $\varprojlim \mathfrak{J}$ (resp.\ $\varinjlim \mathfrak{J}$) be its limit (resp.\ colimit). 
Let $A \oplus_C B$ denote an amalgamated sum of $A$ and $B$ over $C$ in a category. 

%Let $K/\mathbb{Q}_p$ be a finite extension and $E/K$ be a sufficiently large finite extension. 

We fix a system of $p^n$-th power of unity $(\zeta_{p^n})_{n \geq 1}$ in the algebraic closure $\overline{\mathbb{Q}}_p$ of $\mathbb{Q}_p$ such that $\zeta_{p^{i+1}}^p = \zeta_{p^i}$ for $i \geq 1$. 
%これをみたすように取る必要はあった？
%For a finite extension $E/\mathbb{Q}_p$ in $\overline{\mathbb{Q}}_p$, w
Let $E/\mathbb{Q}_p$ be a finite extension and fix an inclusion of fields $E \hookrightarrow \overline{\mathbb{Q}}_p$. 
We set $E_m \coloneqq E(\zeta_{p^m})$ for $m \geq 1$ and $E_{\infty} \coloneqq \bigcup_{m \geq 1} E_m$. 
We write $\Gamma \coloneqq \Gal(\mathbb{Q}_{p, \infty} / \mathbb{Q}_p)$, $\Gamma_E \coloneqq \Gal(E_{\infty}/E)$, and $\varepsilon \colon \Gal(\overline{\mathbb{Q}}_p/\mathbb{Q}_p) \twoheadrightarrow \Gamma \xrightarrow{\sim} \mathbb{Z}_p^{\ast}$ for the $p$-adic cyclotomic character, which identifies $\Gamma$ with $\mathbb{Z}_p^{\ast}$. 
For a number field $F$, let $\mathbb{A}_F^{\infty}$ (resp.\ $\mathbb{A}_F^{\infty, p}$) be the ring of finite adeles of $F$ (resp.\ outside $p$). 

For topological groups $H$, $H'$, let $\Hom(H, H')$ (resp.\ $\Hom_{\sm} (H, H')$) be the set of continuous (resp.\ smooth) homomorphisms $H \to H'$. 
For example, if $H' = E$, the spaces $\Hom(H, E)$, $\Hom_{\sm} (H, E)$ are naturally equipped with the structures of $E$-vector spaces. 
%LCFTの正規化
We use a convention that the Hodge--Tate weight of the $p$-adic cyclotomic character is $+1$. 

For an inclusion of topological spaces $W \subset V$, let $\overline{W} \subset V$ be the topological closure of $W$ in $V$. 
Note that if $V$, $W$ are locally convex $E$-vector spaces, so is $\overline{W}$. 
%$C^{\infty} (M, V)$. 
Let $V^{\sep} \coloneqq V/ \overline{\{0\}}$ be the Hausdorff quotient topological $E$-vector space of $V$. 
Write $V^{\vee}$ for the continuous dual of $V$ with its strong topology \cite[p.\ 30]{Sch02}. 
%inj., proj. tensor product
If $V$, $W$ are locally convex $E$-vector spaces, let $V \widehat{\otimes}_{E, \pi} W$, $V \widehat{\otimes}_{E, \iota} W$ denote the completed projective tensor product, the completed injective tensor product, respectively. 
If $V$, $W$ are Fr\'echet spaces, we have $V \widehat{\otimes}_{E, \pi} W = V \widehat{\otimes}_{E, \iota} W$ \cite[Proposition 17.6]{Sch02}. In that case, we write $V \widehat{\otimes}_{E} W \coloneqq V \widehat{\otimes}_{E, \pi} W$. 
Let $\mathcal{L}_{b} (V, W)$ denote the locally convex $E$-vector space of continuous $E$-linear map $V \to W$ with strong topology (cf.\ \cite[\S 6]{Sch02}). 
%$\mathcal{L}_s$ : weak topologyは必要なかったか？
If $V$, $W$ are equipped with continuous actions of a topological monoid $H$, let $\mathcal{L}_{b, H} (V, W) \subset \mathcal{L}_{b} (V, W)$ be the closed subspace of $H$-equivariant maps. 

For a paracompact locally $\mathbb{Q}_p$-analytic variety of finite dimension $M$ (cf.\ \cite[\S II]{Sch11}) and a Hausdorff locally convex $E$-vector space $V$, we write $C^{\sm}(M, V)$ and $C^{\la} (M, V)$ (resp.\ $C_c^{\la} (M, V)$ and $C_c^{\sm} (M, V)$) for the $E$-vector space of smooth functions and locally analytic functions (resp.\ with compact supports) in $V$ \cite[\S 2]{ST01}. 
Let $D^{\la} (M, E)$ be the locally analytic distribution algebra on $M$ with coefficient in $E$, which is the continuous dual of $C^{\la} (M, E)$ with its strong topology (cf.\ loc.\ cit.). 
For a closed inclusion of $p$-adic Lie groups $H' \subset H$ and a locally convex $E$-space $V$ with a continuous action of $H$, let $\Ind_{H'}^H (V)$ be the locally convex $E$-space of continuous functions $f \colon H \to V$ which satisfies $f(hh') = h'(f(h))$ for $h' \in H'$ and $h \in H$. 
For a Hausdorff locally convex $E$-vector space $V$ with a continuous $H$-action and a character $\eta \colon H \to E^{\ast} = \GL_1 (E)$, we write $V(\eta)$ for the representation $V \otimes_E \eta$ of $H$. 

For a topological semigroup $M$, let $\Rep_E^c (M)$ denote the category of locally convex $E$-vector (LB-) spaces of compact type \cite[\S 3]{ST01}, equipped with a topological action of $H$. 
For a $p$-adic Lie group $H$, let $\Rep_E^{\la, c} (H)$ denote the category of locally analytic representations of $H$ on locally convex $E$-vector spaces of compact type. 
If $\pi$ and $\pi'$ are admissible locally analytic representations of $H$ \cite[\S 6]{ST03}, let $\Ext_H^1 (\pi, \pi')$ denote the $E$-vector space of extension in the abelian category of admissible locally analytic representations of $H$. 
For admissible locally analytic representations $\pi$, $\pi'$ of $H$, let $\pi \ - \ \pi'$ denote a locally analytic extension of $\pi'$ by $\pi$ in $\Ext_H^1 (\pi', \pi)$. 

Suppose that $H/H'$ is compact, $\pi$ is a locally analytic representation of $H'$, and $U \subset H$ is an open subspace which is stable under left multiplications of $H$.
We define a subspace $\mathrm{c}$-$\Ind_{H'}^U (\pi)^{\la} \subset \Ind_{H'}^H (\pi)^{\la}$ to be the subspace of functions with their supports in $U$, which is closed and hence is of compact type (cf.\ \cite[\S 3.4]{BD19}). 
%irreducibility, 

%$\Rep_E^{\la, c} (G)$. nonadmissibilityは必要だったか？

\section{Functors $F_{\alpha}$ and generalized $(\varphi, \Gamma)$-modules over Robba rings}
\label{sec_Falpha_genphigamma}

%最後のa relationの節参照

We first recall notation and constructions of \cite[\S 2]{BD19}. 
We fix a triplet $(G, B, T)$, where $G$ is a connected split reductive group over $\mathbb{Q}_p$, $B \subset G$ is a Borel subgroup defined over $\mathbb{Q}_p$, and $T \subset B$ is a split maximal torus over $\mathbb{Q}_p$. 
Let $N$ be the unipotent radical of $B$. 
We suppose $G \neq T$ and write $W = N_G (T)/T \neq 1$ for the Weyl group of $(G, T)$. 

We write $X(T) \coloneqq \Hom_{\gr} (T, \mathbb{G}_m)$ for the algebraic character group of $T$, $X^{\vee} (T) \coloneqq \Hom_{\gr} (\mathbb{G}_m, T)$ for the algebraic cocharacter group of $T$, $(X(T), R, X^{\vee} (T), R^{\vee})$ for the root data of $(G, T)$, $R^+ \subset X(T)$ for the set of positive roots with respect to $B$, and $S \subset R^+$ for the subset of simple roots.  

%half sum of positive roots $\rho$. 

For a positive root $\alpha \in R^+$, let $N_{\alpha} \subset N$ denote the associated subgroup and we fix an isomorphism $\iota_{\alpha} \colon N_{\alpha} \xrightarrow{\sim} \mathbb{G}_a$ of algebraic groups over $\mathbb{Q}_p$ which satisfies (cf.\ \cite[II.1.2]{Jan07})
\[
\iota_{\alpha} (tx_{\alpha}t^{-1}) = \alpha(t) \iota_{\alpha} (x_{\alpha}), \quad (\forall t \in T, \ x_{\alpha \in N_{\alpha}}). 
\]

There is a natural isomorphism 
\begin{equation}
\label{eq_tot_decompose_Qp}
\prod_{\alpha \in R^+} N_{\alpha} \cong N
\end{equation}
of algebraic varieties over $\mathbb{Q}_p$ (cf.\ \cite[II.1.7]{Jan07}). 
Let $\ell \colon N(\mathbb{Q}_p) \to \mathbb{Q}_p$ be the induced map of $\mathbb{Q}_p$-valued points from the composite $N \twoheadrightarrow \prod_{\alpha \in S} N_{\alpha} \xrightarrow{\sum_{\alpha \in S} \iota_{\alpha}} \mathbb{G}_a$. 

For $\alpha \in S$, let $P_{\alpha}$, $Q_{\alpha}$ denote the parabolic subgroup of $G$ which have the sets of simple roots $\{ \alpha \}$, $S \backslash \{ \alpha \}$, respectively. 
Write $N^{\alpha} \cong \prod_{\beta \in R^+ \backslash \{ \alpha \} }$ for the unipotent radical of $P_{\alpha}$. 
We have a natural isomorphism of algebraic groups $N_{\alpha} \cong N / N^{\alpha}$. 
Adding ``$-$'' to an exponent signifies the opposite parabolic subgroups and their unipotent radicals: $B^-$, $N^-$, $P_{\alpha}^-$, etc. 
%$Q_{\alpha}^-$, etc. Q_alphaは要らなさそうか。

%Let $E/\mathbb{Q}_p$ be a finite extension in $\overline{\mathbb{Q}}_p$. 
Let $\eta \colon \mathbb{Q}_p \to E_{\infty}^{\ast}$ be a non-trivial locally constant additive character. 
%$\eta$の簡単な性質。
For any subgroup $N' \subset N(\mathbb{Q}_p)$, we also write $\eta \colon N' \to E_{\infty}^{\ast}$ for the induced character $N' \hookrightarrow N(\mathbb{Q}_p) \xrightarrow{\ell} \mathbb{Q}_p \xrightarrow{\eta} E_{\infty}^{\ast}$. 
An open compact subgroup $N^0 \subset N(\mathbb{Q}_p)$ is said to be \emph{totally decomposed} if the isomorphism (\ref{eq_tot_decompose_Qp}) induces the following isomorphism 
\[
\prod_{\alpha \in R^+} (N_{\alpha} (\mathbb{Q}_p) \cap N^0) \xrightarrow{\sim} N^0. 
\]

%N_mの定義は必要？BD19, 3.4.4の少しの一般化などで必要になりそうか。
We fix an increasing sequence of open compact subgroups of $N(\mathbb{Q}_p)$:
\begin{equation}
\label{eq_Nm_sequence}
N_0 \subset N_1 \subset \cdots \subset N_m \subset N_{m+1} \subset \cdots, 
\end{equation}
such that $N_m$ is totally decomposed, $\bigcup_{m \geq 0} N_m = N(\mathbb{Q}_p)$, and $\eta(N_m) \subset E_m$ for all $m \in \mathbb{Z}_{\geq 0}$. 
Let $N_m^{\alpha} \coloneqq N^{\alpha} (\mathbb{Q}_p) \cap N_m$ and we may suppose that $N(\mathbb{Q}_p)/N^{\alpha} (\mathbb{Q}_p) \cong N_{\alpha} (\mathbb{Q}_p) \overset{\iota_{\alpha}}{\cong} \mathbb{Q}_p$ induces $N_m / N_m^{\alpha} \overset{\iota_{\alpha}}{\cong} \frac{1}{p^m} \mathbb{Z}_p \subset \mathbb{Q}_p$. 

Suppose that the center $Z_G \subset G$ is connected. 
For each $\alpha \in S$, there exists a fundamental cocharacter $\lambda_{\alpha^{\vee}}$ such that 
\begin{equation}
\label{eq_lambdaalpha_vee}
\begin{aligned}
\langle \beta, \lambda_{\alpha^{\vee}} \rangle = \left\{ \begin{array}{ll} 1 & (\alpha = \beta) \\ 0 & (\alpha \neq \beta) \end{array} \right. 
\end{aligned}
\end{equation}
for all $\beta \in S$ (cf.\ \cite[Proposition 2.1.1 (iii)]{BH15}). 

%$\lambda_{\alpha^{\vee}}$が$X^0 (T)$を除いて決定されることなどの説明。

Note that there exists such a totally decomposed open compact subgroups in (\ref{eq_Nm_sequence}) since $G$, $N$ and the isomorphism (\ref{eq_tot_decompose_Qp}) are defined over $\mathbb{Z}$, and so over $\mathbb{Z}_p$, hence one can set $N_0 = N(\mathbb{Z}_p)$. 
Besides, for a strictly dominant regular cocharacter $\lambda \in X^{\vee} (T)$ such that $\langle \alpha, \lambda \rangle = 1$, the subgroup $N_m \coloneqq \lambda(p)^{-1} N_0 \lambda(p)$ of $N(\mathbb{Q}_p)$ satisfies the above assumptions. 
%We may take an increasing sequence $0 \leq k_1 \leq \cdots$ such that $N_m = N'_{k(m)}$ satisfies the condition after \ref{eq_Nm_sequence}. 
For a totally decomposed open compact subgroup $N^0 \subset N(\mathbb{Q}_p)$, we have an inclusion 
\begin{equation}
\label{eq_lambdaconj_N0}
\lambda_{\alpha^{\vee}} (z) N^0 \lambda_{\alpha^{\vee}} (z)^{-1} \subset N^0
\end{equation}
and it is an equality if $z \in \mathbb{Z}_p^{\ast}$. 

\subsection{Robba rings and generalized $(\varphi, \Gamma)$-modules}
\label{subsec_Robba_genphigamma}

For $r \in \mathbb{Q}_{> 0}$, let $\mathcal{R}_E^r$ be the Fr\'echet $E$-algebra of $E$-valued rigid analytic functions on the annulus $p^{-1/r} \leq |-| < 1$ and $\mathcal{R}_E \coloneqq \displaystyle \varinjlim_{r \to +\infty} \mathcal{R}_E^r$ be the Robba ring with coefficient in $E$. 
We will refer to the coordinate of the Robba ring as $X$.
Let $\mathcal{R}_E^+ = \mathcal{R}_E \cap E[[X]]$ be the integral Robba ring with coefficient in $E$, which is the Fr\'echet $E$-algebra of $E$-valued rigid analytic functions on the open unit disk $0 \leq |-| < 1$. 

The rings $\mathcal{R}_E^+$, $\mathcal{R}_E^r$, $\mathcal{R}_E$ are B\'ezout domains equipped with the continuous $E$-linear actions of $\Gamma = \Gal(\mathbb{Q}_{p, \infty}/\mathbb{Q}_p)$:
\begin{equation}
\label{eq_Robba_gamma_action}
\gamma(X^i) = \gamma(X)^i = ((1 + X)^{\varepsilon(\gamma)} - 1)^i \quad \textrm{for} \ \gamma \in \Gamma, \ i \in \mathbb{Z}.  
%\ (\textrm{or} \ \mathbb{Z}_{\geq 0} \ \textrm{when over} \ \mathcal{R}_E^+). 
\end{equation}

For $r > p - 1$, we also have the operators $\varphi \colon \mathcal{R}_E^r \to \mathcal{R}_E^{pr}$ defined by 
\begin{equation}
\label{eq_Robba_varphi_action}
\varphi(X^i) = \varphi(X)^i = ((1 + X)^p - 1)^i \quad \textrm{for} \ \ i \in \mathbb{Z}. 
\end{equation}
The operators $\varphi$ can be extended (resp.\ restricted) to $\mathcal{R}_E$ (resp.\ $\mathcal{R}_E^+$) and we will use the same notation for the resulting operators $\varphi \colon \mathcal{R}_E^+ \to \mathcal{R}_E^+$, $\varphi \colon \mathcal{R}_E \to \mathcal{R}_E$ as well.
Write $t \coloneqq \log (1 + X) \in \mathcal{R}_E^+$ for the Fontaine element, which satisfies $\gamma(t) = \varepsilon(\gamma)t$ and $\varphi(t) = pt$.

%For $R = \mathcal{R}_E^+, \mathcal{R}, \mathcal{R}_E^r, \ (r > p-1)$, we set $R^p \coloneqq \mathcal{R}_E^+, \mathcal{R}, \mathcal{R}_E^{pr}$, respectively. 

%\begin{definition}
%For $R = \mathcal{R}_E^+, \mathcal{R}, \mathcal{R}_E^r, \ (r > p-1)$, a \emph{generalized $(\varphi, \Gamma)$-module over $R$} is an $R$-module $D$
%\end{definition}

%後の表記より、まずは$\mathcal{R}_E^r$上のgen. phigammaを定義するとよいか。

%一般にはt-power torsionでないものも許すことにする。base changeすることで余分な成分はinvertibleになる。
We will give a definition of generalized $(\varphi, \Gamma)$-modules over $R = \mathcal{R}_E^+, \mathcal{R}_E^r, \mathcal{R}_E$, which are defined over $\mathcal{R}_E$ in \cite{Liu07}. 
Note that the following definition is also different from the one in \cite[\S 2.2]{BD19}, which restricts to the case of $t$-generalized $(\varphi, \Gamma)$-modules. 
%when they are base changed to $\mathcal{R}_E^{r'}$ for a sufficiently large $r'$. 

\begin{definition}
Let $r > p-1$ be an element in $\mathbb{Q}_{>0}$. 
\begin{enumerate}
\item A \emph{generalized $(\varphi, \Gamma)$-module over $\mathcal{R}_E^r$} is an $\mathcal{R}_E^r$-module $D_r$ of finite presentation %which is isomorphic to $(\mathcal{R}_E^r)^d \oplus (\bigoplus_{i=1}^{d'} \mathcal{R}_E^r / (t^{k_i}))$ for integers $d, d', k_i \geq 0$ as a $\mathcal{R}_E^r$-module and 
equipped with a continuous semilinear action of $\Gamma$ and a morphism $\varphi \colon D_r \to \mathcal{R}_E^{pr} \otimes_{\mathcal{R}_E^r} D_r$ which commutes with $\Gamma$ and induces an $\mathcal{R}_E^{pr}$-linear isomorphism 
\begin{equation}
\label{eq_phiaction_isomorphism}
\text{id} \otimes \varphi \colon \mathcal{R}_E^{pr} \otimes_{\varphi, \mathcal{R}_E^r} D_r \xrightarrow{\sim} \mathcal{R}_E^{pr} \otimes_{\mathcal{R}_E^r} D_r. 
\end{equation}
\item For $R = \mathcal{R}_E^+, \mathcal{R}_E$, \emph{generalized $(\varphi, \Gamma)$-modules over $R$} are similarly defined as above, by replacing $(\mathcal{R}_E^r, \mathcal{R}_E^{pr})$ with $(\mathcal{R}_E^+, \mathcal{R}_E^+)$, $(\mathcal{R}_E, \mathcal{R}_E)$, respectively. 
\item For $R = \mathcal{R}_E^+, \mathcal{R}_E, \mathcal{R}_E^r$, a finitely presented $R$-module $M$ is said to be \emph{$t$-generalized} if it is isomorphic to $R^d \oplus (\bigoplus_{i=1}^{k} R / (t^{d'_i}))$ for integers $d, d'_i, k \geq 0$ as an $R$-module. A \emph{$t$-generalized $(\varphi, \Gamma)$-module} over $R$ is a generalized $(\varphi, \Gamma)$-module over $R$ which is $t$-generalized as an $R$-module. 
%We say that a generalized $(\varphi, \Gamma)$-module is \emph{$t$-generalized} if it is a $t$-generalized $(\varphi, \Gamma)$-module. 
\end{enumerate}
\end{definition}

Note that generalized $(\varphi, \Gamma)$-modules over $\mathcal{R}_E^+, \mathcal{R}_E^r$ are not necessarily $t$-generalized since there exists $(\varphi, \Gamma)$-stable ideals that are not the form of $(t^i)$ in $\mathcal{R}_E^+, \mathcal{R}_E^r$. 

%Ber02b, 1.2をもとにしたphigamma stable idealについてのlemma. 
\begin{lemma}
\label{lem_genphigamma_Rmod_str}
Let $r > p-1$ be an element in $\mathbb{Q}_{>0}$. 
For $R = \mathcal{R}_E^+, \mathcal{R}_E^r, \mathcal{R}_E$, the underlying $R$-module of a generalized $(\varphi, \Gamma)$-module $D$ over $R$ is isomorphic to 
\begin{equation}
\label{eq_genphigamma_Rmod_decomp}
R^d \oplus \left( \bigoplus_{i=1}^{d'} R / I_i \right), \qquad I_i = \left( t^{k_{i,0}} X^{k_{i, 1}} \prod_{j=2}^{m_i} \frac{\varphi^{k_{i, j}} (X)}{X} \right) R 
\end{equation}
for non-negative integers $d$, $d'$, $m_i$, $k_{i,0},\ldots,k_{i, m_i}$. 
Moreover, for an integer $k > 0$, 
\begin{itemize}
\item $X^{k}$ is invertible in $R$ if $R = \mathcal{R}_E, \mathcal{R}_E^r$. 
\item $\dfrac{\varphi^{k} (X)}{X}$ is invertible in $R$ if 
\[
R = \mathcal{R}_E, 
% \textrm{or}  \ 
\mathcal{R}_E^r, \qquad r > \frac{1}{v_p (1 - \zeta_{p^{k}})} = p^{k-1} (p-1). 
\]
\end{itemize}
\end{lemma}

\begin{proof}
%最初にtorsion partを取ってLiu 3.1のようにrank 1に帰着する必要がありそう。
Take an exact sequence $0 \to S \to D \to D/S \to 0$ where $S$ is a torsion generalized $(\varphi, \Gamma)$-module and $D/S$ is a (torsion-free) $(\varphi, \Gamma)$-module. 
It suffices to show the case of $S = D$. 
By the first part of the proof of \cite[Proposition 4.1]{Liu07}, the fact that $R$ is a B\'ezout domain, and isomorphisms such as (\ref{eq_phiaction_isomorphism}), it suffices to show that all $(\varphi, \Gamma)$-stable ideals of $R$ is of the form $I_i$ in (\ref{eq_genphigamma_Rmod_decomp}). 
The claim follows from \cite[Lemma I.3.2]{Ber02b}. 
%, whose proof is available for $(\varphi, \Gamma)$-modules over $R$. 

The latter part of the lemma follows from that the set of roots of the polynomial $\frac{\varphi^{k} (X)}{X}$ is $\{ \zeta_{p^k}^j - 1 \}_{1 \leq j \leq p^k -1}$. 
\end{proof}

%For $R = \mathcal{R}_E^+, \mathcal{R}_E^r$ and a generalized $(\varphi, \Gamma)$-module $D$

For $r > p-1$ and a generalized $(\varphi, \Gamma)$-module $D^+$ over $\mathcal{R}_E^+$, the base change $\mathcal{R}_E^r \otimes_{\mathcal{R}_E^+} D^+$ is naturally equipped with the structure of a generalized $(\varphi, \Gamma)$-module over $\mathcal{R}_E^r$. 
Similarly, for $r' > r$, we can construct generalized $(\varphi, \Gamma)$-modules over $\mathcal{R}_E^{r'}$ or $\mathcal{R}_E$ from the ones over $\mathcal{R}_E^r$ by base change. 

%$r'$を大きくすると$t$-generalizedになる。
\begin{corollary}
\label{cor_larger_tpower_torsion}
Let $r > p-1$. 
For a generalized $(\varphi, \Gamma)$-module $D$ over $R = \mathcal{R}_E^+, \mathcal{R}_E^r$, there exists a sufficiently large $r' \in \mathbb{Q}_{>p-1}$ such that the generalized $(\varphi, \Gamma)$-module $\mathcal{R}_E^{r'} \otimes_R D$ is $t$-generalized. 
In particular, any generalized $(\varphi, \Gamma)$-module over $\mathcal{R}_E$ is $t$-generalized. 
\end{corollary}

\begin{proof}
This follows from Lemma \ref{lem_genphigamma_Rmod_str}. 
The last assertion follows from the continuity of $(\varphi, \Gamma)$-actions and that each coefficient of the transformation matrices of $\varphi$, $\Gamma$ with respect to a fixed $\mathcal{R}_E$-basis of $D$ is in $\mathcal{R}_E^r$ for a sufficiently large $r \in \mathbb{Q}_{>p-1}$. 
\end{proof}

\begin{lemma}
\label{lem_genphigamma_abelian}
$R = \mathcal{R}_E^+, \mathcal{R}_E, \mathcal{R}_E^r$, the category of generalized $(\varphi, \Gamma)$-modules over $R$ are abelian categories. 
\end{lemma}

\begin{proof}
This follows from the proof of \cite[Lemme 2.2.3 (i)]{BD19}. 
\end{proof}

Let $D$ be a generalized $(\varphi, \Gamma)$-module over $\mathcal{R}_E$. 
We write $I(D)$ for the category of triples $(r, f_r, D_r)$ where $r \in \mathbb{Q}_{> p-1}$, $D_r$ is a generalized $(\varphi, \Gamma)$-module over $\mathcal{R}_E^r$, and $f_r \colon \mathcal{R}_E \otimes_{\mathcal{R}_E^r} D_r \xrightarrow{\sim} D$ is an isomorphism of generalized $(\varphi, \Gamma)$-modules over $\mathcal{R}_E$. 
A morphism $(r, f_r, D_r) \to (r', f'_r, D'_r)$ in $I(D)$ is an isomorphism $f_{r, r'} \colon \mathcal{R}_E^{r'} \otimes_{\mathcal{R}_E^r} D_r \xrightarrow{\sim} D_{r'}$ of generalized $(\varphi, \Gamma)$-modules over $\mathcal{R}_E^{r'}$ for $r' \geq r$ which satisfies $f_r = f_{r'} \circ (\mathrm{id} \otimes f_{r, r'})$. 

\begin{proposition}
\label{prop_genphigamma_approx}
\begin{enumerate}
\item The category $I(D)$ is filtered and we have a natural isomorphism 
\[
\varinjlim_{(r, f_r, D_r) \in I(D)} D_r \xrightarrow{\sim} D, 
\]
which commutes with the actions of $\varphi$ and $\Gamma$. 
\item For a morphism $h \colon D \to D'$ of generalized $(\varphi, \Gamma)$-modules over $\mathcal{R}_E$, there exists $r \in \mathbb{Q}_{> p-1}$, $(r, D_r, f_r) \in I(D)$, $(r, D'_{r}, f'_{r}) \in I(D')$, and a morphism $h_r \colon D_r \to D'_r$ of generalized $(\varphi, \Gamma)$-modules over $\mathcal{R}_E^r$ sch that 
\[
h \circ f_r = f'_{r} \circ (h_r \otimes_{\mathcal{R}_E^r} \mathcal{R}_E).
\]
\end{enumerate}
\end{proposition}

\begin{proof}
(1), (2) follow from \cite[Lemme 2.2.3 (ii), (iii)]{BD19}, respectively. 
We notice that \cite[Lemme 2.2.3 (ii), (iii)]{BD19} can also be applied for generalized $(\varphi, \Gamma)$-modules defined in this section by Corollary \ref{cor_larger_tpower_torsion}. 
\end{proof}

\subsection{Fr\'echet $(\psi, \Gamma)$-modules and related functors}
\label{subsec_Fpsigamma_etc}

%For a non-negative integers $m \geq 0$, 
%$\pi$を$E_m$係数で考える必要はあったか？
%↑$\eta$を用いてgen. Steinbergを消すために必要ということだったか。

In this subsection, we recall the construction from objects in $\Rep_E^{\la, c} (G)$ to functors which associates $(\varphi, \Gamma)$-modules to $E_{\infty}$-vector spaces twisted by $\Gamma_E = \Gal(E_{\infty}/E)$-actions for a finite extension $E/\mathbb{Q}_p$. 
Note that the purpose of incorporating the action of $\Gamma_E$ into the construction is to eliminate the contribution of locally analytic generalized Steinberg representations (cf.\ \cite[\S 1]{BD19}).
%なぜgen Steinbergを消す必要があったか？

Recall that there is a natural isomorphism of $E$-vector spaces
\begin{equation}
\label{eq_Robbapr_decomp}
\mathcal{R}_E^{pr} \cong \bigoplus_{i=0}^{p-1} (1 + X)^i \varphi(\mathcal{R}_E^r)
\end{equation}
and a natural $E$-linear projection $\pr_0 \colon \mathcal{R}_{E}^{pr} \to \mathcal{R}_E^r$, which sends each element of $\mathcal{R}_E^{pr}$ to its factor of the component at $i=0$ on the RHS of (\ref{eq_Robbapr_decomp}). 
More generally, if $I \subset \mathcal{R}_E^r$ is an ideal and $\varphi(I) \subset \mathcal{R}_E^{pr}$ is an image of $I$ by $\varphi$, the kernel of the reduction map of $\mathcal{R}_E^r$-modules $\mathcal{R}_E^{pr} \to \mathcal{R}_E^{pr} \otimes_{\varphi, \mathcal{R}_E^r} (\mathcal{R}_E^r / I)$ is $\varphi(I) \mathcal{R}_E^{pr} = \oplus_{i=0}^{p-1} (1 + X)^i \varphi(I)$ by (\ref{eq_Robbapr_decomp}). 
Hence, by $\varphi(\mathcal{R}_E^{r}) / \varphi(I) \cong \varphi(\mathcal{R}_E^{r} / I)$, we also have the natural isomorphism of $E$-vector spaces
\begin{equation}
\label{eq_genRobbapr_decomp}
\mathcal{R}_E^{pr} / \varphi(I) \mathcal{R}_E^{pr} \cong \bigoplus_{i=0}^{p-1} (1 + X)^i (\varphi(\mathcal{R}_E^r / I))
\end{equation}
and a natural $E$-linear projection also denoted by $\pr_0 \colon \mathcal{R}_{E}^{pr} / \varphi(I) = \mathcal{R}_E^{pr} \otimes_{\varphi, \mathcal{R}_E^r} \mathcal{R}_E^r / I \to \mathcal{R}_E^r / I$ to the factor of $i=0$. 
Moreover, for a $\mathcal{R}_E^r$-module of finite presentation $D_r$, we also have $\mathrm{pr}_0 \colon \mathcal{R}_E^{pr} \otimes_{\varphi, \mathcal{R}_E^r} D_r \to D_r$. 
%We have a $\mathcal{R}_E^r$-linear map $\psi \colon \mathcal{R}_L^r \to \mathcal{R}_L^r$, 
%which sends each element of $\mathcal{R}_L^{pr}$ to its factor of the component at $i=0$. 
%以下はt-power torsionでなくてもpr0 otimes quotを考えることで大丈夫だったか。

For a generalized $(\varphi, \Gamma)$-module $D_r$ over $\mathcal{R}_E^r$, we have a natural $E$-linear map $\psi \colon D_r \to D_r$, which is the composite 
\begin{equation}
\label{eq_ind_psi_action_phigamma}
D_r \xrightarrow{1 \otimes \mathrm{id}} \mathcal{R}_E^{pr} \otimes_{\mathcal{R}_E^r} D_r \xrightarrow[\sim]{(\mathrm{id} \otimes \varphi)^{-1}} \mathcal{R}_E^{pr} \otimes_{\varphi, \mathcal{R}_E^r} D_r \xrightarrow{\mathrm{pr}_0} D_r. 
\end{equation}
%$\varphi^{-1}$を2重に定義していないか？1つ目はrelative, 2つ目はabsoluteなので問題ない？
%$\mathcal{R}_L$上のpsi strは必要なかったか？
%More generally, for a 
$\psi$-structures on generalized $(\varphi, \Gamma)$-modules over $\mathcal{R}_E^+$, $\mathcal{R}_E$ are similarly defined. 
For a $(\varphi, \Gamma)$-module $D$ over $\mathcal{R}_E^r$ (resp.\ $\mathcal{R}_E^+$, $\mathcal{R}_E$), we can easily check that 
\begin{equation}
\label{eq_projection_formula}
\psi(\varphi(\lambda)d) = \lambda\psi(d)
\end{equation}
for $\lambda \in \mathcal{R}_E^{r/p}$ (resp. $\mathcal{R}_E^+$, $\mathcal{R}_E$) and $d \in D$. 

%For any finite extension $E/\mathbb{Q}_p$, w
We have an isomorphism of Fr\'echet algebras \cite{Ami78}
\begin{equation}
\label{eq_Amice_isomorphism}
D^{\la} (\mathbb{Z}_p, E) \cong \mathcal{R}_E^+, \qquad
\mu \mapsto \mu((1 + X)^z) = \sum_{i=0}^{\infty} \mu \left( \binom{z}{i} \right) X^i, 
\end{equation}
where $z \in \mathbb{Z}_p$. 
The action of $\Gamma \cong \mathbb{Z}_p^{\ast}$ (resp.\ $\varphi$) on $\mathcal{R}_E^+$ corresponds to the multiplicative action of $\mathbb{Z}_p^{\ast}$ (resp.\ $p$) on $D^{\la} (\mathbb{Z}_p, E)$. 

%Let $M$ be a Fr\'echet $(\psi, \Gamma)$-module. 
%$\pi^{\vee}$がFr\'echet $(\psi, \Gamma)$-module over $\mathcal{R}_E^+$になることの説明。
%functors $M_{\alpha}$, $F$, $F_{\alpha}$. 

From here on, we recall the construction of the functor $F_{\alpha}$ in \cite[\S 2.3]{BD19} from the category $\Rep_E^{\la, c} (B(\mathbb{Q}_p))$ to the category of Fr\'echet $(\psi, \Gamma)$-modules over $\mathcal{R}_E^+$.
%If $H$ is a $p$-adic Lie group and 
If $\pi$ be an object in $\Rep_E^{\la, c} (B(\mathbb{Q}_p))$, it strong dual $\pi^{\vee}$ is a reflexive nuclear Fr\'echet $D^{\la} (B(\mathbb{Q}_p), E)$-module \cite[\S 3]{ST01}. 
The Fr\'echet $D^{\la} (B(\mathbb{Q}_p), E)$-modules $\pi$, $\pi^{\vee}$ are equipped with continuous actions of $N^{\alpha} (\mathbb{Q}_p)$, $\mathfrak{n}^{\alpha}$ for each $\alpha \in S$ which are compatible with the structures of $E$-vector spaces. 

The Hausdorff quotient of the $\mathfrak{n}^{\alpha}$-coinvariant (resp.\ $N^{\alpha}$-coinvariant) of $\pi^{\vee}$
\begin{align*}
(\pi^{\vee})_{\mathfrak{n}^{\alpha}}^{\sep} &\coloneqq ((\pi^{\vee})_{\mathfrak{n}^{\alpha}})^{\sep} \cong \pi^{\vee} / \overline{\langle xv \ | \ x \in \mathfrak{n}^{\alpha}, \ v \in \pi^{\vee} \rangle}, \\ 
(\pi^{\vee})_{N^{\alpha}}^{\sep} &\coloneqq ((\pi^{\vee})_{N^{\alpha}})^{\sep} \cong \pi^{\vee} / \overline{\langle nv - v \ | \ n \in N^{\alpha}, \ v \in \pi^{\vee} \rangle}
\end{align*}
are also reflexive Fr\'echet spaces over $E$ (cf.\ \cite[\S 1]{ST01}). 
In addition, for $\pi \in \Rep_{E_m}^{\la, c} (B(\mathbb{Q}_p))$, we have topological isomorphisms of reflexive Fr\'echet spaces over $E_m$
\begin{equation}
\label{eq_piveesepn}
(\pi[\mathfrak{n}^{\alpha}](\eta^{-1})_{N_m^{\alpha}})^{\vee} = (\pi[\mathfrak{n}^{\alpha}]^{\vee})(\eta)^{N_m^{\alpha}} \cong (\pi^{\vee})_{\mathfrak{n}^{\alpha}}^{\sep}(\eta)^{N_m^{\alpha}}
\end{equation}
by \cite[Lemme 2.1.3 (i)]{BD19}. 
The Fr\'echet spaces in (\ref{eq_piveesepn}) is equipped with the structures of continuous $D^{\la} (\mathbb{Z}_p, E_m) \cong \mathcal{R}_{E_m}^+$-modules via $N_0 / N_0^{\alpha} \cong \mathbb{Z}_p$. 
If $z \in \mathbb{Z}_p \backslash \{ 0 \}$, the action of $\lambda_{\alpha^{\vee}}(z)$ on $\pi$ induces the one on $(\pi^{\vee})_{\mathfrak{n}^{\alpha}}^{\sep}(\eta)^{N_m^{\alpha}}$ by (\ref{eq_lambdaconj_N0}), (\ref{eq_piveesepn}), and \cite[Lemme 2.1.2]{BD19}. 

In addition to the one just described via $\lambda_{\alpha^{\vee}}$, we define another action of $z \in \mathbb{Q}_p \backslash p\mathbb{Z}_p$. 
%If $z \in \mathbb{Q}_p \backslash p\mathbb{Z}_p$, w
We equip $(\pi^{\vee})_{\mathfrak{n}^{\alpha}}^{\sep}(\eta)^{N_m^{\alpha}}$ with a continuous action of $z$ by 
\begin{equation}
\label{eq_QppZp_action}
(zf)(-) \coloneqq f(z^{-1}(-)), 
\end{equation}
where $f \in (\pi^{\vee})_{\mathfrak{n}^{\alpha}}^{\sep}(\eta)^{N_m^{\alpha}}$, $z \in \mathbb{Q}_p \backslash p\mathbb{Z}_p$. 
If $x \in \mathbb{Z}_p \cong N_0 / N_0^{\alpha}$ and $z \in \mathbb{Q}_p \backslash p\mathbb{Z}_p$, we have 
\begin{equation}
\label{eq_Zp_QppZp_rel}
z \circ z^{-1} x = x \circ z
\end{equation}
on $(\pi^{\vee})_{\mathfrak{n}^{\alpha}}^{\sep}(\eta)^{N_m^{\alpha}}$, where $z^{-1} x$ is seen to be in $\mathbb{Z}_p \cong N_0 / N_0^{\alpha}$. 

We equip the $D^{\la} (\mathbb{Z}_p, E_m)$-module $(\pi^{\vee})_{\mathfrak{n}^{\alpha}}^{\sep}(\eta)^{N_m^{\alpha}}$ with actions of $\psi$, $\Gamma$ as actions of $1/p \in \mathbb{Q}_p \backslash p\mathbb{Z}_p$, $\mathbb{Z}_p^{\ast} \subset \mathbb{Q}_p \backslash p\mathbb{Z}_p$ via (\ref{eq_QppZp_action}). 
The action of $\psi$ on $(\pi^{\vee})_{\mathfrak{n}^{\alpha}}^{\sep}(\eta)^{N_m^{\alpha}}$ is $E_m$-linear and the one of $\Gamma$ is semilinear with respect to the one on $D^{\la} (\mathbb{Z}_p, E_m) \cong \mathcal{R}_{E_m}^+$. 
We have $\psi(\varphi(\lambda)v) = \lambda\psi(v)$ for $\lambda \in \mathcal{R}_{E_m}^+$ and $v \in (\pi^{\vee})_{\mathfrak{n}^{\alpha}}^{\sep}(\eta)^{N_m^{\alpha}}$ by (\ref{eq_Zp_QppZp_rel}). 

In the following, we will translate the above structure into a more formal framework before proceeding with our argument. 

%paracompact la var. of fdでなくてもよい？
\begin{definition}
\label{def_Fpsigamma}
%Let $R = \mathcal{R}_E^r$ (resp.\ $\mathcal{R}_E^+$, $\mathcal{R}_E$). 
\begin{enumerate}
\item For a Fr\'echet $E$-algebra $R$, 
%topological commutative $E$-algebra $R$, 
a \emph{Fr\'echet $R$-module} is a Fr\'echet space $M$ over $E$ equipped with a separately continuous $R$-module structure compatible with the structure of $E$-vector space. 
%A \emph{Fr\'echet $D^{\la} (H, E)$-module} is a Fr\'echet space over $E$ equipped with a continuous $D^{\la} (H, E)$-module structure. 
\item A \emph{Fr\'echet $(\psi, \Gamma)$-module} over $\mathcal{R}_E^+$ (resp.\ $\mathcal{R}_E^r$) is a Fr\'echet $\mathcal{R}_E^+$ (resp.\ $\mathcal{R}_E^r$)-module equipped with a continuous $E$-linear action of $\psi$ and a continuous semilinear action of $\Gamma$ such that the actions of $\psi$, $\Gamma$ are commutative and 
\begin{equation}
\label{eq_psi_projection_formula}
\psi (\varphi(\lambda)v) = \lambda \psi(v)
\end{equation}
for $\lambda \in \mathcal{R}_E^+$ (resp.\ $\mathcal{R}_E^{r/p}$) and $v \in M$. 
Let $\Psi\Gamma_E^+$, $\Psi\Gamma_E^r$ denote the category of Fr\'echet $(\psi, \Gamma)$-modules over $\mathcal{R}_E^+$, $\mathcal{R}_E^r$, respectively. 
%\item A Fr\'echet $(\varphi, \Gamma)$-module over $\mathcal{R}_E^+$ (resp.\ $\mathcal{R}_E^r$) is a Fr\'echet $\mathcal{R}_E^+$ (resp.\ $\mathcal{R}_E^r$)-module equipped with continuous semilinear actions of $\varphi$, $\Gamma$. 
%An $LF$-$(\varphi, \Gamma)$-module over $\mathcal{R}_E$ is a LF-space over $\mathcal{R}_E$ which is an increasing union $\displaystyle \bigcup_{r \to \infty} D_r$ where $D_r$ is a Fr\'echet $(\varphi, \Gamma)$-module over $\mathcal{R}_E^r$. 
\end{enumerate}
\end{definition}
%phigammaやM_alphaからFrechet psigammaが作れること。
Note that the multiplication map $R \times M \to M$ associated with an $R$-module structure for a Fr\'echet algebra $R$ on a Fr\'echet space $M$ is separately continuous if and only if it is jointly continuous.
%since Fr\'echet spaces are barreled and metrizable. 

%phigammaのbase changeの議論はBDにあるが、(もっと前に？)載せておくべきか？

\begin{lemma}
\label{lem_Frechet_psigamma_basechange}
Let $r' > r > p-1$ be rational numbers. 
\begin{enumerate}
\item For $R = \mathcal{R}_E^+, \mathcal{R}_E^r, \mathcal{R}_E$, let $D$ be a generalized $(\varphi, \Gamma)$-module over $R$. 
Then $D \otimes_R \mathcal{R}_E^{r'}$ (resp.\ $D \otimes_R \mathcal{R}_E$) are naturally equipped with a structure of generalized $(\varphi, \Gamma)$-module over $\mathcal{R}_E^{r'}$ (resp.\ $\mathcal{R}_E$). 
\item Let $M$ be an object in $\Psi\Gamma_E^+$ (resp.\ $\Psi\Gamma_E^r$). 
Then the completed projective tensor product $\mathcal{R}_E^{r'} \widehat{\otimes}_{\mathcal{R}_E^+} M$ (resp.\ $\mathcal{R}_E^{r'} \widehat{\otimes}_{\mathcal{R}_E^r} M$) is naturally equipped with a structure of a Fr\'echet $(\psi, \Gamma)$-module over $\mathcal{R}_E^{r'}$, which is compatible with the construction by the maps (\ref{eq_ind_psi_action_phigamma}), that is, if $M$ is a generalized $(\varphi, \Gamma)$-module $D_r$ over $\mathcal{R}_E^r$, we have a commutative diagram
\[
\resizebox{\textwidth}{!}{%
\xymatrix{
D_r \ar[r]^{1 \otimes \mathrm{id}} \ar[d]^{1 \otimes \mathrm{id}} & \mathcal{R}_E^{pr} \otimes_{\mathcal{R}_E^r} D_r \ar[r]_{\sim}^{(\mathrm{id} \otimes \varphi)^{-1}} \ar[d] & \mathcal{R}_E^{pr} \otimes_{\varphi, \mathcal{R}_E^r} D_r \ar[r]^{\mathrm{pr}_0} \ar[d] & D_r \ar[d]^{1 \otimes \mathrm{id}} \\ 
\mathcal{R}_E^{r'} \otimes_{\mathcal{R}_E^r} D_r \ar[r]^{1 \otimes \mathrm{id}} \ar[rd]^{1 \otimes 1 \otimes \mathrm{id}} & \mathcal{R}_E^{pr'} \otimes_{\mathcal{R}_E^r} D_r \ar[r]_{\sim}^{(\mathrm{id} \otimes \varphi)^{-1}} \ar[d]^{\sim} & \mathcal{R}_E^{pr'} \otimes_{\varphi, \mathcal{R}_E^r} D_r \ar[r] \ar[d]^{\sim} & \mathcal{R}_E^{r'} \otimes_{\mathcal{R}_E^r} D_r \\ 
 & \mathcal{R}_E^{pr'} \otimes_{\mathcal{R}_E^{r'}} (\mathcal{R}_E^{r'} \otimes_{\mathcal{R}_E^r} D_r) \ar[r]^{\sim} & \mathcal{R}_E^{pr'} \otimes_{\varphi, \mathcal{R}_E^{r'}} (\mathcal{R}_E^{r'} \otimes_{\mathcal{R}_E^r} D_r) \ar[ur]^{\mathrm{pr}_0} 
}
}%
\]
and the action of $\psi$ on $D_r$ (resp.\ the extended action of $\psi$ on $\mathcal{R}_E^{r'} \otimes_{\mathcal{R}_E^r} D_r$) is the same as the composite of first (resp.\ second) horizontal arrows of the diagram (The case that $M$ is a generalized $(\varphi, \Gamma)$-module over $\mathcal{R}_E^+$ is similar). 
\item Let $M$, $M'$ be objects in $\Psi\Gamma_E^+$ (resp.\ $\Psi\Gamma_E^r$) and $f \colon M \to M'$ be a morphism of Fr\'echet $(\psi, \Gamma)$-modules over $\mathcal{R}_E^+$ (resp.\ $\mathcal{R}_E^r$). 
Then $f$ is uniquely extended to a morphism $\mathcal{R}_E^{r'} \widehat{\otimes} f \colon \mathcal{R}_E^{r'} \widehat{\otimes}_{\mathcal{R}_E^+} M \to \mathcal{R}_E^{r'} \widehat{\otimes}_{\mathcal{R}_E^+} M'$ (resp.\ $\mathcal{R}_E^{r'} \widehat{\otimes} f \colon \mathcal{R}_E^{r'} \widehat{\otimes}_{\mathcal{R}_E^r} M \to \mathcal{R}_E^{r'} \widehat{\otimes}_{\mathcal{R}_E^r} M'$) of $(\psi, \Gamma)$-modules over $\mathcal{R}_E^{r'}$. 
\end{enumerate}
\end{lemma}

\begin{proof}
(1) follows from the argument before \cite[Remarque 2.2.2]{BD19}. 
We prove (2) in the following. 
%$\mathcal{R}_E^+$-module構造は本質的ではなさそうなので考えないことにする。
To ensure that the proof applies in both cases of $\Psi\Gamma_E^+$, $\Psi\Gamma_E^r$, we will omit the base of the tensor product in this proof. 
Since the way to extend the continuous semilinear action $\Gamma$ on $M$ is the same as in (1), it suffices to show that the action of $\psi$ uniquely extends to $M \widehat{\otimes} \mathcal{R}_E^{r'}$ by the equation (\ref{eq_psi_projection_formula}). 
%We show the case that $M$ is an object in $\Psi\Gamma_E^+$. 
%A proof of the other case is similar. 
Let $i \in [0, p-1]$ be an integer. 
The action of $\psi$ on $M$ induces a map 
\begin{equation}
\label{eq_p_semilinear_maps}
(1 + X)^i \varphi(\mathcal{R}_E^{r'/p}) \times M \longrightarrow \mathcal{R}_E^{r'} \widehat{\otimes} M, \quad ((1 + X)^i \varphi(r), m) \mapsto r\psi((1 + X)^i m). 
\end{equation}
%We equip the two factors of the source of (\ref{eq_p_semilinear_maps}) with structures of Fr\'echet $\mathcal{R}_E^+$-modules via $\varphi \colon \mathcal{R}_E^+ \xrightarrow{\sim} \varphi(\mathcal{R}_E^+) \subset \mathcal{R}_E^+$. 
%We also equip the target of (\ref{eq_p_semilinear_maps}) with structures of Fr\'echet $\mathcal{R}_E^+$-modules via the inclusion $\mathcal{R}_E^+ \hookrightarrow \mathcal{R}_E^{r'}$. 

Since the map (\ref{eq_p_semilinear_maps}) is $E$-bilinear, it can be uniquely extended to the continuous $E$-linear map 
\begin{equation}
\label{eq_p_linear_maps}
(1+X)^i \varphi(\mathcal{R}_E^{r'/p}) \widehat{\otimes} M 
%= (1+X)^i \varphi(\mathcal{R}_E^{r'/p}) \widehat{\otimes}_{\pi} M 
\longrightarrow \mathcal{R}_E^{r'} \widehat{\otimes} M.
\end{equation}

By taking the direct sum of the source of (\ref{eq_p_linear_maps}) for $i$ ranging integers in $[0, p-1]$, we have a continuous $E$-linear map 
\begin{equation}
\label{eq_psiaction_basechange}
\widetilde{\psi} \ \colon \ \mathcal{R}_E^{r'} \widehat{\otimes} M \ = \ \bigoplus_{i=0}^{p-1} (1+X)^i \varphi(\mathcal{R}_E^{r'/p}) \widehat{\otimes} M \longrightarrow \mathcal{R}_E^{r'} \widehat{\otimes} M, 
\end{equation}
such that the source and the target are equipped with structures of Fr\'echet $\mathcal{R}_E^+$-modules in the same way as in \ref{eq_p_semilinear_maps}. 
%We can easily check that the map \ref{} is well-defined. 
%The map (\ref{eq_psiaction_basechange}) induces a jointly continuous, in particular, separately continuous map $\widetilde{\psi} \colon \mathcal{R}_E^{r'} \times M \to \mathcal{R}_E^{r'} \widehat{\otimes} M$. 
It is easy to show that the action of $\psi$ on $M$ uniquely extends to $\widetilde{\psi}$ and this commutes with the uniquely extended semilinear action of $\Gamma$. 
This induced $\psi$-structure is compatible with (\ref{eq_ind_psi_action_phigamma}) by the construction. 

For (3), the continuity of the induced map $\mathcal{R}_E^{r'} \otimes_{\pi} M \to \mathcal{R}_E^{r'} \otimes_{\pi} M'$ follows from the construction of projective tensor products and it is uniquely extended to $\widetilde{f} \colon \mathcal{R}_E^{r'} \widehat{\otimes} M \to \mathcal{R}_E^{r'} \widehat{\otimes} M'$. 
It can be easily check that $\widetilde{f}$ commutes with the actions of $\psi$, $\Gamma$ which are constructed above. 
\end{proof}

Let $\Phi\Gamma_E^+$, $\Phi\Gamma_E^r$, $\Phi\Gamma_E$ denote the category of \emph{generalized} $(\varphi, \Gamma)$-modules over $\mathcal{R}_E^+$, $\mathcal{R}_E^r$, $\mathcal{R}_E$, respectively. 
For $m \in \mathbb{Z}_{\geq 1} \cup \{ \infty \}$, write $\Vect_{E_m} (\Gamma_E)$ for the category of $E_m$-vector spaces with semilinear $\Gamma_E$-actions. 
We also write $F(\varphi, \Gamma)_m$ for the category of additive functors from the abelian category $\Phi\Gamma_E$ (Lemma \ref{lem_genphigamma_abelian}) to the abelian category $\Vect_{E_m} (\Gamma_E)$. 
The category $F(\varphi, \Gamma)_m$ is also an abelian category. 

Let $\Hom_{E, \varphi, \Gamma} (-, -)$, (resp.\ $\Hom_{E, \psi, \Gamma} (-, -)$) denote the $E$-module of continuous homomorphisms of generalized $(\varphi, \Gamma)$-modules (resp.\ Fr\'echet $(\psi, \Gamma)$-modules) over $\mathcal{R}_E^+$, $\mathcal{R}_E^r$, $\mathcal{R}_E$ (resp.\ $\mathcal{R}_E^+$, $\mathcal{R}_E^r$). 
When $E$ is clear from the context, it is omitted as $\Hom_{\varphi, \Gamma} (-, -) = \Hom_{E, \varphi, \Gamma} (-, -)$, $\Hom_{\psi, \Gamma} (-, -) = \Hom_{E, \psi, \Gamma} (-, -)$. 
We introduce a generalization of the functors considered in \cite[\S 2.3]{BD19} to 
%the case of 
Fr\'chet $(\psi, \Gamma)$-modules. 
We note that for a $p$-adic Lie group $H$,  an object $\pi \in \Rep_E^{\la, c} (H)$, and a finite extension $L/E$, the completed (projective) tensor product $\pi \widehat{\otimes}_E L$ is an object in $\pi \in \Rep_L^{\la, c} (H)$. 

%R_E^r \otimes E_inftyはもはや有限表示ではないため、この上のgen phigammaを定義しておく。idealなどの結果はBezout性などよりわかりそうなので付け加えておく。

\begin{definition}
\label{def_functors_Falpha}
Fix a finite extension $E/\mathbb{Q}_p$. 
%Fix a finite extension $E/\mathbb{Q}_p$ and an object $\pi$ in the category $\Rep_E^{\la, c} (B(\mathbb{Q}_p))$. 
%Let $R$ be a Fr\'echet algebra $R = \mathcal{R}_E^+$ or $\mathcal{R}_E^r$. 
\begin{enumerate}
\item For a positive integer $m$, 
% and Fr\'echet $(\psi, \Gamma)$-module $M$ in $\Psi\Gamma_{E_m}^+$, 
%let $F_m \colon \Phi\Gamma_{E_m} \to \Vect_{E_m} (\Gamma_E)$ 
let $F_m \colon \Psi\Gamma_{E_m}^{+, \op} \to F(\varphi, \Gamma)_m$ be a functor defined as 
\[
M \mapsto \left( T \mapsto \varinjlim_{(r, f_r, T_r) \in I(T)} \Hom_{E_m, \psi, \Gamma} (M, T_r \otimes_E E_m) \right). 
\]
%For $r \in \mathbb{Q}_{>p-1}$, functors $F_m^r$ is similarly defined. 
\item For a positive integer $m$, 
%and an object $\pi \in \Rep_{E_m}^{\la, c} (B(\mathbb{Q}_p))$, 
let 
\[
M_{\alpha} \ \colon \ \bigoplus_{m \geq 1} \Rep_{E_m}^{\la, c} (B(\mathbb{Q}_p)) \ \longrightarrow \ \bigoplus_{m \geq 1} \Psi\Gamma_{E_m}^{\op}
\]
be a functor defined as  
\[
M_{\alpha} (\pi) \coloneqq (\pi^{\vee})_{\mathfrak{n}^{\alpha}}^{\sep}(\eta)^{N_m^{\alpha}} \cong (\pi[\mathfrak{n}^{\alpha}](\eta^{-1})_{N_m^{\alpha}})^{\vee}, 
\]
where $\pi$ is an object in $\Rep_{E_m}^{\la, c} (B(\mathbb{Q}_p))$ and the last isomorphism is obtained by \ref{eq_piveesepn}.  
\item For an integer $m$, let $F_{\alpha, m} \colon \Rep_E^{\la, c} (B(\mathbb{Q}_p)) \to F(\varphi, \Gamma)_m$ be a functor defined as 
\[
\pi \mapsto (F_m \circ M_{\alpha})(\pi \widehat{\otimes}_E E_m)
\]
\end{enumerate}
\end{definition}

%\begin{lemma}

%\end{lemma}

%\begin{proof}
%See \cite[Lemme 2.3.2]{BD19}. 
%\end{proof}

For a positive integer $m$ and an object $\pi$ in $\Rep_E^{\la, c} (B(\mathbb{Q}_p))$, we have a continuous surjective homomorphism of locally convex spaces of compact type
\[
(\pi[\mathfrak{n}^{\alpha}] \widehat{\otimes}_E E_m)(\eta^{-1})_{N_m^{\alpha}} \widehat{\otimes}_{E_m} E_{m+1} \twoheadrightarrow (\pi[\mathfrak{n}^{\alpha}])(\eta^{-1})_{N_{m+1}^{\alpha}} \widehat{\otimes}_E E_{m+1}, 
\]
which induces a continuous injective homomorphism of $\mathcal{R}_{E_{m+1}}^+$-modules 
\begin{equation}
\label{eq_Malpha_hatotimes_inj}
M_{\alpha} (\pi \widehat{\otimes}_E E_{m+1}) \hookrightarrow M_{\alpha}(\pi \widehat{\otimes}_E E_m) \widehat{\otimes} E_{m+1}. 
\end{equation}
which commutes with the actions of $\psi$ and $\Gamma$. 
The map (\ref{eq_Malpha_hatotimes_inj}) induces the maps 
\begin{align}
\label{eq_Homphigamma_basechange}
\Hom_{\psi, \Gamma} (M_{\alpha} (\pi \widehat{\otimes}_E E_m), T_r \widehat{\otimes}_E E_m) &\hookrightarrow \Hom_{\psi, \Gamma} (M_{\alpha} (\pi \widehat{\otimes}_E E_m) \widehat{\otimes}_{E_m} E_{m+1}, T_r \widehat{\otimes}_E E_{m+1}) \notag \\ 
&\to \Hom_{\psi, \Gamma} (M_{\alpha} (\pi \widehat{\otimes}_E E_{m+1}), T_r \widehat{\otimes}_E E_{m+1})
%Hom下の$E_m$などははみでるため省略。
\end{align}
for a $(\varphi, \Gamma)$-module $T_r$ over $\mathcal{R}_E^r$ for $r \in \{ + \} \cup \mathbb{Q}_{>p-1}$. 
The composite of (\ref{eq_Homphigamma_basechange}) induces a map $F_{\alpha, m} (\pi) \to F_{\alpha, m+1} (\pi)$, which is $\Gamma_E$-semilinear by \cite[Lemme 2.3.2]{BD19}. 

\begin{definition}
Let $F_{\alpha} = F_{\alpha, \infty} \colon \Rep_E^{\la, c} (B(\mathbb{Q}_p)) \to F(\varphi, \Gamma)_{\infty}$ be a functor defined as 
\[
\pi \mapsto \varinjlim_{m \to +\infty} F_{\alpha, m} (\pi). 
\]
\end{definition}

We note that the functor $F_{\alpha}$ does not depend on the data $(\iota_{\alpha}, \eta, (N_m)_{\geq 0})$ by \cite[Proposition 2.3.5]{BD19}. 

\begin{definition}
\label{def_Fphigamma_representability}
For $m \in \mathbb{Z}_{\geq 1} \cup \{ \infty \}$ and a character $\chi \colon \Gamma_E \to E^{\ast}$, we say that an object $A \in F(\varphi, \Gamma)_m$ is \emph{representable} (resp.\ \emph{$\chi$-representable}) if there exist a generalized $(\varphi, \Gamma)$-module $D$ over $\mathcal{R}_E$ such that for all generalized $(\varphi, \Gamma)$-modules $T$ over $\mathcal{R}_E$, there is a functorial isomorphisms of $E_m$-vector spaces $A(T) \cong E_m \otimes_E \Hom_{\varphi, \Gamma} (D, T)$ (resp.\ $A(T) \cong E_m (\chi) \otimes_E \Hom_{\varphi, \Gamma} (D, T)$), which are equivariant for the actions of $\varphi$, $\Gamma$ (resp.\ $\varphi$, $\Gamma$, $\Gamma_E$). 
\end{definition}

The following lemmas are often used in Section \ref{sec_Fpsigamma}. %,\ref{sec_partial_adjunction}. 

\begin{lemma}
\label{lem_representability_left_exact}
Let $m \in \mathbb{Z}_{\geq 1} \cup \{ \infty \}$ and $\chi \colon \Gamma_E \to E^{\ast}$ be a character. 
The functor $F_{\alpha, m}$ is left exact.
Moreover, for a morphism $\pi \to \pi'$ in $\Rep_E^{\la, c} (B(\mathbb{Q}_p))$, if $F_{\alpha, m} (\pi)$ and $F_{\alpha, m} (\pi')$ are representable (resp.\ $\chi$-representable), the object $F_{\alpha, m} (\pi'')$ in $F(\varphi, \Gamma)_m$ where $\pi'' = \ker(\pi \to \pi')$ is also representable (resp.\ $\chi$-representable). 
%This claim holds true even if $F_{\alpha, m}$ is replaced with $F_m$ for $m \in \mathbb{Z}_{\geq 1}$. (こちらはabelianではない)
\end{lemma}

\begin{proof}
See the proof of \cite[Proposition 2.3.3]{BD19}. 
\end{proof}

\begin{lemma}
\label{lem_Falpha_independent}
The functor $F_{\alpha}$ does not depend on the choices of the data 
\[
((\iota_{\alpha})_{\alpha \in S}, \eta, (N_m)_{m \geq 0})
\]
up to natural isomorphisms. 
\end{lemma}

\begin{proof}
See \cite[Proposition 2.3.5]{BD19}. 
\end{proof}

\begin{remark}
\label{rem_additive_char_Einfty}
If $\eta, \eta' \colon \mathbb{Q}_p \to E_{\infty}^{\ast}$ are additive characters, there exists an element $a \in \mathbb{Q}_p^{\ast}$ such that $\eta' = \eta(a(-))$ (cf.\ \cite[\S 1.7]{BH06}). 
In particular, if the aim is to observe $F_{\alpha} (\pi)$ and it is not necessary to consider the structure of each $M_{\alpha} (\pi \widehat{\otimes}_E E_m)$, then we may assume that $\eta$ is trivial on $\mathbb{Z}_p$ by Lemma \ref{lem_Falpha_independent}. 
\end{remark}

%2.3.1 (iv)
\begin{lemma}
\label{lem_Homphigamma_Hompsigamma}
Let $r \in \{ +, \emptyset \} \cup \mathbb{Q}_{> p-1}$ and $D_r$, $D'_r$ be generalized $(\varphi, \Gamma)$-modules over $\mathcal{R}_E^r$. 
Then the natural map 
\[
\Hom_{\varphi, \Gamma} (D_r, D'_r) \longrightarrow \Hom_{\psi, \Gamma} (D_r, D'_r)
\]
is an isomorphism. 
\end{lemma}

\begin{proof}
This follows from the argument of \cite[Remarque 2.3.1 (iv)]{BD19}. 
%We will now explain this in detail. 
\end{proof}

%gen $K$ caseではmultivariable $(\varphi, \Gamma)$を用いて同様の結果が示せることが期待されることのremark. 

%EJ moduleとの関係の説明。

\subsection{A relation between $M_{\alpha}$ and Emerton--Jacquet functors}
\label{subsec_relation_EJ}
%$\eta$の仮定は4節などでも行いたいが、この小節でも最初に言及しておくべきか。

We associate the functors $F_{\alpha}$ with the Emerton--Jacquet functor. This observation will be used in later sections. 
In this subsection, we assume that $\eta \colon \mathbb{Q}_p \to E_{\infty}^{\ast}$ is trivial on $\mathbb{Z}_p$ (cf.\ Remark \ref{rem_additive_char_Einfty}). 

We recall the construction of the Emerton--Jacquet functor (\cite{Eme06a}. See also e.g., \cite[\S 3.1]{Lee22}). 
Let $P = P_I$ (resp.\ $N = N_I$, $M = M_I$) be a parabolic subgroup (resp.\ unipotent subgroup, Levi subgroup) of $G$ associated with a subset of simple roots $I \subset R^+$. 
Let $Z_G$, $Z_M$ be the center of $G$ and $M$, respectively. 
Let $\widehat{Z}_M$ be the strictly quasi-Stein rigid analytic space of locally analytic character of $Z_M$ (cf.\ \cite[Proposition 6.4.5]{Eme17}). 
Write $C^{\an} (\widehat{Z}_M, E)$ for the Fr\'echet--Stein algebra of $E$-valued rigid analytic functions on $\widehat{Z}_M$. 
Let 
\[
M^+ \coloneqq \{ m \in M(\mathbb{Q}_p) \ | \ m N_0 m^{-1} \subset N_0 \}
\]
be a submonoid of $M(\mathbb{Q}_p)$, which is also a 
%paracompact 
locally $\mathbb{Q}_p$-analytic variety. 
Also let $Z_M^+ \coloneqq M^+ \cap Z_M (\mathbb{Q}_p)$ be a submonoid of $Z_M (\mathbb{Q}_p)$. 

%Let $\Rep_E^{\la, c, z} (Z_M)$ alg grp, p-adic lieの表記がまぎらわしいのでこれは導入しない。

For an object $V$ in the category $\Rep_E^c (Z_M^+)$, the \emph{finite slope part} of $V$ is defined to be 
\[
V^{\fs} \coloneqq \mathcal{L}_{b, Z_M^+} (C^{\an} (\widehat{Z}_M, E), V). 
\]

%とりあえずEJ functorの定義にはN_0のみを使えばよさそうだが、Eme06cの議論とのcompatibilityにおけるN_mもIwasawa decompositionより成立しそう。
%N_0の取り方によらない説明をすればひとまずよさそう。

\begin{definition}
The \emph{Emerton--Jacquet functor} $J_P \colon \Rep_E^{\la, c} (P(\mathbb{Q}_p)) \to \Rep_E^c (M(\mathbb{Q}_p))$ is defined as 
\[
V \mapsto (V^{N_0})^{\fs} \coloneqq \mathcal{L}_{b, Z_M^+} (C^{\an} (\widehat{Z}_M, E), V^{N_0}). 
\]
We call $J_P (V)$ the \emph{Emerton--Jacquet module of $V$}. 
\end{definition}

We note that the image of the functor $J_P$ is in fact in the category $\Rep_E^{\la, c} (M(\mathbb{Q}_p))$ by \cite[Proposition 3.4.6]{Eme06a}. 
In addition, the definition of Emerton--Jacquet modules does not depend on the compact open subgroup $N_0 \subset N(\mathbb{Q}_p)$, up to the isomorphism induced from the Hecke projection \cite[Proposition 3.4.10]{Eme06a}. 

%sepを取って定式化する必要がある。
\begin{proposition}
\label{prop_Malpha_modX}
Suppose that $\eta \colon \mathbb{Q}_p \to E_{\infty}^{\ast}$ is trivial on $\mathbb{Z}_p$ . Let $\alpha \in R$ be a simple root of $(G, B, T)$ and $\pi$ be an object in $\Rep_E^{\la, c} (B(\mathbb{Q}_p))$. 
Then we have a natural isomorphism 
\[
(M_{\alpha} (\pi) \otimes_{\mathcal{R}_E^+} \mathcal{R}_E^+ / (X))^{\sep} \cong (\pi^{N_0})^{\vee}. 
\]
In particular, we have 
\[
((M_{\alpha} (\pi) \otimes_{\mathcal{R}_E^+} \mathcal{R}_E^+ / (X))^{\sep, \vee})^{\fs} \cong J_B (\pi). 
\]
\end{proposition}

\begin{proof}
The natural surjections 
\[
\pi[\mathfrak{n}^{\alpha}](\eta) \twoheadrightarrow \pi[\mathfrak{n}^{\alpha}](\eta)_{N_0^{\alpha}} \twoheadrightarrow \pi[\mathfrak{n}^{\alpha}](\eta)_{N_0}
\]
induces the natural isomorphisms 
\begin{equation}
\label{eq_N0invariants_cong}
%J_B (\pi) = 
\pi^{N_0} = \pi(\eta)^{N_0} = \pi[\mathfrak{n}^{\alpha}](\eta)^{N_0} \cong (\pi[\mathfrak{n}^{\alpha}](\eta)_{N_0^{\alpha}})^{N_0} 
%\cong (\pi[\mathfrak{n}^{\alpha}](\eta)_{N_0})^{N_0} 
\cong \pi[\mathfrak{n}^{\alpha}](\eta)_{N_0}
\end{equation}
since taking invariant vectors under actions of compact groups in a category of smooth representations is exact. 
In particular, we have 
\[
((\pi[\mathfrak{n}^{\alpha}](\eta)_{N_0^{\alpha}})^{N_0 / N_0^{\alpha}})^{\vee} = ((\pi[\mathfrak{n}^{\alpha}](\eta)_{N_0^{\alpha}})^{N_0})^{\vee} \cong (\pi^{N_0})^{\vee}. 
\]

%The fourth term of (\ref{eq_N0invariants_cong}) can be written as $(\pi[\mathfrak{n}^{\alpha}](\eta)_{N_0^{\alpha}})^{N_0}  = (\pi[\mathfrak{n}^{\alpha}](\eta)_{N_0^{\alpha}})^{N_0 / N_0^{\alpha}}$. 
%Thus the actions of $N_0$ on the objects in (\ref{eq_N0invariants_cong}) is trivial by the assumption on $\eta$. 

Recall that $\pi[\mathfrak{n}^{\alpha}](\eta)_{N_0^{\alpha}}$ is equipped with the structure of $D^{\la} (N_0 / N_0^{\alpha}, E)$-module. 
%$D^{\la} (\mathbb{Z}_p, E) \cong$
By the Schneider--Teitelbaum duality, taking $(N_0 / N_0^{\alpha})$-invariant of $\pi[\mathfrak{n}^{\alpha}](\eta)_{N_0^{\alpha}}$ corresponds to taking the Hausdorff quotient of an $(N_0 / N_0^{\alpha})$-coinvariant $(\pi[\mathfrak{n}^{\alpha}](\eta)_{N_0^{\alpha}})^{\vee}$. 
%Then for a topological $D^{\la} (N_0 / N_0^{\alpha}, E) \cong \mathcal{R}_E^+$-module $M$ (see (\ref{eq_Amice_isomorphism})), it suffices to show that $(M_{N_0 / N_0^{\alpha}})^{\sep} \cong M \otimes_{\mathcal{R}_E^+} \mathcal{R}_E^+ / (X)$. 
The assertion follows from $((N_0 / N_0^{\alpha}) - 1) M = XM$ for a topological $D^{\la} (N_0 / N_0^{\alpha}, E) \cong \mathcal{R}_E^+$-module 
$M$ by (\ref{eq_Robba_gamma_action}), (\ref{eq_Robba_varphi_action}), (\ref{eq_Amice_isomorphism}). 
%By the isomorphism (\ref{eq_Amice_isomorphism}). 
\end{proof}

%Let $F(\varphi, \Gamma)_+$ be the category of additive functors from the abelian category $\Phi\Gamma_E^+$ to the category $\Vect_E$ of $E$-vector spaces. 
%We define the finite slope part analog of the functors $F_m$ in Definition \ref{def_functors_Falpha} (1). 
%We will examine the relationship between the analog and the Emerton--Jacquet functors from the next section onward.

%fs partを$\mathcal{R}_E^+$上のgeneralized phigammaに関する$F_{\alpha}$のanalogとして定義する。
%representabilityはやはりGamma_E作用を考えることにする(EJと対応させることが目的なら無視してよさそう？)。

%結局fs BDは\mathcal{R}_E^+上で完結するpartとして与えておいて、EJが有限次元の今回使う状況ではこれで十分なので、一旦定義だけ書いておく。

\section{%Finiteness
%Representability of the image of finite length Orlik-Strauch representations
%epresentability for some finite length locally analytic representations
Fr\'echet $(\psi, \Gamma)$-modules
}
\label{sec_Fpsigamma}

%流れを書く。
In this section, we show pro-representability of general Fr\'echet $(\psi, \Gamma)$-modules over $\mathcal{R}_E^+$ or $\mathcal{R}_E^r$. 
We also show some lemmas which will be applied in the latter sections. 

\subsection{%Main properties of Fr\'echet $(\psi, \Gamma)$-modules
Pro-representability of Fr\'echet $(\psi, \Gamma)$-modules}
\label{subsec_prorep_Fpsigamma}

In this subsection, let $r \in \mathbb{Q}_{> p-1}$ and let $(R, R')$ be one of $(\mathcal{R}_E^+, \mathcal{R}_E^+)$, $(\mathcal{R}_E^r, \mathcal{R}_E^{pr})$, $(\mathcal{R}_E, \mathcal{R}_E)$. 
We deduce important properties of Fr\'echet $(\psi, \Gamma)$-modules, which will be applied in the latter sections. 

%\begin{definition}
%Let $M$ be an $R$-module and $N \subset M$ be an $R$-submodule. 
%We say that $N$ is \emph{saturated in $M$} if $M/N$ is torsion-free. 
%When $M$ is clear from the context, we say that $N$ is saturated if $N$ is saturated in $M$. 
%\end{definition}

%If $D$ is a generalized $(\varphi, \Gamma)$-module $D$ over $R$ and $M \subset D$ is an $R$-submodule which is $(\psi, \Gamma)$-stable, $M$ is not necessarily a $(\varphi, \Gamma)$-submodule (i.e.\ the induced $\varphi$-action on $M \otimes_R \mathcal{R}_E \subset D \otimes_R \mathcal{R}_E$ is not necessarily stable). 
%However, we have the following lemma. 

%Lem 2.4などがあるためphigamma submoduleの説明は行わなくてよさそうか。
\begin{lemma}
\label{lem_MsubphiM}
Let $D$ be a generalized $(\varphi, \Gamma)$-module over $R$. 
If $M \subset D$ is a $R$-submodule which is stable under the actions of $\psi$, then we have an inclusion $R' \cdot M \subset R' \cdot \varphi(M)$. 
\end{lemma}

\begin{proof}
We prove in the case $R = \mathcal{R}_E^r$ and the other cases are similar. 
%We have a $\mathcal{R}_E^{pr}$-submodule 
%\[
%\mathcal{R}_E^{pr} \cdot \varphi(M) \subset \mathcal{R}_E^{pr} \otimes_{\varphi, \mathcal{R}_E^r} D \overset{(\mathrm{id} \otimes \varphi)}{\overset{\sim}{\xrightarrow{\hspace{0.5cm}}}} \mathcal{R}_E^{pr} \otimes_{\mathcal{R}_E^r} D. 
%\]
%Then we can compute as 
%\[
%M = \psi(\mathcal{R}_E^{pr} \cdot \varphi(M)) \subset \psi(\mathcal{R}_E^{pr} \otimes_{\mathcal{R}_E^r} D)
%\]
%by (\ref{eq_ind_psi_action_phigamma}), (\ref{eq_projection_formula}). 
Let $y \in M \otimes_{\mathcal{R}_E^r} \mathcal{R}_E^{pr}$ be an element. 
It can be written as 
\[
\displaystyle y = \sum_{i=0}^{p-1} (1 + X)^i \varphi(x_i) \in \mathcal{R}_E^{pr} \otimes_{\mathcal{R}_E^r} D \overset{(\mathrm{id} \otimes \varphi)}{\overset{\sim}{\xleftarrow{\hspace{0.5cm}}}} \mathcal{R}_E^{pr} \otimes_{\varphi, \mathcal{R}_E^r} D
\]
for $x_i \in D$ by (\ref{eq_Robbapr_decomp}). 
On the other hand, we have $(1 + X)^{-i} y \in M$ and $\psi((1 + X)^{-i} y) = x_i$ for each integer $0 \leq i \leq p-1$, equipping $\mathcal{R}_E^{pr} \otimes_{\mathcal{R}_E^r} D$ with the induced $\psi$-structure by Lemma \ref{lem_Frechet_psigamma_basechange}. 
Since $M$ is $\psi$-stable, we have $x_i \in M$. 
Therefore, it follows that $M \subset \mathcal{R}_E^{pr} \cdot \varphi(M)$ and thus $\mathcal{R}_E^{pr} \cdot M \subset \mathcal{R}_E^{pr} \cdot \varphi(M)$. 
\end{proof}

%やはり[Ber02b, 1.2]などを参考にすると、phi-envelopを考えることが必要である。

By (\ref{eq_ind_psi_action_phigamma}) and e.g., \cite[Lemma I.3.2]{Ber02b}, an $R$-submodule which is stable under the actions of $\psi$ and $\Gamma$ is not necessarily stable under the action of $\varphi$. 
For a generalized $(\varphi, \Gamma)$-module $D$ and an $R$-submodule $M \subset D$, we say $M$ is \emph{$(\psi, \Gamma)$-submodule} of $D$ if $M$ is stable under the actions of $\psi$, $\Gamma$. 
%無限生成なものは一旦扱わない方針としてFrechetなもののみを実質的に考えられそうだが、ここでは一般のpsigamma subを考えることにする。
We will attach a $(\varphi, \Gamma)$-submodule $\Phi(M) \subset D$ which is generated by $M$. 

\begin{definition}
Let $D$ be a $(\varphi, \Gamma)$-module over $R$, and $M \subset D$ be a $(\psi, \Gamma)$-submodule. 
%If $R$ is $\mathcal{R}_E^+$ or $\mathcal{R}_E$, 
We define a \emph{$\varphi$-envelop} $\Phi(M)$ of $M$ in $D$ to be the minimal $(\varphi, \Gamma)$-submodule of $D$ which contains $M$. 
%一旦R^rなどではRへのbase changeのphi化からdescendしたものとして定義。 
\end{definition}

Note that we have $\Phi(M) = D \cap \Phi(M \otimes_R \mathcal{R}_E)$. 
%if $R = \mathcal{R}_E^r$, 
In addition, if $R = \mathcal{R}_E^+$ or $\mathcal{R}_E$, we have $\Phi(M) = \bigcup_{k=1}^{\infty} \varphi^k (M)$ by (\ref{eq_projection_formula}). 

\begin{definition}
\label{def_embpsigamma}
Let $M$ be a Fr\'echet $(\psi, \Gamma)$-module over $R$. 
We say that $R$ is \emph{embeddable} if there is a $(\varphi, \Gamma)$-module $D$ over $R$ and a continuous injective $R$-linear map $M \hookrightarrow D$ which is equivariant for the actions of $\psi$ and $\Gamma$. 
Let $\Psi\Gamma_E^{+, \ebd}$, (resp.\ $\Psi\Gamma_E^{r, \ebd}$) denote the category of embeddable objects in $\Psi\Gamma_E^{+}$, (resp.\ $\Psi\Gamma_E^{r}$). 
\end{definition}

%In what follows, we set $? \in \{ + \} \cup \mathbb{Q}_{>p-1}$. 

\begin{lemma}
\label{lem_psigamma_map_phi_extend}
Let $D$, $D'$ be generalized $(\varphi, \Gamma)$-modules over $R$ and $M \subset D$, $M' \subset D'$ be $(\psi, \Gamma)$-stable $R$-submodules. 
If $f \colon M \to M'$ is a $(\psi, \Gamma)$-equivariant homomorphism of $R$-modules, the association 
\[
\sum_j a_j \varphi(m_j) \mapsto \sum_j a_j \varphi(f(m_j)), \quad (a_j \in R', \ m_j \in M)
\]
uniquely induces a well-defined $(\psi, \Gamma)$-equivariant homomorphism of $R'$-modules $\widetilde{f} \colon R' \cdot \varphi(M) \to R' \cdot \varphi(M')$. 

Moreover, 
%if $R' \cdot M \subset R' \cdot \varphi (M)$, 
the extended map $\widetilde{f}$ is compatible with $f' \coloneqq R' \widehat{\otimes} f$ in Lemma \ref{lem_Frechet_psigamma_basechange} (3) on the $(\psi, \Gamma)$-submodule $(R' \cdot M') \cap (R' \cdot \varphi(M'))$. 
\end{lemma}

\begin{proof}
Since the uniqueness is obvious and $(\psi, \Gamma)$-equivariance follows from (\ref{eq_ind_psi_action_phigamma}), (\ref{eq_projection_formula}) and that the actions $\varphi$ and $\Gamma$ are commutative, it suffices to show well-definedness of $\widetilde{f}$. 

Let $a_j \in R'$ and $m_j \in M$ for a finite set $J$ and each $j \in J$, such that $\displaystyle \sum_j a_j \varphi(m_j) = 0$. 
We will show that 
\[
y \coloneqq \sum_j a_j \varphi(f(m_j)) = 0 \in R' \cdot \varphi(M'). 
\]
For any $c \in R'$, we have 
\begin{equation}
\label{eq_psicY=0}
\psi(cy) = \sum_j \psi(ca_j)f(m_j) = f \left( \sum_j \psi(ca_j) m_j \right) = f \left( \psi \left( \sum_i ca_j \varphi(m_j) \right) \right) = 0
\end{equation}
since $f$ is $R$-linear and $\psi$-equivariant. 
Recall that $y \in R' \cdot \varphi(M')$ can be written as 
\[
y = \sum_{i=0}^{p-1} (1 + X)^i \varphi(y_i)
\]
for $y_i \in M'$ by (\ref{eq_Robbapr_decomp}). 
Then it follows that all $y_i$ are zero by (\ref{eq_psicY=0}) and thus $y = 0$. 

We verify the last assertion of the lemma. 
Let $y' \coloneqq \widetilde{f}(m) - f'(m)$ for $m \in (R' \cdot M') \cap (R' \cdot \varphi(M'))$. 
Then we have 
\[
\psi(c\widetilde{f}(m)) = f'(\psi(cm)) = \psi(cf'(m))
\]
for any $c \in R'$. 
Hence, it follows that $\psi(cy') = 0$ for any $c \in R'$. 
Then we obtain $\psi(y') = 0$ by the same argument as above. 
\end{proof}

\begin{proposition}
\label{prop_psigamma_map_phi_envelop}
%\Psi\Gamma^embのphi化も一意。
Let $D$, $D'$ be generalized $(\varphi, \Gamma)$-modules over $R$ and $M \subset D$, $M' \subset D'$ be 
%$(\psi, \Gamma)$-stable $R$-submodules 
$(\psi, \Gamma)$-submodules such that $\Phi(M) = D$ and $\Phi(M') = D'$. 
If $f \colon M \to M'$ is a $(\psi, \Gamma)$-equivariant $R$-homomorphism, $f$ is uniquely extended to a morphism of generalized $(\varphi, \Gamma)$-modules $\Phi(f) \colon D \to D'$. 
\end{proposition}

\begin{proof}
By Lemma \ref{lem_psigamma_map_phi_extend} and Lemma \ref{lem_Frechet_psigamma_basechange} (3), we have a unique morphism of Fr\'echet $(\psi, \Gamma)$-modules $\mathcal{R}_E \cdot \varphi^i (M) \to \mathcal{R}_E \cdot \varphi^i (M')$ for $i \in \mathbb{Z}_{\geq 1}$, which are induced from $f$. 
On the other hand, Lemma \ref{lem_MsubphiM} shows that $\mathcal{R}_E \cdot \varphi^{i-1}(M) \subset \mathcal{R}_E \cdot \varphi^i (M)$ for each $i \in \mathbb{Z}_{\geq 1}$. 
By induction on $i$, the induced map 
\begin{equation}
\label{eq_phiinfty_extension_RE}
\mathcal{R}_E \cdot \bigcup_{i=1}^{\infty} \varphi^i (M) \to \mathcal{R}_E \cdot \bigcup_{i=1}^{\infty} \varphi^i (M')
\end{equation}
is well-defined and compatible with the base change of $f$. 
By taking the restriction of the map (\ref{eq_phiinfty_extension_RE}) to $D$, we have a map $\Phi(f) \colon D \to D'$. 
\end{proof}

%topologicalな文脈でなくてもよさそうであるが、embeddableの定義などより、以下の定式化が簡潔。
\begin{corollary}
\label{cor_phienv_isom}
Let $M$, $M'$ be embeddable Fr\'echet $(\psi, \Gamma)$-modules over $R$. 
Suppose that generalized $(\psi, \Gamma)$-modules $D$, $D'$, and injective $(\psi, \Gamma)$-equivariant continuous $R$-homomorphisms $M \hookrightarrow D$ and $M' \hookrightarrow D'$ are given. 
If there is an $(\psi, \Gamma)$-equivariant isomorphism of $R$-modules $f \colon M \xrightarrow{\sim} M'$, it is uniquely extended to an isomorphism of $(\varphi, \Gamma)$-modules $\Phi(M) \xrightarrow{\sim} \Phi(M')$. 
\end{corollary}

\begin{proof}
We note that $\Phi(M) \subset D$ and $\Phi(M') \subset D'$. 
Also we may assume $\Phi(M) = D$ and $\Phi(M') = D'$. 
Proposition \ref{prop_psigamma_map_phi_envelop} shows that $f$, $f^{-1}$ are uniquely extended to morphisms of $(\varphi, \Gamma)$-modules $\Phi(f) \colon D \to D'$ and $\Phi(f^{-1}) \colon D' \to D$, respectively. 
Then the composites $\Phi(f^{-1}) \circ \Phi(f)$ and $\Phi(f) \circ \Phi(f^{-1})$ are the unique maps of $(\varphi, \Gamma)$-modules, which are the unique extensions of identity maps $\mathrm{id}_M$, $\mathrm{id}_{M'}$. 
Therefore, both of the composites are the identities so that $\Phi(f) \colon \Phi(M) \to \Phi(M')$ is an isomorphism. 
\end{proof}

\begin{corollary}
\label{cor_phienv_represent}
For an embeddable Fr\'echet $(\psi, \Gamma)$-module $M$ over $R$ and its fixed $\varphi$-envelop $\Phi(M)$ with respect to a continuous $(\psi, \Gamma)$-equivariant embedding to a generalized $(\varphi, \Gamma)$-module, there are functorial isomorphisms for generalized $(\varphi, \Gamma)$-modules $D$:
\begin{equation}
\label{eq_phienv_Hom_isom}
\Hom_{\varphi, \Gamma} (\Phi(M), D) \xrightarrow{\sim} \Hom_{\psi, \Gamma} (M, D). 
\end{equation}
\end{corollary}

\begin{proof}
This is verified by that an inverse of (\ref{eq_phienv_Hom_isom}) is constructed by Proposition \ref{prop_psigamma_map_phi_envelop} in the case that $M'$ is the image of each element of $\Hom_{\psi, \Gamma} (M, D)$. 
\end{proof}

By Corollary \ref{cor_phienv_isom}, we can define $\varphi$-envelops of embeddable Fr\'echet $(\psi, \Gamma)$-modules as follows. 

\begin{definition}
\label{def_embpsigamma_phienv}
%\Psi\Gamma^embのphi化
%同型類で定義するが、abuse of notationである埋め込みを固定して具体的に取る場合もある。
Let $M$ be an embeddable Fr\'echet $(\psi, \Gamma)$-module and $M \hookrightarrow D$ is a $(\psi, \Gamma)$-equivariant embedding in a generalized $(\varphi, \Gamma)$-module $D$. 
We define a \emph{$\varphi$-envelop} of $M$ to be the isomorphism class of the $(\varphi, \Gamma)$-module $\Phi(M) \subset D$. 

Although this is an abuse of notation, $\Phi(M)$ for a fixed $M \hookrightarrow D$ is sometimes referred to as a \emph{$\varphi$-envelop} of $M$.
\end{definition}

\begin{lemma}
\label{lem_phienv_modX_isom}
For an embeddable Fr\'echet $(\psi, \Gamma)$-module $M$ over $\mathcal{R}_E^+$, the modulo $(X)$ reduction $M/XM \to \Phi(M)/X\Phi(M)$ of the map into the $\varphi$-envelop $M \hookrightarrow \Phi(M)$ and its Hausdorff quotient $(M/XM)^{\sep} \to (\Phi(M)/X\Phi(M))^{\sep}$ are topological isomorphisms. 
\end{lemma}

\begin{proof}
This follows from the construction of $\varphi$-envelops and that the induced morphism $M \to \varphi(M)$ of $\mathcal{R}_E^+$-modules from the $\varphi$-action on a generalized $(\varphi, \Gamma)$-module $D$ in which $M$ is continuously embedded. 
\end{proof}

In this subsection, we hereafter set $(\mathcal{C}, \mathcal{D})$ to be a pair of categories either $(\Psi\Gamma_E^{+, \ebd}, \Phi\Gamma_E^+)$ or $(\Psi\Gamma_E^{r, \ebd}, \Phi\Gamma_E^r)$. 
Note that the category $\mathcal{D}$ has finite limits. 
%of generalized $(\varphi, \Gamma)$-modules have finite limits. 
In addition, the categories of Fr\'echet $(\psi, \Gamma)$-modules $\Psi\Gamma_E^+$, $\Psi\Gamma_E^r$ have finite limits since so does the category of Fr\'echet spaces over $E$. 
For a diagram $\mathfrak{J}$ in $\mathcal{C}$, a \emph{$\varphi$-envelop} $\Phi(\mathfrak{J})$ of $\mathfrak{J}$ can be similarly defined as Definition \ref{def_embpsigamma_phienv} by Corollary \ref{cor_phienv_isom}. 
We also write $\Phi(\mathfrak{J})$ a representative of the isomorphism class of the $\varphi$-envelop of $J$. 
More generally, by the construction of $\varphi$-envelops, we obtain a (non-canonical) functor $\mathcal{C} \to \mathcal{D}$ given by $\varphi$-envelops and fixing each representative of isomorphism class of $(\varphi, \Gamma)$-module in their images. 
We also write the functor as $\Phi \colon \mathcal{C} \to \mathcal{D}$. 

%\begin{lemma}
%\label{lem_genphigamma_finite_limit}
%The category of generalized $(\varphi, \Gamma)$-modules has finite limits. 
%genphigammaのfinite limit (oplus, eq)
%\end{lemma}

\begin{lemma}
\label{lem_embeddable_finite_limits}
%emb objectは(全射)図式のfinite limitで閉じている。
%In the category $\mathcal{C} = \Psi\Gamma_E^{+, \ebd}$ or $\Psi\Gamma_E^{r, \ebd}$, a
%Any finite diagram $J$ in the category $\mathcal{C}$ 
%where every morphisms are surjective, 
%has a limit in $\mathcal{C}$. 
The category $\mathcal{C}$ is closed under finite limits of Fr\'echet $(\psi, \Gamma)$-modules. 
\end{lemma}

\begin{proof}
Since the categories $\Psi\Gamma_E^+$, $\Psi\Gamma_E^r$ have finite limits, it suffices to show that each limit of finite diagrams $\mathfrak{J}$ of embeddable objects in categories of Fr\'echet $(\psi, \Gamma)$-modules is embeddable. 
We have a $\varphi$-envelop $\Phi(\mathfrak{J})$ of $\mathfrak{J}$ as above and a monomorphism of diagrams $\mathfrak{J} \hookrightarrow \Phi(\mathfrak{J})$. 
The morphism of diagrams has a limit 
\begin{equation}
\label{eq_finite_diagram_limit}
\varprojlim \mathfrak{J} \to \varprojlim \Phi(\mathfrak{J})
\end{equation}
in the category of Fr\'echet $(\psi, \Gamma)$-modules. 
The map (\ref{eq_finite_diagram_limit}) is injective because limits preserves kernels. 
Thus the limit $\varprojlim \mathfrak{J}$ is embeddable since the limit $\varprojlim \Phi(\mathfrak{J})$ inherits a structure of generalized $(\varphi, \Gamma)$-module. 
\end{proof}

\begin{lemma}
\label{lem_phienv_preserve_surj}
Taking $\varphi$-envelops of embeddable Fr\'echet $(\psi, \Gamma)$-modules preserves surjective morphisms. 
\end{lemma}

\begin{proof}
Let $f \colon M \twoheadrightarrow M'$ be a surjective morphism of embeddable Fr\'echet $(\psi, \Gamma)$-modules. 
Its $\varphi$-envelop $\Phi(f) \colon \Phi(M) \twoheadrightarrow \Phi(M')$ is a morphism of generalized $(\varphi, \Gamma)$-modules, whose image contains $M'$ by the construction. 
Hence, the image of $\Phi(f)$ is $\Phi(M')$. 
\end{proof}

\begin{lemma}
\label{lem_intersection_preserve_left_exact}
Let $\mathcal{S} = (0 \to A \xrightarrow{f} B \xrightarrow{g} C)$ be an exact sequence of abelian groups. 
If $A', A'' \subset A$, $B', B'' \subset B$, $C', C'' \subset C$ are subgroups and $(0 \to A' \xrightarrow{f'} B' \xrightarrow{g'} C')$ and $(0 \to A'' \xrightarrow{f''} B'' \xrightarrow{g''} C'')$ are exact sequences compatible with $\mathcal{S}$, the following sequence is also exact:
\[
(0 \to A' \cap A'' \xrightarrow{f' \cap f''} B' \cap B'' \xrightarrow{g' \cap g''} C' \cap C'').
\]
\end{lemma}

\begin{proof}
This follows from that fiber products in the category of sets preserves limits and images of injective maps. 
\end{proof}

\begin{proposition}
\label{prop_phienv_preserve_exactness}
Taking $\varphi$-envelops of embeddable Fr\'echet $(\psi, \Gamma)$-modules preserves strict exact sequences. 
\end{proposition}

\begin{proof}
Let $0 \to M \to N \to P \to 0$ be a strict exact sequence of embeddable Fr\'echet $(\psi, \Gamma)$-modules. 
We obtain the following commutative diagram 
\[
\xymatrix{
0 \ar[r] & M \ar[r] \ar@{^{(}->}[d] & N \ar[r] \ar@{^{(}->}[d] & P \ar[r] \ar@{^{(}->}[d] & 0 \\ 
0 \ar[r] & \Phi(M) \ar[r] & \Phi(N) \ar[r] & \Phi(P) \ar[r] & 0. 
}
\]
The lower horizontal sequence of the diagram is a colimit of the sequence 
\begin{equation}
\label{eq_seq_REphii-}
0 \to (\mathcal{R}_E \cdot \varphi^i (M)) \cap \Phi(M) \to (\mathcal{R}_E \cdot \varphi^i (N)) \cap \Phi(N) \to (\mathcal{R}_E \cdot \varphi^i (P)) \cap \Phi(P) \to 0
\end{equation}
with respect to $i$. 
The sequence 
\[
0 \to \mathcal{R}_E \cdot \varphi^i (M) \to \mathcal{R}_E \cdot \varphi^i (N) \to \mathcal{R}_E \cdot \varphi^i (P) \to 0
\]
is exact by \cite[Lemme 2.2.1]{BD19}. 
Then the left exactness of $\varphi$-envelops are obtained by Lemma \ref{lem_intersection_preserve_left_exact}. 
Finally, surjectivity of the map 
\[
(\mathcal{R}_E \cdot \varphi^i (N)) \cap \Phi(N) \to (\mathcal{R}_E \cdot \varphi^i (P)) \cap \Phi(P)
\]
in (\ref{eq_seq_REphii-}) follows from Lemma \ref{lem_phienv_preserve_surj}. 
Consequently, the sequence (\ref{eq_seq_REphii-}) is exact and the proposition follows. 
\end{proof}

\begin{corollary}
\label{cor_phienv_preserve_surjCart}
%全射fiber図式の保存。これはなくてもよさそうだが、fiber prodの明示的なrepを与える。
Taking $\varphi$-envelops of embeddable Fr\'echet $(\psi, \Gamma)$-modules preserves Cartesian diagrams whose morphisms are all surjective. 
\end{corollary}

\begin{proof}
It suffices to show that taking $\varphi$-envelops preserves (1) direct sums and (2) kernels of surjective morphisms. 
Since (1) is obvious, we show (2). 
Let $M \twoheadrightarrow M'$ be a surjective morphisms of embeddable Fr\'echet $(\psi, \Gamma)$-modules. 
Note that it is strict by open mapping theorem. 
Then the map between the $\varphi$-envelops $\Phi(M) \to \Phi(M')$ is also surjective by Proposition \ref{prop_phienv_preserve_exactness}. 
\end{proof}

\begin{definition}
%embeddable quotient 
Let $M$ be a Fr\'echet $(\psi, \Gamma)$-module over $R$. 
An \emph{embeddable quotient} of $M$ is a Hausdorff (Fr\'echet) quotient $N$ of $M$ as Fr\'echet $(\psi, \Gamma)$-modules over $R$, which is an embeddable Fr\'echet $(\psi, \Gamma)$-module. 
Let $\Psi\Gamma_M^{\ebd}$ denote the category of embeddable quotients of $M$ and continuous surjective quotient maps between them. 
\end{definition}

\begin{lemma}
\label{lem_psigammaebd_cofiltered}
%embeddable quotentはcofilteredである。
For a Fr\'echet $(\psi, \Gamma)$-module $M$ over $R$, the category $\Psi\Gamma_M^{\ebd}$ is cofiltered. 
\end{lemma}

\begin{proof}
Let $P = M/N$ and $P' = M/N'$ for $(\psi, \Gamma)$-stable closed $R$-submodules $N, N' \subset M$ be embeddable quotients of $M$. 
%Let 
%\[
%Q \coloneqq \varprojlim(M/N \twoheadrightarrow (M/(N + N'))^{\sep} \twoheadleftarrow M/N')
%\]
%be a fiber product of topological $R$-modules. 
%$Q$ is naturally equipped with a structure of Fr\'echet $(\psi, \Gamma)$-module over $R$. 
We have the following fiber product of topological vector spaces:
\[
M/(N \cap N') = \varprojlim(M/N \twoheadrightarrow M/(N + N') \twoheadleftarrow M/N'). 
\]
We have also an injective continuous map of Fr\'echet $(\psi, \Gamma)$-modules $M/(N \cap N') \to M/N \oplus M/N'$. 
%(Moreover, the inclusion $M/(N \cap N') \subset Q$ is dense by the construction). 
Thus, the lemma follows from that $M/(N \cap N')$ is embeddable by Lemma \ref{lem_embeddable_finite_limits} and Corollary \ref{cor_phienv_preserve_surjCart}. 
%We have a strict exact sequence of Fr\'echet $(\psi, \Gamma)$-modules 
%%\[
%0 \to N/(N \cap N') \to M/(N \cap N') \to M/N \to 0. 
%\]
\end{proof}

Let $\pro$-$\mathcal{D}$ denote the category of pro-objects in the category $\mathcal{D}$ of generalized $(\varphi, \Gamma)$-modules. 
Its full subcategory of compact objects are just equivalent to $\mathcal{D}$. 
Let $\mathfrak{J} \colon \mathcal{J} \to \mathcal{D}$ an object in $\pro$-$\mathcal{D}$, where $\mathcal{J}$ is a cofiltered category. Note that for an object $D$ in $\mathcal{D}$, we have 
\begin{equation}
\label{eq_HomJD}
\Hom_{\pro{\textrm{-}}\mathcal{D}} (\mathfrak{J}, D) \cong \varinjlim_J \Hom_{\mathcal{D}} (J, D) = \varinjlim_J \Hom_{\varphi, \Gamma} (J, D), 
\end{equation}
where $J$ runs over $\mathfrak{J}(X)$ for all objects $X$ in $\mathcal{J}$. 

\begin{definition}
\label{def_Fpsigamma_prorep}
%pro-representability of Fr\'echet psigamma over \mathcal{R}^+
%2.3節にならって、$\Gamma_E$の作用はここでは無視する。
Let $\mathfrak{J}$ be an object in $\pro$-$\mathcal{D}$. 
A Fr\'echet $(\psi, \Gamma)$-module $M$ in $\mathcal{C}$ is said to be \emph{pro-representable} by $\mathfrak{J}$ if there exist functorial isomorphisms 
\[
\Hom_{\psi, \Gamma} (M, D) \xrightarrow{\sim} \Hom_{\pro\textrm{-}\mathcal{D}} (\mathfrak{J}, D)
\]
for all objects $D$ in $\mathcal{D}$. 
The object $M$ is said to be \emph{representable} by $\mathfrak{J}$ if it is pro-representable by $\mathfrak{J}$ and $\mathfrak{J}$ is in $\mathcal{D}$. 
\end{definition}

\begin{theorem}
\label{thm_Fpsigamma_prorep}
%pro-representability of Fr\'echet psigamma over \mathcal{R}^+
%Robbaはcoherentなのでcompact object (f.g. obj.)がextensionで保たれる。
Any Fr\'echet $(\psi, \Gamma)$-module $M$ over $R$ is pro-representable. 
\end{theorem}

\begin{proof}
Consider a non-canonical functor $\Phi \colon \mathcal{C} \to \mathcal{D}$ constructed just before Lemma \ref{lem_embeddable_finite_limits}. 
Since the subcategory $\Psi\Gamma_M^{\ebd} \subset \mathcal{C}$ is cofiltered by Lemma \ref{lem_psigammaebd_cofiltered}, Since any $(\psi, \Gamma)$-equivariant map $M \to D$ passes through an embeddable quotient, the restriction of $\Phi$ to $\Psi\Gamma_M^{\ebd}$ provides an object in $\pro$-$\mathcal{D}$.
The object pro-represents $M$ by Lemma \ref{lem_Homphigamma_Hompsigamma}, Corollary \ref{cor_phienv_represent}, and (\ref{eq_HomJD}). 
\end{proof}

%\begin{corollary}
%$\eta(\mathbb{Z}_p) = 1$の仮定下で、pro-representability of $M_{\alpha}^{\fs} (\pi)$
%For a Fr\'echet $(\psi, \Gamma)$-module $M$ over $\mathcal{R}_E^+$, the object $M_{\alpha} (\pi)$ is pro-representable. 
%\end{corollary}

%一般にはMittag-Lefflerをみたさないとlimitが完全ではないため、後はfinite slopeな具体的計算に回す。

\subsection{Pro-representability for $F_{\alpha, m}$}
\label{subsec_prorep_Falpham}

In this subsection, we show what is needed in the latter sections using Theorem \ref{thm_Fpsigamma_prorep}. 

%十分大きな$m$におけるstabilityが必要か。また最初に$M_{\alpha}$のimageの表現可能から。

We define pro-representability of an element in $F(\varphi, \Gamma)_m$ for $m \in \mathbb{Z}_{\geq 1} \cup \{ \infty \}$, which is an analog of Definition \ref{def_Fphigamma_representability}. 
We remark that we allow the case that $D$ is not defined over $E$ in the following definition, which is different from in \ref{def_Fphigamma_representability}. 
In addition, though ``$\chi$-pro-representability'' may be also defined, we will omit the definition since it will not be used in the discussion that follows. 

\begin{definition}
For $m \in \mathbb{Z}_{\geq 1} \cup \{ \infty \}$, we say that an object $A$ in $F(\varphi, \Gamma)_m$ is \emph{pro-representable} if there exist a pro-object $D$ of $\Phi\Gamma_{E_m}$ such that there is a functorial isomorphisms $A(T) \cong \Hom_{E_m, \varphi, \Gamma} (D, T)$, which is equivariant for the actions of $\varphi$, $\Gamma$, for all generalized $(\varphi, \Gamma)$-modules $T$ over $\mathcal{R}_{E_m}$. 
\end{definition}

%infinite level mapはBD19のsettingですでに除外されていることに注意。
\begin{proposition}
\label{prop_Falpham_prorep}
For an integer $m \geq 1$ and an object $\pi$ in $\Rep_E^{\la, c} (B(\mathbb{Q}_p))$, the object $F_{\alpha, m} (\pi)$ in $F(\varphi, \Gamma)_m$ is pro-representable. 
\end{proposition}

\begin{proof}
Let $M \coloneqq M_{\alpha} (\pi)$ and $M^r \coloneqq M \widehat{\otimes}_{\mathcal{R}_{E_m}^+} \mathcal{R}_{E_m}^{r}$ for each $r \in \mathbb{Q}_{>p-1}$. 
We have a functor $- \widehat{\otimes}_{\mathcal{R}_{E_m}^{r}} \mathcal{R}_{E_m}^{r'} \colon \Psi\Gamma_{M^r}^{\ebd} \to \Psi\Gamma_{M^{r'}}^{\ebd}$ for $r' > r > p-1$ and set $\displaystyle \Psi\Gamma_{M, \infty}^{\ebd} \coloneqq \varinjlim_{r} \Psi\Gamma_{M^r}^{\ebd}$ to be the $2$-colimit. 
Then $\Psi\Gamma_{M, \infty}^{\ebd}$ is also cofiltered by Lemma \ref{lem_psigammaebd_cofiltered}. 
The category $\Psi\Gamma_{M, \infty}^{\ebd}$ also provides an isomorphism class of a pro-object of $\Phi\Gamma_{E_m}$ by base change to $\mathcal{R}_{E_m}$. 
The pro-object pro-represents $F_{\alpha, m} (\pi)$. 
\end{proof}

We make the following definition based on Proposition \ref{prop_Falpham_prorep}. 

%実質的に同型類を取っているので基本的にnaturalではないことに注意。
\begin{definition}
For an integer $m \geq 1$ and an object $\pi$ in $\Rep_E^{\la, c} (B(\mathbb{Q}_p))$, let $D_{\alpha, m} (\pi)$ be an object in $\pro$-$\Phi\Gamma_{E_m}$ which represents the functor $F_{\alpha, m} (\pi)$. 
\end{definition}

Let $m' > m$ be positive integers. 
For a pro-object $D_m$ of $\Phi\Gamma_{E_m}$, write $D_m \otimes_{E_m} E_{m'}$ for the pro-object of $\Phi\Gamma_{E_{m'}}$ which is a base change of $D_m$. 

\begin{definition}
\label{def_stable_pi}
%stability E上定義されることも仮定するのが自然か。
Let $\pi$ be an object in $\Rep_E^{\la, c} (B(\mathbb{Q}_p))$. 
%We say that $\pi$ is \emph{stable} if there exists an integer $N$ and $F_{\alpha, m} (\pi)$ is pro-representable by $D_m$, which is defined over $E$, (that is, it is the base change of a pro-object of $\Phi\Gamma_E$) for all $m > N$, and the induced maps $D_m \widehat{\otimes}_{E_m} E_{m+1} \to D_{m+1}$ are isomorphisms. 
We say that $\pi$ is \emph{stable} if there exist a positive integer $N$ and a pro-object $D_{\alpha}$ of $\Phi\Gamma_E$ such that 
%$F_{\alpha, m} (\pi)$ is pro-representable by $D_m \coloneqq D \otimes_E E_m$ for all $m > N$ 
$D_{\alpha, m} \coloneqq D_{\alpha} \otimes_E E_m$ for all $m > N$ 
and the induced maps 
%$D_m \otimes_{E_m} E_{m+1} \to D_{m+1}$
$D_{\alpha, m+1} \to D_{\alpha, m} \widehat{\otimes}_{E_m} E_{m+1}$ from (\ref{eq_Malpha_hatotimes_inj}) are isomorphisms. 
\end{definition}

Note that if the $D_{\alpha}$ in Definition \ref{def_stable_pi} is a genuine generalized $(\varphi, \Gamma)$-module, $F_{\alpha} (\pi)$ is representable by $D$ by \cite[Remarque 2.3.1 (v)]{BD19}. 

%$\mathrm{pro}-\Phi\Gamma_{E_{\infty}}$のようなobjectにおける$F_{\alpha} (\pi)$のpro-representabilityは一般にもいえそうである。

%\begin{corollary}
%Suppose $\pi$ be a stable object in $\Rep_E^{\la, c} (B(\mathbb{Q}_p))$. 
%Then the object $F_{\alpha} (\pi)$ in $F(\varphi, \Gamma)_{\infty}$ is pro-representable. 
%\end{corollary}

%\begin{definition}
%stable Fpsigammaについて、$D_{\alpha}$. 
%Let $\pi$ be a stable object in $\Rep_E^{\la, c} (B(\mathbb{Q}_p))$. 
%We define a pro-object $D_{\alpha} (\pi)$ of $\Phi\Gamma_E$ to be the isomorphism class of the $D$ in Definition \ref{def_stable_pi}. 
%\end{definition}

\begin{proposition}
\label{prop_stable_representable_ext_quot}
%stable representableのsubもstable representable. 
Stable (resp.\ representable) objects in $\Rep_E^{\la, c} (B(\mathbb{Q}_p))$ are closed under taking closed subrepresentations and extensions. 
\end{proposition}

\begin{proof}
Isomorphism classes of genuine generalized $(\varphi, \Gamma)$-modules in pro-categories $\pro$-$\Phi\Gamma_E^r$ are precisely the same as isomorphism classes of compact objects in $\pro$-$\Phi\Gamma_E^r$. 
In addition, compact objects in the abelian category $\Phi\Gamma_E^r$ are noetherian as objects in $\Phi\Gamma_E^r$, and also closed under taking subobjects and extensions in the categories $\pro$-$\Phi\Gamma_E^r$. 
Hence, the proposition follows from Lemma \ref{lem_representability_left_exact}. 
\end{proof}

%\subsection{Other properties of Fr\'echet $(\psi, \Gamma)$-modules}
%In this subsection, we record other obtained results for Fr\'echet $(\psi, \Gamma)$-modules, even though they will not be applied later.

%\subsection{Pro-representability of $M_{\alpha} (\pi)$}

%Pro-representabilityの定義。

\section{Representability for some locally analytic representations}
\label{sec_representability}
%la repのM_alphaの表現可能性なので"for"とした。
%ここからは$\alpha_i$を用いる。
We will show representability of $F_{\alpha} (\pi)$ for a specific object $\pi$ in $\Rep_E^{\la, c} (B(\mathbb{Q}_p))$ which is concerned with Emerton induction in this section. 
From this section, we suppose that $G = \GL_n (\mathbb{Q}_p)$ and $\alpha_i = e_i - e_{i+1}$ for $i \in \{ 1, \ldots, n-1 \}$ is a simple root with respect to the standard basis $\{ e_1, \ldots, e_n \}$ of the standard root lattice. 
%Let $Q_{\alpha_i} \coloneqq M_{ R^+ \backslash \{ \alpha_i \} }$ denote the corresponding Levi subgroup to $S \backslash \{ \alpha_i \} \subset S$. 
Let $M^i$ be the Levi subgroup of the parabolic subgroup $Q_{\alpha_i} \subset \GL_n$.

\subsection{Extensions of locally analytic inductions and the associated generalized $(\varphi, \Gamma)$-modules}
\label{subsec_laext_genphigamma}

In this subsection, we recall notations and fundamental results for extensions of locally analytic inductions and their associated generalized $(\varphi, \Gamma)$-modules \cite{BD19}, \cite{BD25}. 
Let $D$ be a Hodge--Tate regular crystalline $\varphi$-generic $(\varphi,\Gamma)$-module of rank $n$ and $h_0 > \cdots > h_{n-1}$ be the Hodge--Tate weights of $D$. 
Let $\lambda_j \coloneqq h_j - (n - 1 - j)$. 
Let $\{ \varphi_0, \ldots, \varphi_{n-1} \}$ be the eigenvalues of the action $\varphi$ on $D_{\crys} (D)$. 
Let 
\begin{equation}
\label{eq_lambda_lalg_character}
\lambda \colon T(\mathbb{Q}_p) \to E^{\ast}, \qquad \diag(t_0, \ldots, t_{n-1}) \mapsto \prod_j t_j^{\lambda_j}
\end{equation}
be an algebraic character. 
Let $L(\lambda)$ be an irreducible algebraic finite dimensional representation of $\GL_n (\mathbb{Q}_p)$ whose highest weight is $\lambda$. 
For $i \in \{ 1, \ldots, n-1 \}$, we set $\alpha_i \cdot \lambda \colon T(\mathbb{Q}_p) \to E^{\ast}$ to be the character 
\[
\diag(t_0, \ldots, t_{n-1}) \mapsto \left( \prod_{j \not\in i-1, i} t_j^{\lambda_j} \right) t_{i-1}^{\lambda_i - 1} t_i^{\lambda_{i-1} + 1}. 
\]

%We recall the notation of locally analytic induced representations. 
Wee see characters of $T(\mathbb{Q}_p)$ as the ones of $B^- (\mathbb{Q}_p)$ by inflation when considering locally analytic induced representations $\Ind_{B^- (\mathbb{Q}_p)}^{GL_n (\mathbb{Q}_p)} (V)^{\la}$. 
We note that if $V$ is an admissible locally analytic representation of $T(\mathbb{Q}_p)$, so $\Ind_{B^- (\mathbb{Q}_p)}^{\GL_n (\mathbb{Q}_p)} (V)^{\la}$ is (cf.\ \cite[Proposition 2.1.2]{Eme06c}). 

\begin{definition}
\label{def_OS_subquot}
Let $I \in \{ \varphi_0, \ldots, \varphi_{n-1} \}$ be a subset. 
\begin{itemize}
\item We define an unramified smooth principal series representation 
\[
\pi^{\lalg} (D) \coloneqq (\Ind_{B^- (\mathbb{Q}_p)}^{\GL_n (\mathbb{Q}_p)} (\unr(\varphi_{j_1})|-|^{1-n} \boxtimes \unr(\varphi_{j_2})|-|^{2-n} \boxtimes \cdots \boxtimes \unr(\varphi_{j_n})))^{\sm} \otimes L(\lambda). 
\]
\item Also we define a locally analytic representation $C(I, \lambda)$ to be the locally analytic socle 
\[
\text{soc}_{\GL_n (\mathbb{Q}_p)} (\Ind_{B^- (\mathbb{Q}_p)}^{\GL_n (\mathbb{Q}_p)} (\unr(\varphi_{j_1})|-|^{1-n} \boxtimes \unr(\varphi_{j_2})|-|^{2-n} \boxtimes \cdots \boxtimes \unr(\varphi_{j_n})) \alpha_i \cdot \lambda)^{\la}), 
\]
where $1 \leq |I| = i \leq n-1$, $I = \{\varphi_{j_1}, \ldots, \varphi_{j_i} \}$. 
\item We define the following locally analytic representation 
\[
\displaystyle \pi_{\alpha_i} (D) \coloneqq \bigoplus_{\pi^{\lalg}(D), \ |I| = i} C(I, \lambda), 
\]
where the LHS means the amalgamated sum over $\pi^{\lalg}(D)$ and that $I$ runs over subsets in $\{ \varphi_0, \ldots, \varphi_{n-1} \}$ which has exactly $i$ elements.

\end{itemize}
\end{definition}

We note that $C(I, \lambda)$ is well-defined up to an isomorphism (cf.\ \cite[Lemma 5.5]{BH19}, \cite[Proposition 2.1.2]{BD25}). 

%V_Iの定義やExt^1の基本結果は引用しておくべきか。
Next, we record fundamental results of locally analytic $\Ext^1$. 

\begin{lemma}[{\cite[Lemma 2.1.5]{BD25}}]
For $i \in \{ 1, \ldots, n-1 \}$ and $I \subset \{ \varphi_0, \ldots, \varphi_{n-1} \}$ such that $|I| = i$, we have 
\[
\dim_E \Ext_{\GL_n (\mathbb{Q}_p)}^1 (\pi^{\lalg}(D), C(I, \lambda)) = \dim_E \Ext_{\GL_n (\mathbb{Q}_p)}^1 (C(I, \lambda), \pi^{\lalg}(D)) = 1. 
\]
\end{lemma}

Let $V_I$ be a locally analytic representation of $\GL_n (\mathbb{Q}_p)$ whose isomorphism class is associated with a nontrivial element of $\Ext_{\GL_n (\mathbb{Q}_p)}^1 (C(I, \lambda), \pi^{\lalg}(D))$. 

\begin{lemma}[{\cite[Lemma 2.1.6, Proposition 2.1.8]{BD25}}]
\label{lem_char_laext_lalgVI}
For $i \in \{ 1, \ldots, n-1 \}$ and $I \subset \{ \varphi_0, \ldots, \varphi_{n-1} \}$ of cardinality $i$, there is a natural isomorphism 
\begin{equation}
\label{eq_Ext1_lalg_VI}
\Hom_{\sm} (T(\mathbb{Q}_p), E) \bigoplus_{\Hom_{\sm} (M^i (\mathbb{Q}_p), E)} \Hom(M^i (\mathbb{Q}_p), E) \xrightarrow{\sim} \Ext_{\GL_n (\mathbb{Q}_p)}^1 (\pi^{\lalg} (D), V_I), 
\end{equation}
which is associated with the datum of a refinement $(\varphi_{j_1}, \ldots, \varphi_{j_n})$ such that $I = \{ \varphi_{j_1}, \ldots, \varphi_{j_i} \}$. 
Moreover, the above isomorphism naturally restricts to the following isomorphism 
\[
\Hom_{\sm} (T(\mathbb{Q}_p), E) \oplus_{\Hom_{\sm} (\mathbb{Q}_p^{\ast}, E)} \Hom(\mathbb{Q}_p^{\ast}, E) \xrightarrow{\sim} \Ext_{\GL_n (\mathbb{Q}_p)}^1 (\pi^{\lalg}(D), \pi^{\lalg} (D)). 
\]
\end{lemma}

Recall that $\lambda_{\alpha_i^{\vee}}$ is the cocharacter associated with the simple coroot $\alpha_i^{\vee}$ of $\alpha_i$ defined by the equation (\ref{eq_lambdaalpha_vee}). 
We will consider following generalized $(\varphi, \Gamma)$-modules:

\begin{itemize}
\item $\overline{D}(\alpha_i, \lambda) \coloneqq \mathcal{R}_E (-\lambda \circ \lambda_{\alpha_i^{\vee}}) / t^{1 + \langle \lambda, \alpha_i^{\vee} \rangle}$.
\item If $1 \leq |I| = i \leq n-1$, we set 
\[
D(I, \lambda) \coloneqq \mathcal{R}_E \left(((-s_{\alpha_i} \cdot \lambda) \circ \lambda_{\alpha_i^{\vee}}) \cdot |-|^{(n-1)+\cdots+(n+1-i)+(n-i)} \unr \left( \prod_{j \in I} \varphi_j \right)^{-1} \right).
\]
\item $\displaystyle D({\alpha_i}, \lambda) \coloneqq \bigoplus_{|I| = i} D_I$. 
\end{itemize}

Let $\mathcal{F}_{B^-}^{\GL_n}(-, -)$ denote Orlik--Strauch functors \cite{OS15}. 
Write $\mathfrak{g}$, $\mathfrak{b}$, $\overline{\mathfrak{b}}$, $\mathfrak{t}$ be the associated Lie algebras with $G(\mathbb{Q}_p)$, $B(\mathbb{Q}_p)$, $\overline{B}(\mathbb{Q}_p)$, $T(\mathbb{Q}_p)$, respectively. 
Let $U(-)$ denote universal enveloping algebras of Lie algebras and $\chi_{\mu} \colon U(\overline{\mathfrak{b}}) \twoheadrightarrow U(\mathfrak{t}) \to E$ be the corresponding infinitesimal character to a weight $\mu \colon \mathfrak{t} \to E$. 
For a weight $\mu$ of the Lie algebra $\mathfrak{t}$, let $L^- (\mu)$ be the unique simple quotient of the Verma module $M^- (\mu) \coloneqq U(\mathfrak{g}) \otimes_{U(\overline{\mathfrak{b}})} \chi_{\mu}$ associated with $\mu$. 
If $\mu$ is anti-dominant, $L^- (\mu)$ is the dual of the algebraic representation $L(-\mu)$ of $\GL_n$ over $\mathbb{Q}_p$ of highest weight $-\mu$ with respect to the standard Borel subgroup $B \subset \GL_n$. 
For generalized $(\varphi, \Gamma)$-modules $D$ and $D'$, let $\Ext_{\varphi, \Gamma}^1 (D, D')$ denote the $E$-vector space of extension classes of $D$ by $D'$ (cf. \cite{Liu07}, \cite{BD19}). 

%$D_{\alpah}(\pi)$などは同型類(の代表元)を考えているため、それらの間の射はnaturalではない。
\begin{proposition}
\label{prop_ext_BDPS1_compare}
\begin{enumerate}
\item 
%$\pi^{\lalg}(D)$, $C(I, \lambda)$, and $\pi_{\alpha_i}(D)$ are stable and 
For an integer $j \in \{ 1, \ldots, n-1 \}$ and a subset $I \subset \{ \varphi_1, \ldots, \varphi_{n-1} \}$ such that $1 \leq |I| = i \leq n-1$, 
\begin{align*}
&D_{\alpha_j} (\pi^{\lalg}(D)) \cong \overline{D}(\alpha_j, \lambda), \\ 
&D_{\alpha_j} (C(I, \lambda)) \cong \left\{ \begin{array}{ll} D(I, \lambda) & (i=j) \\ \overline{D}(\alpha_j, \lambda) & (i \neq j), \end{array} \right. \\ 
&D_{\alpha_j} (\pi_{\alpha_i} (D)) \cong \left\{ \begin{array}{ll} D(\alpha_i, \lambda) & (i=j) \\ \overline{D}(\alpha_j, \lambda)^{\oplus \binom{n}{i}} & (i \neq j). \end{array} \right.
\end{align*}
\item The association $\pi \mapsto D_{\alpha_i} (\pi)$ induces the following isomorphism:
\begin{align*}
\mathcal{E}_I &\colon \Ext_{\GL_n (\mathbb{Q}_p)}^1 (C(I, \lambda), \pi^{\lalg}(D)) \xrightarrow{\sim} \Ext_{\varphi, \Gamma}^1 (\overline{D}(\alpha_i, \lambda), D(I, \lambda)), \\ 
\mathcal{E}_{\alpha_i} &\colon \Ext_{\GL_n (\mathbb{Q}_p)}^1 (\pi_{\alpha_i}(D), \pi^{\lalg}(D)) \xrightarrow{\sim} \Ext_{\varphi, \Gamma}^1 (\overline{D}(\alpha_i, \lambda), D(\alpha_i, \lambda)). 
\end{align*}
\item If $i \neq j$, for any nontrivial extension $\pi$ in $\Ext_{\GL_n (\mathbb{Q}_p)}^1 (C(I, \lambda), \pi^{\lalg}(D))$ or $\Ext_{\GL_n (\mathbb{Q}_p)}^1 (\pi_{\alpha_i}(D), \pi^{\lalg}(D))$, there are isomorphisms 
\[
D_{\alpha_j} (\pi) \xrightarrow{\sim} D_{\alpha_j} (\pi^{\lalg} (D)), 
\]
which are induced from natural inclusions $\pi^{\lalg} (D) \hookrightarrow \pi$. 
\end{enumerate}
\end{proposition}

\begin{proof}
For (1) and (2), see \cite[Th\'eor\`eme 5.4.4]{BD19}. 
The cases of $i \neq j$ follow from that $\overline{D}(\alpha_j, s_{\alpha_i} \cdot \lambda) = \overline{D}(\alpha_j, \lambda)$, \cite[Corollaire 3.7.8 (iii)]{BD19}, and isomorphisms (cf. \cite[Proposition 3.1 (1)]{Din24c})
\[
C(I, \lambda) \cong \mathcal{F}_{B^-}^{\GL_n} (L^- (-s_{\alpha_i} \cdot \lambda), \unr(\varphi_{j_1})|-|^{1-n} \boxtimes \unr(\varphi_{j_2})|-|^{2-n} \boxtimes \cdots \boxtimes \unr(\varphi_{j_n})), 
\]
where $I = \{ \varphi_{j_1}, \ldots, \varphi_{j_i} \}$. 

For (3), let $\pi$ be a nontrivial extension in $\Ext_{\GL_n (\mathbb{Q}_p)}^1 (C(I, \lambda), \pi^{\lalg}(D))$. 
Then $\pi$ is a closed subrepresentation of 
%\begin{equation}
%\label{eq_PSwphih}
\begin{equation}
\label{eq_PS}
\mathrm{PS}(\phi, \lambda) \coloneqq (\Ind_{B^- (\mathbb{Q}_p)}^{\GL_n (\mathbb{Q}_p)} (\unr(\varphi_{j_1})|-|^{1-n} \boxtimes \unr(\varphi_{j_2})|-|^{2-n} \boxtimes \cdots \boxtimes \unr(\varphi_{j_n}))\lambda)^{\la}
\end{equation}
%\end{equation}
%for some refinement $(\varphi_{j_1}, \ldots, \varphi_{j_n})$ 
for a refinement $\phi = (\varphi_{j_1}, \ldots, \varphi_{j_n})$ of $\{ \varphi_0, \ldots, \varphi_{n-1} \}$ and the locally analytic socle of $\mathrm{PS(\phi, \lambda)} / \pi^{\lalg}(D)$ is $\displaystyle \bigoplus_{1 \leq k \leq n-1} C(J_k, \alpha_k)$, where $J_k = \{ \varphi_{j_1}, \ldots, \varphi_{j_k} \}$, by \cite[Proposition 3.1 (3)]{Din24c}. 
Note that $\pi = (\pi^{\lalg}(D) \ - \ C(J_i, \alpha_i))$ and $J_i = I$. 
We write 
\begin{equation}
\label{eq_PS1}
\mathrm{PS}_1 (\phi, \lambda) \coloneqq \left( \pi^{\lalg}(D) \ -  \bigoplus_{1 \leq k \leq n-1} C(J_k, \alpha_k) \right) \subset \mathrm{PS}(\phi, \lambda), 
\end{equation}
for the closed subrepresentation of $\mathrm{PS}(\phi, \lambda)$. 
Here, 
%$\mathrm{PS} (\phi, \lambda)$ is stable and 
$D_{\alpha_j} (\mathrm{PS} (\phi, \lambda))$ is a rank one $(\varphi, \Gamma)$-module, and we may check that we have isomorphisms 
\begin{equation}
\label{eq_Dalpha_ipart_isom}
D_{\alpha_j} (\mathrm{PS} (\phi, \lambda)) \xrightarrow{\sim} D_{\alpha_j} (\mathrm{PS}_1 (\phi, \lambda)) \xrightarrow{\sim} D_{\alpha_j} (\pi^{\lalg}(D) \ - \ C(J_j, \alpha_j)). 
\end{equation}
by \cite[Th\'eor\`eme 3.7.1, Corollaire 3.7.8]{BD19}. 
Applying $D_{\alpha}$ to the exact sequence 
\[
0 \to (\pi^{\lalg} (D) \ - \ C(J_i, \alpha_i)) \to \mathrm{PS}_1 (\phi, \lambda) \to \bigoplus_{k \neq i} C(J_k, \alpha_k) \to 0, 
\]
we have an exact sequence of generalized $(\varphi, \Gamma)$-modules 
\begin{equation}
\label{eq_Dalpha_seq_PS}
D_{\alpha_j} \left( \bigoplus_{k \neq i} C(J_k, \alpha_k) \right) \to D_{\alpha_j} (\mathrm{PS}_1 (\phi, \lambda)) \to D_{\alpha_j} (\pi^{\lalg} (D) \ - \ C(J_i, \alpha_i)) \to 0 
\end{equation}
by (1), Lemma \ref{lem_representability_left_exact}, and Proposition \ref{prop_stable_representable_ext_quot}. 
The first map in (\ref{eq_Dalpha_seq_PS}) is an injection $D(C(J_j, \alpha_j)) = D(J_j, \lambda) \hookrightarrow D_{\alpha_j} (\mathrm{PS}_1 (\phi, \lambda))$ by (\ref{eq_Dalpha_ipart_isom}) and that $i \neq j$. 
%The first map in (\ref{eq_Dalpha_seq_PS}) is the zero map because the source is $t$-power torsion by (2). 
Thus, we have an isomorphism by Lemma \ref{lem_representability_left_exact}, (\ref{eq_Dalpha_ipart_isom}), and (\ref{eq_Dalpha_seq_PS})
\begin{align*}
D_{\alpha_j} (\pi^{\lalg}(D) \ - \ C(J_i, \alpha_i)) &\cong 
D_{\alpha_j} (\mathrm{PS}_1 (\phi, \lambda)) / D_{\alpha_j} (C(J_j, \alpha_j)) \\ 
&\cong D_{\alpha_j} (\pi^{\lalg}(D) \ - \ C(J_j, \alpha_j)) / D_{\alpha_j} (C(J_j, \alpha_j)) \\ 
&\cong D_{\alpha_j} (\pi^{\lalg} (D)). 
%&= D_{\alpha_j}(\pi). 
\end{align*}

The case that $\pi$ is a nontrivial extension in $\Ext_{\GL_n (\mathbb{Q}_p)}^1 (\pi_{\alpha_i}(D), \pi^{\lalg}(D))$ is similar by using the above d\'evisage argument. 
\end{proof}

\subsection{Representability for Emerton inductions}
\label{subsec_rep_Emeind}

Let $I_{B^- (\mathbb{Q}_p)}^{\GL_n (\mathbb{Q}_p)} (-)$ be the Emerton induction functor \cite{Eme06c}. 
We show representability of $F_{\alpha}$ of some Emerton inductions in this subsection. 
For a continuous representation $V$ of $\mathbb{Q}_p^{\ast}$, we write $(\varphi_V, \Gamma_V)$ for the actions of $(p, \mathbb{Z}_p^{\ast})$ on $V$. 

%over $\mathcal{R}_E$でよい？

%la induction 全体はstableではないことに注意。

We consider the extension space of trivial $(\varphi, \Gamma)$-modules $\Ext_{\varphi, \Gamma}^1 (\mathcal{R}_E, \mathcal{R}_E)$. 
We have $\dim_E \Ext_{\varphi, \Gamma}^1 (\mathcal{R}_E, \mathcal{R}_E) = 2$. 
%Extension classes are written as 
The extension space is naturally isomorphic to the extension space $\Ext_{\Gal_{\mathbb{Q}_p}}^1 (E, E)$ of trivial $E$-valued character of the Galois group $\Gal_{\mathbb{Q}_p}$ and it is also isomorphic to the $E$-vector space of continuous homomorphisms $\Hom(\mathbb{Q}_p^{\ast}, E)$. 
Its elements can be written as $av_p + b\log_p$, where $a, b \in E$ and $\log_p \colon \mathbb{Q}_p^{\ast} \to E$ is the map such that $\log_p (p) = 0$ and its restriction to $\mathbb{Z}_p^{\ast}$ is the $p$-adic logarithm. 
If $b = 0$, the corresponding extension is crystalline and otherwise the one is not de Rham. 
However, in either case, the extended Galois representation passes through local class field theory as far as only self-extensions of $p$-adic Galois characters are considered. 
The corresponding $(\varphi, \Gamma)$-modules $D = D_{\rig} (V)$ over $\mathcal{R}_E$ with such Galois representations $V$ are isomorphic to $\mathcal{R}_E \otimes_E V$, where the actions of $\varphi$ and $\Gamma$ on $D$ are written as $\varphi \otimes \varphi_V$, $\Gamma \otimes \Gamma_V$, respectively. 
The action of $\psi$ on $D$ is also written as $\psi \otimes \varphi_V^{-1}$. 

A $(\varphi, \Gamma)$-module of rank one over $\mathcal{R}_E$ is written as $\mathcal{R}_E (\delta)$ for a continuous character $\delta \colon \mathbb{Q}_p^{\ast} \to E^{\ast}$ \cite[Theorem 6.2.14]{KPX12}. 
We identify the following three $E$-vector spaces via the following natural isomorphisms: 
\begin{equation}
\label{eq_selfext_rank1}
\Ext_{\mathbb{G}_m (\mathbb{Q}_p)} (\delta, \delta) \cong \Ext_{\varphi, \Gamma}^1 (\mathcal{R}_E (\delta), \mathcal{R}_E (\delta)) \xleftarrow[- \otimes \mathcal{R}_E (\delta)]{\sim} \Ext_{\varphi, \Gamma}^1 (\mathcal{R}_E, \mathcal{R}_E) \xrightarrow{\sim} \Hom(\mathbb{Q}_p^{\ast}, E). 
\end{equation}
%Let $\widetilde{\delta} \in \Ext_{\varphi, \Gamma}^1 (\mathcal{R}_E (\delta), \mathcal{R}_E (\delta))$ be an extension. 
%Let $\widetilde{\delta} \in \Ext_{T(\mathbb{Q}_p)}^1 (\delta, \delta)$ be an extension. 
A continuous character $\delta \colon T(\mathbb{Q}_p) \to E^{\ast}$ is said to be \emph{locally algebraic} if and only if we can decompose as $\delta = \delta^{\alg} \cdot \delta^{\sm}$, where $\delta^{\alg}$ is an algebraic character and $\delta^{\sm}$ is a smooth character.

%\kappa_{\widetilde{\delta}} \colon T(\mathbb{Q}_p) \to Eであれば意味が通る。
%Let $\kappa_{\delta} \colon \mathbb{Q}_p^{\ast} \to E$ be the corresponding additive character to $\delta$ by (\ref{eq_selfext_rank1}). 

%BD19ではlambdaの符号が逆になっていることに注意。
\begin{proposition}
\label{prop_indcharext_representable}
%符号は合っているか(dualに対応しているのでよさそう)？また、stabilityの議論で多少の一般性を捨ててわかりやすさ重視にする。
Let $\delta \colon T(\mathbb{Q}_p) \to E^{\ast}$ be a locally algebraic character and $\widetilde{\delta} \in \Ext_{T(\mathbb{Q}_p)}^1 (\delta, \delta)$ be an extension. 
For an integer $1 \leq i \leq n-1$ and the locally analytic induced representation $\pi = (\Ind_{B^- (\mathbb{Q}_p)}^{\GL_n (\mathbb{Q}_p)} \widetilde{\delta})^{\la}$, the associated functor $F_{\alpha_i} (\pi)$ with $\pi$ is representable by the rank two $(\varphi, \Gamma)$-module $\mathcal{R}_E \otimes_E (\widetilde{\delta}^{-1} \circ \lambda_{\alpha_i^{\vee}})$. 
\end{proposition}

\begin{proof}
Let $w_0$ be the longest element in the Weyl group of $(\GL_n, T)$. 
First, we claim that 
\begin{equation}
\label{eq_Falphai_indpuot_zero}
F_{\alpha_i}((\Ind_{B^-(\mathbb{Q}_p)}^{\GL_n (\mathbb{Q}_p)} \widetilde{\delta})^{\la} / (\mathrm{c}\text{-}\Ind_{B^- (\mathbb{Q}_p)}^{B^- (\mathbb{Q}_p) B(\mathbb{Q}_p)} \widetilde{\delta})^{\la}) = 0. 
\end{equation}
In fact, by the exactness of locally analytic inductions (e.g., \cite[Proposition 5.1]{Koh11}. Note that the argument of loc.\ cit.\ may be extended to the case of the paracompact locally $\mathbb{Q}_p$-analytic manifold $B^- (\mathbb{Q}_p) B(\mathbb{Q}_p) \subset G(\mathbb{Q}_p)$), we have a commutative diagram 
\begin{equation}
\label{eq_laind_tildedelta}
\begin{aligned}
\xymatrix{
0 \ar[r] & (\mathrm{c}\text{-}\Ind_{B^- (\mathbb{Q}_p)}^{B^- (\mathbb{Q}_p) B(\mathbb{Q}_p)} \delta)^{\la} \ar[r] \ar@{^{(}->}[d] & \pi' \ar[r] \ar@{^{(}->}[d] & (\mathrm{c}\text{-}\Ind_{B^- (\mathbb{Q}_p)}^{B^- (\mathbb{Q}_p) B(\mathbb{Q}_p)} \delta)^{\la} \ar[r] \ar@{^{(}->}[d] & 0 \\ 
0 \ar[r] & (\Ind_{B^- (\mathbb{Q}_p)}^{G(\mathbb{Q}_p)} \delta)^{\la} \ar[r] & \pi \ar[r] & (\Ind_{B^- (\mathbb{Q}_p)}^{G(\mathbb{Q}_p)} \delta)^{\la} \ar[r] & 0, 
}
\end{aligned}
\end{equation}
where $\pi' = (\mathrm{c}\text{-}\Ind_{B^- (\mathbb{Q}_p)}^{B^- (\mathbb{Q}_p) B(\mathbb{Q}_p)} \widetilde{\delta})^{\la}$ and the horizontal maps are exact. 
By the snake lemma and Lemma \ref{lem_representability_left_exact}, we have an exact sequence 
\begin{align*}
F_{\alpha_i} (\pi'') \to F_{\alpha_i} (\pi) &\to F_{\alpha_i} (\pi') \to 0, \quad \text{where} \\ 
\pi'' \coloneqq (\Ind_{B(\mathbb{Q}_p)}^{\GL_n (\mathbb{Q}_p)} \delta)^{\la} &/ (\mathrm{c}\text{-}\Ind_{B^- (\mathbb{Q}_p)}^{B^- (\mathbb{Q}_p) B(\mathbb{Q}_p)} \delta)^{\la}. 
\end{align*}
We have $F_{\alpha_i} (\pi'') = 0$ by \cite[Proposition 3.6.2]{BD19}. 
Therefore, we have $F_{\alpha_i} (\pi) = F_{\alpha_i} (\pi')$ and the equation (\ref{eq_Falphai_indpuot_zero}) is shown. 

By the argument after \cite[Lemme 3.4.2]{BD19} and Lemma \ref{lem_representability_left_exact} again, we have 
\[
F_{\alpha_i} (\pi) = F_{\alpha_i} ((\mathrm{c}\text{-}\Ind_{B^- (\mathbb{Q}_p)}^{B^- (\mathbb{Q}_p) B(\mathbb{Q}_p)} \widetilde{\delta})^{\la}) = F_{\alpha_i} (C_c^{\la} (N(\mathbb{Q}_p), \widetilde{\delta})),  
\]
in which $C_c^{\la} (N(\mathbb{Q}_p), \widetilde{\delta})$ is equipped with a well-defined locally analytic action of $B(\mathbb{Q}_p) = T(\mathbb{Q}_p)N(\mathbb{Q}_p)$ such that $N(\mathbb{Q}_p)$ acts as the left translation and $T(\mathbb{Q}_p)$ acts as $f \mapsto (n \mapsto -(f(-^{-1}n-)))$. 
By the proof of \cite[Proposition 3.4.4]{BD19}, 
%the locally analytic representation $(\Ind_{B(\mathbb{Q}_p)}^{\GL_n (\mathbb{Q}_p)} \delta)^{\la}$ is stable and 
there exists a surjective homomorphism of Fr\'echet $(\psi, \Gamma)$-modules for each positive integer $m \geq 1$ 
\[
(C_c^{\la} (N(\mathbb{Q}_p), \widetilde{\delta})[\mathfrak{n}^{\alpha_i}](\eta^{-1})_{N_m^{\alpha_i}})^{\vee} \twoheadrightarrow C^{\la} (N_{\alpha_i}(\mathbb{Q}_p) \cap N_0, \widetilde{\delta} \otimes_E E_m)^{\vee}, 
\]
and then we have a natural isomorphism of Fr\'echet $(\psi, \Gamma)$-modules 
\begin{equation}
\label{eq_ClaN0}
C^{\la} (N_{\alpha_i}(\mathbb{Q}_p) \cap N_0, \widetilde{\delta} \otimes_E E_m)^{\vee} \cong \mathcal{R}_{E_m}^+ \otimes_E (\widetilde{\delta}^{-1} \circ \lambda_{\alpha_i^{\vee}}). 
\end{equation}
Note that the LHS of (\ref{eq_ClaN0}) is stable in the sense of Definition \ref{def_stable_pi}. 
Therefore, the proposition follows by Lemma \ref{lem_representability_left_exact}, Proposition \ref{prop_stable_representable_ext_quot}, 
%the stability of $(\Ind_{B(\mathbb{Q}_p)}^{\GL_n (\mathbb{Q}_p)} \delta)^{\la}$. 
the representability of $F_{\alpha_i} (\Ind_{B(\mathbb{Q}_p)}^{\GL_n (\mathbb{Q}_p)} \delta)^{\la}$ by $\mathcal{R}_E \otimes_E (\delta^{-1} \circ \lambda_{\alpha_i^{\vee}})$ \cite[Proposition 3.4.4]{BD19}, and the lower horizontal exact sequence in (\ref{eq_laind_tildedelta}). 
\end{proof}

%self-extensionである必要はある。
\begin{corollary}
\label{cor_indcharext_representable}
Let $\delta \colon T(\mathbb{Q}_p) \to E^{\ast}$ be a locally algebraic character and $\widetilde{\delta} \in \Ext_{T(\mathbb{Q}_p)}^1 (\delta^{\oplus m}, \delta)$ be an extension for a positive integer $m$. 
We also write $\widetilde{\delta} \colon T(\mathbb{Q}_p) \to \GL_{m+1} (\mathbb{Q}_p)$ for an associated unipotent representation. 
Then for $\pi = (\Ind_{B(\mathbb{Q}_p)}^{\GL_n (\mathbb{Q}_p)} \widetilde{\delta})^{\la}$, the functor $F_{\alpha_i} (\pi)$ is representable by the $(\varphi, \Gamma)$-module $\mathcal{R}_E \otimes_E (\widetilde{\delta}^{-1} \circ \lambda_{\alpha_i^{\vee}})$ of rank $m+1$. 
\end{corollary}

\begin{proof}
%embeddable quotがfib prdで閉じていることとindlaの完全性より。
It follows that $F_{\alpha_i} (\pi)$ is representable by Proposition \ref{prop_stable_representable_ext_quot} and  Proposition \ref{prop_indcharext_representable}. 
The proof of representability of $F_{\alpha_i} (\pi)$ by $\mathcal{R}_E \otimes_E (\widetilde{\delta}^{-1} \circ \lambda_{\alpha_i^{\vee}})$ is similar to Proposition \ref{prop_indcharext_representable}. 
\end{proof}

\begin{remark}
The proof of Proposition \ref{prop_indcharext_representable} uses only part of the proof in \cite[Proposition 3.4.4]{BD19} using the results regarding pro-representability in Section \ref{subsec_prorep_Falpham}. By fully unfolding the proof in loc.\ cit., it may be possible to remove the assumptions of the locally algebraicity of $\delta$ in Proposition \ref{prop_indcharext_representable} and Corollary \ref{cor_indcharext_representable}. 
\end{remark}

In what follows, for a refinement $\phi = (\varphi_{j_1}, \ldots, \varphi_{j_n})$ of $\{ \varphi_0, \ldots, \varphi_{n-1} \}$, we set $\delta_{\phi} \colon T(\mathbb{Q}_p) \to E^{\ast}$ to be the locally algebraic character defined to be 
\begin{equation}
\label{eq_lalg_char_delta}
\delta_{\phi} \coloneqq (\unr(\varphi_{j_1})|-|^{1-n} \boxtimes \unr(\varphi_{j_2})|-|^{2-n} \boxtimes \cdots \boxtimes \unr(\varphi_{j_n}))\lambda. 
\end{equation}
We also set $\delta_{\alpha_i} \coloneqq -\delta \circ \lambda_{\alpha_i^{\vee}}$. 
Recall that the objects $\mathrm{PS}_1 (\phi, \lambda)$, $\mathrm{PS} (\phi, \lambda)$ in $\Rep_E^{\la, c} (G(\mathbb{Q}_p))$ are defined as in (\ref{eq_PS}), (\ref{eq_PS1}). 

\begin{remark}
\label{rem_REdeltaalphai}
We note that $\mathcal{R}_E (\delta_{\alpha_i})$ is isomorphic to a nontrivial extension class of $\Ext_{\varphi, \Gamma}^1 (\overline{D}(\alpha_i, \lambda), D(I, \lambda))$ in Proposition \ref{prop_ext_BDPS1_compare} (2) (see also e.g., \cite[Proposition 5.1.2]{BD19}). 
\end{remark}

For generalized $(\varphi, \Gamma)$-modules $D$, $D'$ over one of $\mathcal{R}_E$, $\mathcal{R}_E^r$, $\mathcal{R}_E^+$, let $(D \ - \ D')$ denote an extension of $D'$ by $D$ in the corresponding abelian category of generalized $(\varphi, \Gamma)$-modules. 

%$\delta_B = \boxtimes_{i=0}^{n-1} |-|^{n - 1 - 2i}$であったか。
%また、\cite[p. 88]{BD25}より、$\delta_{\mathfrak{R}} = (\unr(\underline{\varphi})t^{\mathbf{h}} \delta_B (\boxtimes_{j=0}^{n-1} \varepsilon^j))$であり、これは以下の定理のindの中身と一致するのであったか。
%\cite[Lemma 3.35]{Din24c}を引用するとよさそう。

%PS_1のuniversal extensionの場合をまず初めに考えると簡潔そう。そのあとのCorollaryで、\cite[Prop 2.1.8]{BD25}より各成分の対応を見るとよさそう(3.35の議論と2.1.8の構成より形式的に従う、という感じでよさそうか)。

%とりあえず、univ extのBDをEmeindで計算しておいてquotを取る方法でしか一般には計算できない？
\begin{theorem}
\label{thm_Emeindcharext_representable}
Fix a refinement $\phi = (\varphi_{j_1}, \ldots, \varphi_{j_n})$ of $\{ \varphi_0, \ldots, \varphi_{n-1} \}$ and let $\delta = \delta_{\phi}$ be the locally algebraic character in (\ref{eq_lalg_char_delta}). 
Suppose that $\widetilde{\delta}$ be the universal extension in $\Ext_{T(\mathbb{Q}_p)}^1 (\delta, \delta \otimes_E \Ext_{T(\mathbb{Q}_p)}^1 (\delta, \delta))$. 
%of $\delta$ by $\delta \otimes_E \Ext_{\varphi, \Gamma}^1 (\delta, \delta)$ in .       $ \in \Ext_{T(\mathbb{Q}_p)}^1 (\delta, \delta)$ be an extension. 
The associated functor $F_{\alpha_i} (I_{B^- (\mathbb{Q}_p)}^{\GL_n (\mathbb{Q}_p)} \widetilde{\delta})$ of the Emerton induction $I_{B^- (\mathbb{Q}_p)}^{\GL_n (\mathbb{Q}_p)} \widetilde{\delta}$ is representable by a generalized $(\varphi, \Gamma)$-module, which is a quotient of $\mathcal{R}_E \otimes_E (\widetilde{\delta}^{-1} \circ \lambda_{\alpha_i^{\vee}})$ and is an extension class in 
%\begin{align*}
%&\Ext_{\varphi, \Gamma}^1 (\mathcal{R}_E (\delta_{\alpha_i}), \Ext_{\varphi, \Gamma}^1 (\mathcal{R}_E (\delta_{\alpha_i}), \mathcal{R}_E (\delta_{\alpha_i})) \otimes_E \mathcal{R}_E (\delta_{\alpha_i}) / t^{1 + \langle \lambda, \alpha_i^{\vee} \rangle}) \\ 
%\cong &\Ext_{\varphi, \Gamma}^1 (\mathcal{R}_E (\delta_{\alpha_i}), \Hom(\mathbb{Q}_p^{\ast}, E) \otimes_E \overline{D}(\alpha_i, \lambda)). 
%\end{align*}
\[
\Ext_{\varphi, \Gamma}^1 (\mathcal{R}_E (\delta_{\alpha_i}), \Ext_{\varphi, \Gamma}^1 (\mathcal{R}_E (\delta_{\alpha_i}), \mathcal{R}_E (\delta_{\alpha_i})) \otimes_E \mathcal{R}_E (\delta_{\alpha_i}) / t^{1 + \langle \lambda, \alpha_i^{\vee} \rangle}). 
\]
\end{theorem}

\begin{proof}
It follows from \cite[Lemma 3.35]{Din24c} that the isomorphism class of $I_{B^- (\mathbb{Q}_p)}^{\GL_n (\mathbb{Q}_p)} \widetilde{\delta}$ is the universal extension class in 
\begin{equation}
\label{eq_univ_ext_pilalg_PS1}
\Ext_{\GL_n (\mathbb{Q}_p)}^1 (\Ext_{\GL_n (\mathbb{Q}_p)}^1 (\pi^{\lalg} (D), \mathrm{PS}_1 (\phi, \lambda)) \otimes_E \pi^{\lalg}(D), {\mathrm{PS}_1 (\phi, \lambda)}). 
\end{equation}
%where $\mathrm{PS}_1 (\phi, \lambda)$ is the locally analytic extension as in (\ref{eq_PS1}). 
%and $\phi = (\varphi_{j_1}, \ldots, \varphi_{j_n})$ is an refinement of $\{ \varphi_0, \ldots, \varphi_{n-1} \}$. 
%Stability of $\pi^{\lalg}(D)$ and $\mathrm{PS}_1 (\phi, \lambda)$ follows from Proposition \ref{prop_stable_representable_ext_quot} and Proposition \ref{prop_ext_BDPS1_compare}. 
Then by Theorem \ref{thm_Fpsigamma_prorep} and Proposition \ref{prop_stable_representable_ext_quot} again, the functor $F_{\alpha_i} (I_{B^- (\mathbb{Q}_p)}^{\GL_n (\mathbb{Q}_p)} \widetilde{\delta})$ is representable. 
It can also be shown that $F_{\alpha_i} (I_{B^- (\mathbb{Q}_p)}^{\GL_n (\mathbb{Q}_p)} \widetilde{\delta})$ is representable by a quotient $\mathcal{D}$ of a generalized $(\varphi, \Gamma)$-module associated with the universal extension class in 
%\begin{align*}
%\Ext_{\varphi, \Gamma}^1 &(\mathcal{R}_E (\delta_{\alpha_i}), \Ext_{\varphi, \Gamma}^1 (\mathcal{R}_E (\delta_{\alpha_i}), \mathcal{R}_E (\delta_{\alpha_i})) \otimes_E \mathcal{R}_E (\delta_{\alpha_i})) \twoheadrightarrow \\ 
%&\Ext_{\varphi, \Gamma}^1 (\mathcal{R}_E (\delta_{\alpha_i}), \Ext_{\varphi, \Gamma}^1 (\mathcal{R}_E (\delta_{\alpha_i}), \mathcal{R}_E (\delta_{\alpha_i})) \otimes_E \mathcal{R}_E (\delta_{\alpha_i}) / t^{1 + \langle \lambda, \alpha_i^{\vee} \rangle}). 
%\end{align*}
\[
\Ext_{\varphi, \Gamma}^1 (\mathcal{R}_E (\delta_{\alpha_i}), \Ext_{\varphi, \Gamma}^1 (\mathcal{R}_E (\delta_{\alpha_i}), \mathcal{R}_E (\delta_{\alpha_i})) \otimes_E \mathcal{R}_E (\delta_{\alpha_i})). 
\]
Hence, by Lemma \ref{lem_representability_left_exact}, Proposition \ref{prop_ext_BDPS1_compare}, and (\ref{eq_Dalpha_ipart_isom}), we have a surjective morphism of generalized $(\varphi, \Gamma)$-modules 
\begin{equation}
\label{eq_surj_phigamma_to_D}
(\Ext_{\varphi, \Gamma}^1 (\mathcal{R}_E (\delta_{\alpha_i}), \mathcal{R}_E (\delta_{\alpha_i})) \otimes_E\mathcal{R}_E (\delta_{\alpha_i}) / t^{1 + \langle \lambda, \alpha_i^{\vee} \rangle} \ - \ \mathcal{R}_E (\delta_{\alpha_i})) \twoheadrightarrow \mathcal{D}. 
\end{equation}

On the other hand, we have the following inclusions in the category $\Rep_E^{\la, c} (B(\mathbb{Q}_p))$ by \cite[\S 2.8]{Eme06c}
\[
C_c^{\sm} (N(\mathbb{Q}_p), \widetilde{\delta}) \subset I_{B^- (\mathbb{Q}_p)}^{\GL_n (\mathbb{Q}_p)} \widetilde{\delta} \subset (\Ind_{B^- (\mathbb{Q}_p)}^{\GL_n (\mathbb{Q}_p)} \widetilde{\delta})^{\la}. 
\]
%$I_{B^- (\mathbb{Q}_p)}^{\GL_n (\mathbb{Q}_p)} \widetilde{\delta}$ \cite[\S 2.8]{Eme06c}
%\cite[Lemma 3.35]{Din24c}
%Then by \cite[Th\'eor\`eme 3.3.1] and the proof of \cite[]
Moreover, we have the natural surjection of Fr\'echet $(\psi, \Gamma)$-modules
\[
C_c^{\sm} (N(\mathbb{Q}_p), \widetilde{\delta})^{\vee} \twoheadrightarrow C^{\sm} (N_{\alpha} (\mathbb{Q}_p) \cap N_0 (\mathbb{Q}_p), \widetilde{\delta})^{\vee}
\]
Recall that an isomorphism (of $p$-adic Lie groups) $N_0 / N_0^{\alpha_i} \cong \mathbb{Z}_p$ is induced by $N(\mathbb{Q}_p) / N^{\alpha_i} (\mathbb{Q}_p) \cong N_{\alpha} (\mathbb{Q}_p) \overset{\iota_{\alpha}}{\cong} \mathbb{Q}_p$. 
Thus we have an isomorphism of Fr\'echet $\mathcal{R}_E^+$-modules $C_c^{\la} (N_{\alpha} (\mathbb{Q}_p) \cap N_0, \widetilde{\delta})^{\vee} \cong \mathcal{R}_E^+$ by Amice isomorphism with respect to the isomorphisms $N_{\alpha} (\mathbb{Q}_p) \cap N_0 \cong N_0 / N_0^{\alpha_i} \cong \mathbb{Z}_p$. 
In addition, the element $t \in \mathcal{R}_E^+$ acts on $C^{\la} (N_{\alpha} (\mathbb{Q}_p) \cap N_0, \widetilde{\delta})^{\vee}$ by the derivation. Thus we have an isomorphism of Fr\'echet $\mathcal{R}_E^+$-modules $C^{\sm} (N_{\alpha} (\mathbb{Q}_p) \cap N_0, \delta)^{\vee} \cong \mathcal{R}_E^+ / t$ (cf.\ the proof of \cite[Lemme 3.3.5]{BD19}) and also an isomorphism of Fr\'echet $(\psi, \Gamma)$-modules $C^{\sm} (N_{\alpha} (\mathbb{Q}_p) \cap N_0, \delta)^{\vee} \cong \mathcal{R}_E^+ (\delta_{\alpha_i}) / t$ by considering the $(\psi, \Gamma)$-action on $\delta$. 
Therefore, similarly to the proof of Proposition \ref{prop_indcharext_representable}, we have a surjective morphism of generalized $(\varphi, \Gamma)$-modules 
\begin{equation}
\label{eq_surj_phigamma_from_D}
\mathcal{D} \twoheadrightarrow (\Ext_{\varphi, \Gamma}^1 (\mathcal{R}_E (\delta_{\alpha_i}), \mathcal{R}_E (\delta_{\alpha_i})) \otimes_E\mathcal{R}_E (\delta_{\alpha_i}) / t \ - \ \mathcal{R}_E (\delta_{\alpha_i})). 
\end{equation}

%Finally, any Jordan--H\"older factor of $I_{B^- (\mathbb{Q}_p)}^{\GL_n (\mathbb{Q}_p)} \widetilde{\delta} \subset \Ind_{B^- (\mathbb{Q}_p)}^{\GL_n (\mathbb{Q}_p)} \widetilde{\delta}$ is one of $\Ind_{B^- (\mathbb{Q}_p)}^{\GL_n (\mathbb{Q}_p)} \delta$ in the category of admissible locally analytic representations of $\GL_n (\mathbb{Q}_p)$. 
We may deduce that there is a surjective morphism from a generalized $(\varphi, \Gamma)$-module $D_{\alpha_i} (\pi)$ to $\mathcal{R}_E (\delta_{\alpha_i}) / t^{1 + \langle \lambda, \alpha_i^{\vee} \rangle}$ for any closed subrepresentation $\pi \subset (\Ind_{B^- (\mathbb{Q}_p)}^{\GL_n (\mathbb{Q}_p)} \delta)^{\la}$ because the locally analytic socle of the locally analytic representation $(\Ind_{B^- (\mathbb{Q}_p)}^{\GL_n (\mathbb{Q}_p)} \delta)^{\la}$ of $\GL_n (\mathbb{Q}_p)$ is $\pi^{\lalg} (D)$ and $D_{\alpha_i} (\pi^{\lalg} (D)) \cong \mathcal{R}_E (\delta_{\alpha_i}) / t^{1 + \langle \lambda, \alpha_i^{\vee} \rangle}$ by Proposition \ref{prop_ext_BDPS1_compare} (1) (and Remark \ref{rem_REdeltaalphai}). 
Therefore, it follows that the finite presented $\mathcal{R}_E$-module $\mathcal{D} = D_{\alpha_i} (I_{B^- (\mathbb{Q}_p)}^{\GL_n (\mathbb{Q}_p)} \widetilde{\delta})$ does not have elementary divisors $t^k$ for any nonnegative integer $k < 1 + \langle \lambda, \alpha_i^{\vee} \rangle$ by considering the intersection of $I_{B^- (\mathbb{Q}_p)}^{\GL_n (\mathbb{Q}_p)} \widetilde{\delta}$ and the filtration of admissible locally analytic representations of $\GL_n (\mathbb{Q}_p)$
\[
0 \subset \Ind_{B^- (\mathbb{Q}_p)}^{\GL_n (\mathbb{Q}_p)} (\delta \otimes_E \Ext_{T(\mathbb{Q}_p)}^1 (\delta, \delta))^{\la} \subset (\Ind_{B^- (\mathbb{Q}_p)}^{\GL_n (\mathbb{Q}_p)} \widetilde{\delta})^{\la}. 
\]
Thus the theorem follows from (\ref{eq_surj_phigamma_to_D}) and (\ref{eq_surj_phigamma_from_D}). 
\end{proof}

In the following, let $D \coloneqq D_{\alpha_i} (\delta_{\alpha_i})$, $\overline{D} \coloneqq \overline{D}(\alpha_i, \lambda)$, and $D' \coloneqq D(I, \lambda)$ for $I = \{ \varphi_{j_1}, \ldots, \varphi_{j_i} \}$ for ease of notation. 

\begin{corollary}
\label{cor_Epsilon_prime}
Let $I \subset \{ \varphi_0, \ldots, \varphi_{n-1} \}$ be a subset such that $|I| = i$. 
\begin{enumerate}
\item $D_{\alpha_i}$ induces the following zero map
\[
\mathcal{E}'_I \colon \Ext_{\GL_n (\mathbb{Q}_p)}^1 (\pi^{\lalg}(D), C(I, \lambda)) \twoheadrightarrow \Ext_{\varphi, \Gamma}^1 (D(I, \lambda), \overline{D}(\alpha_i, \lambda)) = 0
\]
\item $D_{\alpha_i}$ induces the following surjective homomorphism
\[
\mathcal{E}'_{\alpha_i} \colon \Ext_{\GL_n (\mathbb{Q}_p)}^1 (\pi^{\lalg}(D), V_I) \twoheadrightarrow \Ext_{\varphi, \Gamma}^1 (\mathcal{R}_E (\delta_{\alpha_i}), \overline{D}(\alpha_i, \lambda)), 
\]
%which passes through a surjective homomorphism 
%\[
%\label{eq_Epsilon_prime_pass}
%\Ext_{\GL_n (\mathbb{Q}_p)}^1 (\pi^{\lalg}(D), V_I) / \Ext_{\GL_n (\mathbb{Q}_p)}^1 (\pi^{\lalg}(D), \pi^{\lalg}(D)) \twoheadrightarrow \Ext_{\varphi, \Gamma}^1 (\mathcal{R}_E (\delta_{\alpha_i}), \overline{D}(\alpha_i, \lambda))
%\]
%which is inserted into the following exact sequence
%間違い。unrなどが消える。
%\begin{multline*}
%0 \to \Hom_{\cont} (\mathbb{Z}_p^{\ast}, E) \to \Ext^1 (\pi^{\lalg}(D), V_I) \\ 
%\xrightarrow{\mathcal{E}'_{\alpha_i}} \Ext^1 (\mathcal{R}_E (\delta_{\alpha_i}), \mathcal{R}_E (\delta_{\alpha_i})) \to 0. 
%\end{multline*}
%where the image of the second map is genera
\end{enumerate}
\end{corollary}

\begin{proof}
%(1)はdim = 0も説明。
(1): Let $\widetilde{\delta}$ be as in Theorem \ref{thm_Emeindcharext_representable} and $\pi$ be a locally analytic representation associated with an extension class in $\Ext^1 (\pi^{\lalg}(D), C(I, \lambda))$. 
Then there exists a surjective morphism $I_{B^- (\mathbb{Q}_p)}^{\GL_n (\mathbb{Q}_p)} \widetilde{\delta} \twoheadrightarrow \pi$ in $\Rep_E^{\la, c} (\GL_n (\mathbb{Q}_p))$ by \cite[Lemma 3.35]{Din24c}. 
The surjection induces an injective morphism of generalized $(\varphi, \Gamma)$-modules $D_{\alpha_i} (\pi) \hookrightarrow D_{\alpha_i} (I_{B^- (\mathbb{Q}_p)}^{\GL_n (\mathbb{Q}_p)} \widetilde{\delta})$ by Theorem \ref{thm_Emeindcharext_representable} and $D_{\alpha_i} (\pi)$ is associated with the corresponding extension class in $\Ext_{\varphi, \Gamma}^1 (D(I, \lambda), \overline{D}(\alpha_i, \lambda))$.  
The vanishing 
\[
\Ext_{\varphi, \Gamma}^1 (D', \overline{D}) = \Ext_{\varphi, \Gamma}^1 (D(I, \lambda), \overline{D}(\alpha_i, \lambda)) = 0
\]
follows from the exact sequence 
\[
0 \to \Ext_{\varphi, \Gamma}^1 (D', D') \to \Ext_{\varphi, \Gamma}^1 (D', D) \to \Ext_{\varphi, \Gamma}^1 (D', \overline{D}) \to 0
\]
and that $\dim_E \Ext_{\varphi, \Gamma}^1 (D', D') = \dim_E \Ext_{\varphi, \Gamma}^1 (D', D) = 2$. 
Thus $D_{\alpha_i}$ induces the zero map $\mathcal{E}'_I$. 

(2): Let $\widetilde{\pi}$ be a locally analytic representation associated with an extension class in $\Ext^1 (\pi^{\lalg}(D), V_I)$. 
Then there exists an injective morphism $\widetilde{\pi} \hookrightarrow I_{B^- (\mathbb{Q}_p)}^{\GL_n (\mathbb{Q}_p)} \widetilde{\delta}$ in $\Rep_E^{\la, c} (\GL_n (\mathbb{Q}_p))$ by \cite[Lemma 3.35]{Din24c}. 
The injection induces a surjective morphism of generalized $(\varphi, \Gamma)$-modules $D_{\alpha_i} (I_{B^- (\mathbb{Q}_p)}^{\GL_n (\mathbb{Q}_p)} \widetilde{\delta}) \twoheadrightarrow D_{\alpha_i} (\widetilde{\pi})$ by Theorem \ref{thm_Emeindcharext_representable} and $D_{\alpha_i} (\widetilde{\pi})$ is associated with the corresponding extension class in $\Ext_{\varphi, \Gamma}^1 (\mathcal{R}_E (\delta_{\alpha_i}), \overline{D}(\alpha_i, \lambda))$. 
Thus $D_{\alpha_i}$ induces the map $\mathcal{E}'_{\alpha_i}$. 
\end{proof}

%phi-generic not (very) critical caseを書いた方がよさそうか。

%long exact sequenceとunramifiedの寄与が消える議論。
Now we consider the situation where $i \neq j$ for the results above. 
Since $\Hom_{\varphi, \Gamma} (D, D) \cong \Hom_{\varphi, \Gamma} (D, \overline{D})$ and $\Ext_{\varphi, \Gamma}^2 (D, D') = 0$, We have the following short exact sequence
\begin{equation}
\label{eq_Ext1_D_exact}
0 \to \Ext_{\varphi, \Gamma}^1 (D, D') \to \Ext_{\varphi, \Gamma}^1 (D, D) \to \Ext_{\varphi, \Gamma}^1 (D, \overline{D}) \to 0.
\end{equation}
and then we have 
\begin{equation}
\label{eq_dim_H1barD}
\dim_E \Ext_{\varphi, \Gamma}^1 (D, \overline{D}) = \dim_E \Ext_{\varphi, \Gamma}^1 (D, D) - \dim_E \Ext_{\varphi, \Gamma}^1 (D, D') = 2 - 1 = 1. 
\end{equation}
The following lemma states that the logarithmic portion of $\Ext_{\varphi, \Gamma}^1 (D, D) \cong \Hom(\mathbb{Q}_p^{\ast}, E)$ survives even in $\Ext_{\varphi, \Gamma}^1 (D, \overline{D})$.

\begin{lemma}
\label{lem_logp_survive}
%logが生き残る。
The kernel of the third map $\Ext_{\varphi, \Gamma}^1 (D, D) \to \Ext_{\varphi, \Gamma}^1 (D, \overline{D})$ in (\ref{eq_Ext1_D_exact}) is generated by the logarithmic vector $\log_p \in \Hom(\mathbb{Q}_p^{\ast}, E) \cong \Ext_{\varphi, \Gamma}^1 (D, D)$. 
\end{lemma}

\begin{proof}
By twisting an appropriate rank one $(\varphi, \Gamma)$-module, it suffices to show that the image of the map $\Ext_{\varphi, \Gamma}^1 (\mathcal{R}_E, t^k \mathcal{R}_E) \to \Ext_{\varphi, \Gamma}^1 (\mathcal{R}_E, \mathcal{R}_E)$ is generated by $\log_p$ for any positive integer $k$. 
The map is isomorphic to the map of first $(\varphi, \Gamma)$-cohomology modules $H_{\varphi, \Gamma}^1 (t^k \mathcal{R}_E) \to H_{\varphi, \Gamma}^1 (\mathcal{R}_E)$ (cf.\ e.g., \cite[\S 2.1]{Col08}). 
Fix a topological generator $\gamma \in \Gamma$ and let $C_{\varphi, \Gamma}^{\bullet} (-)$ denote Herr complexes (cf.\ loc.\ cit.). 
%An element in $C_{\varphi, \Gamma}^1 (t^k \mathcal{R}_E)$ can be written as $(t^k x, t^k y)$, where $x, y \in \mathcal{R}_E$ that satisfies
%\begin{align}
%\label{eq_Herr1_tkR}
%&\varphi(t^k y) - t^k y = \gamma(t^k x) - t^k x. \notag \\ 
%\Longrightarrow \ &p^k t^k \varphi(y) - t^k y = \varepsilon(\gamma)^k t^k \gamma(x) - t^k x. \notag \\ 
%\Longrightarrow \ &p^k \varphi(y) - y = \varepsilon(\gamma)^k \gamma(x) - x. 
%\end{align}
%Suppose that the image of $(t^k x, t^k y)$ in $H_{\varphi, \Gamma}^1 (t^k \mathcal{R}_E)$ is nonzero. 
%It follows that $x \neq 0$ from $H_{\varphi, \Gamma}^0 (t^k \mathcal{R}_E) = 0$. 
The images of elements $(1, 0), (0, 1) \in C_{\varphi, \Gamma}^1 (\mathcal{R}_E)$ in $H_{\varphi, \Gamma}^1 (\mathcal{R}_E)$ correspond to respectively constant multiples of $\log_p$ and $v_p$. 
%We also have a natural isomorphism $H_{\varphi, \Gamma}^1 (\mathcal{R}_E) \xrightarrow{\sim} H_{\varphi, \Gamma}^1 (t^{-k} \mathcal{R}_E)$. 
Then it follows that the image of the map $H_{\varphi, \Gamma}^1 (t^k \mathcal{R}_E) \to H_{\varphi, \Gamma}^1 (\mathcal{R}_E)$ is generated by $(1, 0)$ from \cite[Th\'eor\`eme 2.22]{Col08}. 
\end{proof}

\begin{remark}
\label{rem_unr_survive}
By Lemma \ref{lem_logp_survive} and the construction of the isomorphism in Lemma \ref{lem_char_laext_lalgVI}, the kernel of the map $\mathcal{E}'_{\alpha_i}$ in Corollary \ref{cor_Epsilon_prime} (2) is the kernel of the following composite
\begin{align*}
\Hom_{\sm} (T(\mathbb{Q}_p), E) \bigoplus_{\Hom_{\sm} (M^i (\mathbb{Q}_p), E)} \Hom(M^i (\mathbb{Q}_p), E) \hookrightarrow \Hom(T(\mathbb{Q}_p), E) \\ 
\xrightarrow{- \circ \lambda_{\alpha^{\vee}}} \Hom(\mathbb{Q}_p^{\ast}, E) \twoheadrightarrow Ev_p, 
\end{align*}
where the first term is the source of the isomorphism (\ref{eq_Ext1_lalg_VI}) and the last map is the projection $E\log_p + Ev_p \twoheadrightarrow Ev_p$. 
%Consequently, the map (\ref{eq_Epsilon_prime_pass}) is corresponding to the map via (\ref{eq_Ext1_lalg_VI})
%\begin{equation}
%\label{eq_}
%\Ext_{\varphi, \Gamma}^1 (\pi^{\lalg} (D), V_I) \to \Ext_{\varphi, \Gamma}^1 (\pi^{\lalg}, C(I, \lambda))
%\Hom(Z_{M^i} (\mathbb{Q}_p) / Z_{\GL_n} (\mathbb{Q}_p), E) \xrightarrow{\sim} \Hom(\mathbb{G}_m (\mathbb{Q}_p), E)
%end{equation}
%where the first map is induced from an isomorphism of algebraic split tori. 
%In addition, the kernel of the map is 
\end{remark}

Let $\overline{\Ext}_{\varphi, \Gamma}^1 (\overline{D}, \overline{D})$ be the $E$-vector space of extension classes of generalized $(\varphi, \Gamma)$-modules which are finite free as a $\mathcal{R}_E / t^{1 + \langle \lambda, \alpha_i^{\vee} \rangle}$-module. 

\begin{lemma}
\label{lem_barExt_Ext}
There exists a natural isomorphism $\overline{\Ext}_{\varphi, \Gamma}^1 (\overline{D}, \overline{D}) \cong \Ext_{\varphi, \Gamma}^1 (D, \overline{D})$. 
In particular, $\dim_E \overline{\Ext}_{\varphi, \Gamma}^1 (\overline{D}, \overline{D}) = 1$. 
\end{lemma}

\begin{proof}
By tensoring with $\overline{D}^{-1} \coloneqq \mathcal{R}_E (-\lambda \circ \lambda_{\alpha_i^{\vee}}) / t^{1 + \langle \lambda, \alpha_i^{\vee} \rangle}$, we may reduce to construct a natural isomorphism 
\begin{equation}
\label{eq_barext_isom_ext}
\overline{\Ext}_{\varphi, \Gamma}^1 (\overline{\mathcal{R}}_E, \overline{\mathcal{R}}_E) \cong \Ext_{\varphi, \Gamma}^1 (\mathcal{R}_E, \overline{\mathcal{R}}_E)
\end{equation}
in which $\overline{\mathcal{R}}_E \coloneqq \mathcal{R}_E / t^{1 + \langle \lambda, \alpha_i^{\vee} \rangle}$. 
By the argument of \cite[\S 2.1]{Col08}, the LHS of (\ref{eq_barext_isom_ext}) is calculated by the first cohomology of the following complex
\begin{equation}
\label{eq_Herr_bar}
0 \to \overline{\mathcal{R}}_E \xrightarrow{(\gamma - 1, \varphi -1)} \overline{\mathcal{R}}_E \oplus \overline{\mathcal{R}}_E \xrightarrow{(\varphi - 1, 1 - \gamma)} \overline{\mathcal{R}}_E \to 0, 
\end{equation}
which is the analog of Herr complex over $\overline{\mathcal{R}}_E$. 
By the similar argument, we have $\Ext_{\varphi, \Gamma}^1 (\mathcal{R}_E, \overline{\mathcal{R}}_E) \cong H_{\varphi, \Gamma}^1 (\overline{\mathcal{R}}_E)$ and $H_{\varphi, \Gamma}^1 (\overline{\mathcal{R}}_E)$ is also calculated by the first cohomology of the complex (\ref{eq_Herr_bar}) as in \cite{Liu07}, and then we get the isomorphism (\ref{eq_barext_isom_ext}). 
The last assertion follows from (\ref{eq_dim_H1barD}). 
\end{proof}

By Proposition \ref{prop_ext_BDPS1_compare} and a similar argument to that in Corollary \ref{cor_Epsilon_prime}, we obtain the following theorem. 

\begin{theorem}
\label{thm_Epsilon_prime_ineqj}
Let $1 \leq i, j \leq n-1$ be positive integers such that $i \neq j$ and $I \subset \{ \varphi_0, \ldots, \varphi_{n-1} \}$ be a subset such that $|I| = i$. 
%\item $D_{\alpha_j}$ induces the following zero map
%\[
%\Ext_{\GL_n (\mathbb{Q}_p)}^1 (\pi^{\lalg}(D), C(I, \lambda)) \twoheadrightarrow \Ext_{\varphi, \Gamma}^1 (D(I, \lambda), \overline{D}(\alpha_i, \lambda)) = 0
%\]
%zero mapだった方は縮約が起こるためよくわかっていない。
Then $D_{\alpha_j}$ induces the following surjective homomorphism
\[
\Ext_{\GL_n (\mathbb{Q}_p)}^1 (\pi^{\lalg}(D), V_I) \twoheadrightarrow \overline{\Ext}_{\varphi, \Gamma}^1 (\overline{D}(\alpha_j, \lambda), \overline{D}(\alpha_j, \lambda)). 
\]
\end{theorem}

\begin{remark}
\label{rem_smind_Falpha+}
%結局w_0以外のパートもあるのでlaind全体のstabilityは非自明そうか。
%In fact, the locally analytic induction $(\Ind_{B(\mathbb{Q}_p)}^{\GL_n (\mathbb{Q}_p)} \widetilde{\delta})^{\la}$ and the Emerton induction $I_{B(\mathbb{Q}_p)}^{\GL_n (\mathbb{Q}_p)} \widetilde{\delta}$ are stable in the sense of Definition \ref{def_stable_pi} by the argument of the proof of \cite[Proposition 3.4.4]{BD19}. 
While $D_{\alpha_i} ((\Ind_{B(\mathbb{Q}_p)}^{\GL_n (\mathbb{Q}_p)} \delta)^{\sm})$ and $(\Ind_{B(\mathbb{Q}_p)}^{\GL_n (\mathbb{Q}_p)} \delta)^{\la}$ are cyclic as $\mathcal{R}_E$-modules, the smooth induction $(\Ind_{B(\mathbb{Q}_p)}^{\GL_n (\mathbb{Q}_p)} \delta)^{\sm}$ has the rank $n!$ associated (Emerton--) Jacquet module. 
Then Proposition \ref{prop_Malpha_modX} shows that the cardinal of the set of generators of an associated pro-generalized $(\varphi, \Gamma)$-module $\overline{D}_{\alpha_i}^+ (\pi(D))$ over $\mathcal{R}_E^+$ with %$F_{\alpha_i}^+ (\Ind_{B(\mathbb{Q}_p)}^{\GL_n (\mathbb{Q}_p)} \widetilde{\delta})^{\sm}$ 
$(\Ind_{B(\mathbb{Q}_p)}^{\GL_n (\mathbb{Q}_p)} \delta)^{\sm}$ (See Lemma \ref{lem_Dalphai+_pilalg_surj}) as an $\mathcal{R}_E^+$-module is at least $n!$. 
\end{remark}

%\begin{definition}
%$D_{\alpha}^{\fs}$の定義。一般には$J_B^{G, \vee}$のquotientであることに注意(EJは$\eta$によるtwistを考えていない)。
%\end{definition}

\section{Partial adjunction theorem for generalized $(\varphi, \Gamma)$-modules}
\label{sec_partial_adjunction}

\subsection{Global settings}
\label{subsec_global_settings}

%BHSの復習。BD25 3節でよい？

We will specify global settings for formulating the main theorem in Section \ref{subsec_partial_adjunction}. 
The setting is the same as in \cite[\S 3.1]{BD25}. 
We normalize classical $p$-adic local Langlands correspondence as in \cite[\S 4]{BS06}. 

Let $F^+$ be a totally real number field, $F / F^+$ be a CM extension, $G/F^+$ be a unitary group such that $G \times_{F^+} F \cong \GL_n$ for an integer $n \geq 2$ and $G(F^+ \otimes_{\mathbb{Q}} \mathbb{R})$ is compact. 
Let $S_p$ be the set of places of $F^+$ over $p$ and we assume that each place in $S_p$ split in $F$. 
Let $U^p \coloneqq \prod_{v \nmid p} U_v \subset G(\mathbb{A}_{F^+}^{\infty, p})$ be a sufficiently small (cf.\ \cite[\S 3.3]{CHT08}) compact open subgroup. 
We write 
\[
\widehat{S}(U^p, E) \coloneqq \{ f \colon G(F^+) \backslash G(\mathbb{A}_{F^+}^{\infty}) / U^p \to E \ | \ f \ \text{is continuous} \}
\]
for the $0$-th completed cohomology attached to $U^p$. 

Let $\overline{S}$ be the set of finite places $v$ of $F^+$ such that $v \nmid p$, $v$ is totally decomposed in $F$, and $U_v \subset G(F_v^+)$ is a maximal compact open subgroup. 
Let $S$ be the set of finite places of $F^+$ which are not contained in $\overline{S}$. 
For each finite place $\widetilde{v}$ of $F$ over a place $v$ of $F^+$, we fix isomorphisms of algebraic groups $\iota_{\widetilde{v}} \colon G(F_v^+) \xrightarrow{\sim} G(F_{\widetilde{v}}) \xrightarrow{\sim} \GL_n (F_{\widetilde{v}})$. 
For each place $v \in S$, fix a place $\widetilde{v}$ of $F$.  
Let $\mathbb{T}(U^S)$ denote the polynomial $\mathcal{O}_E$-algebra generated by 
\[
T_{\widetilde{v}}^{(j)} \coloneqq [ U_v \iota_{\widetilde{v}}^{-1} \diag(1, \ldots, 1, \varpi_{\widetilde{v}}, \ldots, \varpi_{\widetilde{v}}) U_v ], 
\]
where $\widetilde{v}$ is a finite place over $v \in \overline{S}$, $\varpi_v \in F_{\widetilde{v}}$ is an uniformizer, $j = 1, \ldots, n$, and there are $j$ entries of $\varpi_{\widetilde{v}}$ in the diagonal matrix. 
Then $\widehat{S}(U^p, E)$ is equipped with an action of $\mathbb{T}(U^S)[1/p]$ which commutes with the action of $G(F^+ \otimes_{\mathbb{Q}} \mathbb{Q}_p)$. 

Let $r \colon \Gal(\overline{F}/F) \to \GL_n (E)$ be a continuous representation such that
\begin{itemize}
\item $r$ is absolutely irreducible and unramified at places of $F$ over $\overline{S}$. 
\item $r^c \cong r^{\vee} \otimes_E \varepsilon^{1-n}$ where $\rho^c (g) \coloneqq \rho(cgc)$ for $g$ is an element in the Galois group $\Gal(F^S / F)$ of maximal unramified extension $F^S / F$ outside $S$ with $c$ being the complex conjugation. 
\end{itemize}
We may associate $r$ with the unique maximal ideal $\mathfrak{m}_r \subset \mathbb{T}(U^S)[1/p]$ whose residual field is $E$, such that the characteristic polynomial $\rho(\mathrm{Frob}_{\widetilde{v}})$ of a geometric Frobenius $\mathrm{Frob}_{\widetilde{v}} \in \Gal(\overline{F}/F)$ at $\widetilde{v}$ is 
\[
%unnormalized case X^n + \cdots + (-1)^j (N\widetilde{v})^{\frac{j(j-1)}{2}} \theta_{\rho} (T_{\widetilde{v}}^{(j)}) X^{n-j} + \cdots + (-1)^n (N\widetilde{v})^{\frac{n(n-1)}{2}} \theta_{\rho} (T_{\widetilde{v}}^{(n)}), 
X^n + \cdots + (-1)^j \theta_r (T_{\widetilde{v}}^{(j)}) X^{n-j} + \cdots + \theta_r (T_{\widetilde{v}}^{(n)}), 
\]
where $N\widetilde{v}$ is the order of the residue field of $F_{\widetilde{v}}$ and $\theta_r$ is the composite $\mathbb{T}(U^S)[1/p] \twoheadrightarrow \mathbb{T}(U^S)[1/p]/\mathfrak{m}_r \xrightarrow{\sim} E$, for each $v \in \overline{S}$ and $\widetilde{v} | v$. 

Fix a places $\wp$ of $F^+$ over $p$ and $\widetilde{\wp}$ of $F$ over $\wp$. 
We set $\displaystyle U_p^{\wp} \coloneqq \prod_{v|p, \ v \neq \wp} U_v$ and $U^{\wp} \coloneqq U^p U_p^{\wp}$. 
For a $\mathbb{Q}_p$-algebraic representation $W^{\wp}$ of $\displaystyle \prod_{v|p, \ v \neq \wp} G(F_v^+)$, which is seen to be the representation of $G(F^+ \otimes_{\mathbb{Q}} \mathbb{Q}_p)$ via the projection $\displaystyle G(F^+ \otimes_{\mathbb{Q}} \mathbb{Q}_p) \twoheadrightarrow \prod_{v|p, \ v \neq \wp} G(F_v^+)$, we set  
\[
\widehat{S}(U^{\wp}, W^{\wp}) \coloneqq (\widehat{S}(U^p, E) \otimes_E W^{\wp})^{U_p^{\wp}}. 
\]
Let $(-)^{\lalg}$ denote the subspace of locally algebraic vectors (cf.\ \cite[\S 4.2]{Eme17}). 
We assume that $\widehat{S}(U^{\wp}, W^{\wp})^{\lalg}[\mathfrak{m}_r] \neq 0$. 
%In the following, we assume 
%\begin{enumerate}
%\item $\widehat{S}$
%\end{enumerate}
Note that it follows that $r_{\widetilde{\wp}} \coloneqq r |_{\Gal(\overline{F}_{\widetilde{\wp}}/F_{\widetilde{\wp}})}$ is de Rham from the assumption. 

%TW assumption

In the following, we make assumptions so-called Taylor--Wiles assumption (cf.\ \cite[\S 2.6]{CEG+14}), which is based on the results regarding local-global compatibility in \cite{CEG+14}, and subsequent results, such as those in \cite[\S 5]{BHS17}, depend on it. 
Let $\overline{r}$ denote the mod $p$ semi-simplification of $r$. 
%Let $\mathfrak{m}_{\overline{r}} \subset \mathbb{T}(U^S)$ be the maximal ideal associated with $\overline{r}$. 
%Let $\mathfrak{m}_{\overline{r}} \subset \mathbb{T}(U^S)$ be the maximal ideal such that the characteristic polynomial of $\overline{r} (\mathrm{Frob_{\widetilde{v}}})$ for $v \in S$ is 
%\[
%X^n + \cdots + (-1)^j \omega_r (T_{\widetilde{v}}^{(j)}) X^{n-j} + \cdots + \omega_r (T_{\widetilde{v}}^{(n)}), 
%\]
%where $\omega_{\overline{r}}$ is the composite $\mathbb{T}(U^S) \twoheadrightarrow \mathbb{T}(U^S) / \mathfrak{m}_{\overline{r}} \xrightarrow{\sim} k_E$ in which $k_E$ is the residue field of $\mathcal{O}_E$. 

\begin{assumption}[Taylor--Wiles assumption] 
\label{asm_TW}
\leavevmode
\begin{enumerate}
\item $p > 2$. 
\item $F/F^+$ is unramified and $F$ does not contain a non-trivial $p$-th root $\zeta_p$ of unity. 
\item $G$ is quasi-split at all finite places of $F^+$. 
\item $U_v$ is hyperspecial for each finite place $v$ of $F^+$ which is inert in $F$. 
\item $\overline{r}$ is absolutely irreducible and $\overline{r} (\Gal(\overline{F(\zeta_p)}/F(\zeta_p)))$ is adequate \cite[Definition 2.20]{Tho17}. 
\end{enumerate}
\end{assumption}

In what follows, we assume Assumption \ref{asm_TW}. 
Let $\rho \coloneqq r_{\widetilde{\wp}} = r|_{\Gal(\overline{F}_{\widetilde{\wp}} / F_{\widetilde{\wp}})}$ and $\Pi(\rho)^{\la} \coloneqq \widehat{S}(U^{\wp}, W^{\wp})^{\la} [\mathfrak{m}_r]$. 
Suppose that $\rho$ is Hodge--Tate regular crystalline and $\varphi$-generic, that is, $\rho$ is crystalline, the Frobenius action $\varphi$ on $D_{\crys} (\rho)$ has (generalized) eigenvalues $\varphi_1, \ldots, \varphi_n$ such that $\varphi_i / \varphi_j \notin \{ 1, p \}$ for $1 \leq i, j \leq n$ and $i \neq j$, and $\rho$ has distinct Hodge--Tate weights. 
In addition, we also suppose that $D = D_{\rig} (\rho)$, where $D_{\rig} (\rho)$ is the associated $(\varphi, \Gamma)$-module over $\mathcal{R}_E$ by the equivalence of Fontaine. 

Breuil--Herzig \cite{BH19} has constructed a finite length admissible locally analytic representation $\Pi(\rho)^{\fs}$, which reflects the criticality of $\rho$ and contains a locally analytic extension of $\bigoplus_{1 \leq |I| \leq n-1} C(I, \lambda)$ by $\pi^{\lalg} (D)$ (cf.\ \cite[Proposition 5.9 (i)]{BH19}).
%, which we denote as $\Pi(\rho)_1^{\la}$. 
They have also shown the existence of injective map of locally analytic representations of $\GL_n (\mathbb{Q}_p)$ (\cite[Theorem 5.3.3]{BHS17}, \cite[Corollary 5.16]{BH19})
\begin{equation}
\label{eq_BH19_embedding}
(\Pi(\rho)^{\fs} \otimes \varepsilon^{n-1})^{\oplus m} \hookrightarrow \Pi(\rho)^{\la}, 
\end{equation}
where $m$ is a positive integer. 
However, in case $n \geq 3$, the representation $\Pi(\rho)^{\fs}$ does not have enough information to identify $\rho$. 

More recently, new subquotients of $\Pi(\rho)^{\la}$ not belonging to $\Pi(\rho)^{\fs}$ has been discovered by Hellmann--Hernandez--Schraen \cite{HHS24}, Ding \cite{Din24a} in the case $n = 3$ and by Ding \cite{Din24c}, Breuil--Ding \cite{BD25} in the case $n \geq 3$. 
%Locally analytic extension classes are able to identify $\rho$ if $\rho$ is ``not very critical''
To explain that, we recall the construction of ``$\pi(D)$'' in \cite[Definition 2.2.6]{BD25}. 
Let $\pi_R (D)$ be the unique closed subrepresentation of $\Pi(\rho)^{\fs}$ of the form $\displaystyle (\pi^{\lalg} (D) \ - \ \bigoplus_{1 \leq |I| \leq n-1} C(I, \lambda))$. 
The following map 
\[
t_D \colon \Ext_{\GL_n (\mathbb{Q}_p)}^1 (\pi^{\lalg} (D), \pi_R (D)) \twoheadrightarrow \Ext_{\varphi}^1 (D, D) \oplus \Hom_{\Fil} (D, D), 
\]
where $\Ext_{\varphi}^1$ denotes the $E$-vector space of extension classes of $\varphi$-modules and $\Hom_{\Fil}$ denotes the $E$-vector space of endomorphisms which are compatible with the Hodge filtration, was constructed in \cite[Proposition 2.2.4]{BD25}. 
Finally, let $\pi(D)$ be the admissible locally analytic representation of $\GL_n (\mathbb{Q}_p)$ associated with the image of the canonical vector of the source of the natural composite 
\begin{align*}
&\Ext_{\GL_n (\mathbb{Q}_p)}^1 (\pi^{\lalg} (D), \pi_R (D)) \otimes_E \Ext_{\GL_n (\mathbb{Q}_p)}^1 (\pi^{\lalg} (D), \pi_R (D))^{\vee} \\ 
\twoheadrightarrow &\Ext_{\GL_n (\mathbb{Q}_p)}^1 (\pi^{\lalg} (D), \pi_R (D)) \otimes_E \ker(t_D)^{\vee} \\ 
\xrightarrow{\sim} &\Ext_{\GL_n (\mathbb{Q}_p)}^1 (\pi^{\lalg} (D) \otimes_E \ker(t_D), \pi_R (D)). 
\end{align*}

We say that $\rho$ is \emph{not very critical} if any subset $I \subset \{ \varphi_0, \ldots, \varphi_{n-1} \}$ of cardinality $i \{ 1, \ldots, n-1 \}$ is not very critical in the sense of \cite[Definition 2.6.2]{BD25}. 
%この辺の構成の説明が面倒なので、noncriticalより弱い程度の説明にしておく。
%We note that $\rho$ is not very critical if and only if 
%\[
%t_D (\Ext_{\GL_n (\mathbb{Q}_p)}^1 (\pi^{\lalg}(D), \pi_I (D) / \pi^{\lalg} (D))) = 0
%\]
%for each subset $I \subset \{ \varphi_0, \ldots, \varphi_{n-1} \}$ of cardinality $i \{ 1, \ldots, n-1 \}$ by \cite[Proposition 2.6.1]{BD25}. 
Note that the condition to be not very critical is weaker than noncriticality. 

\begin{theorem}[{\cite[Theorem 1.3 (ii)]{BD25}}]
\label{thm_BD25_main}
If the crystalline representation $\rho$ is not very critical, there exists a continuous $\GL_n (\mathbb{Q}_p) \times \Gal_{\mathbb{Q}_p}$-equivariant injective morphism
\begin{equation}
\label{eq_BD25_main_thm}
\pi(D)^{\oplus m} \otimes \varepsilon^{n-1} = \left( \pi^{\lalg} (D) - \bigoplus_I C(I, \lambda) - \pi^{\lalg}(D)^{\oplus \left( 2^n - 1- \frac{n(n+1)}{2}\right)} \right)^{\oplus m} \otimes \varepsilon^{n-1} \hookrightarrow \Pi(\rho)^{\la}, 
\end{equation}
where $m$ is a positive integer and $I$ runs over subsets of $\{ \varphi_0, \ldots, \varphi_{n-1} \}$ such that $1 \leq |I| \leq n-1$.  
%and $C(I, \lambda)$ is an Orlik--Strauch representation associated to each subset $I \subset \{ \varphi_0, \ldots, \varphi_{n-1} \}$ of eigenvalues of the $\varphi$-action on $D$. 
Moreover, the source of the injection completely determines the $p$-adic Hodge--theoretic information of $\rho$. 
\end{theorem}

%We note that the subrepresentations $(\pi^{\lalg} (D) - \bigoplus_I C(I, \lambda))$ of $\GL_n (\mathbb{Q}_p)$ in the LHS of (\ref{eq_BD25_main_thm}) is the same as $\Pi(\rho)_1^{\fs}$ under the condition in Theorem \ref{thm_BD25_main}. 
The following theorem is a consequence of the results of Section \ref{sec_representability}. 

%thm_BD25_mainの前にextensionの構成について説明する。

%BHS, representabilityの合成

%$\mathrm{pro}-\Phi\Gamma_{E_{\infty}}$のようなobjectにおける$F_{\alpha} (\pi)$のpro-representabilityは一般にもいえそうであるが、定式化していないので、ここでは$F_{\alpha, m}$を用いた定式化をするのがよさそうか。

\begin{theorem}
\label{thm_Dalphai_piD}
Suppose that $\rho$ is noncritical. 
\begin{enumerate}
\item $F_{\alpha_i} (\pi(D))$ is representable by a genuine generalized $(\varphi, \Gamma)$-module of the form 
\begin{equation}
\label{eq_Dalphai_piD}
%((\mathcal{R}_E (\delta_{\alpha_i}) / t^{1 + \langle \lambda, \alpha_i^{\vee} \rangle})^{\oplus \left( 2^n - 1 - \frac{n(n+1)}{2} \right)} \ - \ \mathcal{R}_E (\delta_{\alpha_i})). 
D_{\alpha_i} (\pi(D)) \coloneqq \left( \overline{D}(\alpha_i, \lambda)^{\oplus \left( 2^n - 1 - \frac{n(n+1)}{2} \right)} \ - \ D(\alpha_i, \lambda) \ - \ \overline{D}(\alpha_i, \lambda) \right). 
\end{equation}
\item Fix an additive character $\eta \colon \mathbb{Q}_p \to E_{\infty}^{\ast}$. For each positive integer $1 \leq i \leq n-1$ and $m \geq 1$, there exist surjective morphisms of objects in $\pro$-$\Phi\Gamma_{E_m}$
\[
%D_{\alpha_i, m} (\Pi(\rho)^{\la}) \twoheadrightarrow D_{\alpha_i, m} (\pi(D)) \twoheadrightarrow D_{\alpha_i} (\pi(D)) \widehat{\otimes}_E E_m = D_{\alpha_i} (\pi(D)) \otimes_E E_m. 
%\widehatでなくても成立。
D_{\alpha_i, m} (\Pi(\rho)^{\la}) \twoheadrightarrow D_{\alpha_i, m} (\pi(D)) \twoheadrightarrow D_{\alpha_i} (\pi(D)) \otimes_E E_m. 
\]
\end{enumerate}
\end{theorem}

\begin{proof}
%Representability of $D_{\alpha_i} (\pi_R (D))$
Let $\widetilde{\pi} (D)$ be the universal extension in 
\[
\Ext_{\GL_n (\mathbb{Q}_p)}^1 (\pi^{\lalg} (D) \otimes_E \Ext_{\GL_n (\mathbb{Q}_p)}^1 (\pi^{\lalg} (D), \pi_R (D)), \pi_R (D)). 
\]
In addition, for each refinement $\phi = (\varphi_{j_1}, \ldots, \varphi_{j_n})$, there exist an injective morphism $I_{B^- (\mathbb{Q}_p)}^{\GL_n (\mathbb{Q}_p)} \widetilde{\delta}_{\phi} \hookrightarrow \widetilde{\pi}(D)$ of locally analytic representations of $\GL_n (\mathbb{Q}_p)$, where the source is as in Theorem \ref{thm_Emeindcharext_representable},  by \cite[Lemma 3.4.3]{BD25}. 
Then $F_{\alpha_i} (\widetilde{\pi} (D))$ is representable by a generalized $(\varphi, \Gamma)$-module of the form 
\[
\left( \overline{D}(\alpha_i, \lambda)^{\oplus  (2^n - 2)} \ - \ D(\alpha_i, \lambda) \ - \ \overline{D}(\alpha_i, \lambda) \right). 
\]
by Lemma \ref{lem_representability_left_exact}, Proposition \ref{prop_Falpham_prorep}, Proposition \ref{prop_stable_representable_ext_quot}, Theorem \ref{thm_Emeindcharext_representable}, Corollary \ref{cor_Epsilon_prime}, 
%(2), 
and Theorem \ref{thm_Epsilon_prime_ineqj}. 
Thus the representability of $F_{\alpha_i} (\pi(D))$ by (\ref{eq_Dalphai_piD}) follows from the inclusion $\pi(D) \hookrightarrow \widetilde{\pi}(D)$ and Lemma \ref{lem_representability_left_exact}. 
This proves (1). 
%For the existence of surjective morphisms in $\mathrm{pro}$-$\Phi\Gamma_m$, 

For (2), the first surjection is obtained by Lemma \ref{lem_representability_left_exact} and the construction of pro-objects $D_{\alpha_i,m} (-)$. 
The second surjection is obtained as a quotient of 
%the construction of (pro-)representing (pro-)generalized $(\varphi, \Gamma)$-modules $D_{\alpha_i} (-)$ and that 
the following surjection to the stable object by the proof of \cite[Proposition 3.4.4]{BD25}:
\[
M_{\alpha_i} (\Ind_{B(\mathbb{Q}_p)}^{\GL_n (\mathbb{Q}_p)} (\widetilde{\delta} \widehat{\otimes}_E E_m)) \twoheadrightarrow C^{\la} (N_{\alpha_i} (\mathbb{Q}_p) \cap N_0, \widetilde{\delta} \otimes_E E_m)^{\vee} \cong \mathcal{R}_{E_m}^+ \otimes_E (\widetilde{\delta}^{-1} \circ \lambda_{\alpha_i^{\vee}})
\]
under the notation in Proposition \ref{prop_indcharext_representable}.  
\end{proof}

%\begin{remark}
%BDを取る際にalpha以外の方向の2nd layerはmod Xであり無視されている一方で、各alphaに対応する拡大類の情報が保存されているのでそこからEJ vectorが復元できる。
%↑無視できなさそう。
%\end{remark}

%rmk mod X gen phigmmaとしては別root方向のものも残っていること。

\subsection{Partial adjunction theorem}
\label{subsec_partial_adjunction}

In this subsection, we formulate and prove a statement such as that $(D_{\alpha_i} (\pi(D)))_{1 \leq i \leq n-1}$ as in Theorem \ref{thm_Dalphai_piD} functorially recovers $\pi(D)$. 
This is motivated by the philosophy of $p$-adic Langlands program. 

%1st layerから2nd layerの拡張可能性は今回の議論とは相性が悪い一方で、$\Pi(\rho)^{\la}$内においてはBHS17, BH19などの従来の方法で$\pi^{\lalg} (D)$から拡張されることがわかるため、ここでは2nd layerから3rd layerへの拡張に重点を置く。
While the extendability from $\pi^{\lalg}(D)$ to $\pi_R (D)$ is not well-suited to the current discussion, $\pi^{\lalg}(D)$ can be extended to $\pi_R (D)$ within $\Pi(\rho)^{\la}$ using conventional methods such as in \cite{BHS17} or \cite{BH19}; hence, we will focus here on the extension from $\pi_R (D)$ to $\pi(D)$.
%また、Robba ring $\mathcal{R}_E$上ではCorollary \ref{cor}やRemark \ref{}で見たように、$D_{\alpha_i}(-)$によって主要なlocally analytic extensionの情報がsplitして忘却されてしまう。よって、integral Robba ring $\mathcal{R}_E^+$上の定式化が必要である。
Furthermore, as seen in Corollary \ref{cor_Epsilon_prime} and Remark \ref{rem_unr_survive}, on the Robba ring $\mathcal{R}_E$, the crucial locally analytic extensions gets split and the corresponding information lost by taking $D_{\alpha_i}(-)$. 
Also, extracting structures in which $(X) \subset \mathcal{R}_E^+$ is a proper ideal corresponds to extracting finite slope parts. If we instead consider a structure over such as the Robba ring $\mathcal{R}_E$, an infinite slope part may emerge, or a finite slope component may be eliminated by twisting the additive character $\eta$ and taking $N_m^{\alpha_i}$-coinvariant. 
Therefore, a formulation over the integral Robba ring $\mathcal{R}_E^+$ is needed. 

%D^+の説明。
%Let $M$ be a Fr\'echet $(\psi, \Gamma)$-module and 
Let $\eta \colon \mathbb{Q}_p \to E_{\infty}^{\ast}$ be an additive character such that $\eta(\mathbb{Z}_p)$ is trivial. 
We introduce generalized $(\varphi, \Gamma)$-modules $D_{\alpha_i}^+ (M)$ for Fr\'echet $(\psi,\Gamma)$-modules $M$ as pro-representing objects of the analog of the functors defined in Definition \ref{def_functors_Falpha} (1) over $\mathcal{R}_E^+$. 
Let $F^+ (\varphi, \Gamma)$ be the category of additive functors from the abelian category $\Phi\Gamma_E^+$ to the abelian category of $E$-vector spaces. 
We define the following functor 
\[
F^+ \colon \Psi\Gamma_E^{+, \op} \to F^+ (\varphi, \Gamma), \qquad M \mapsto (T \mapsto \Hom_{\psi, \Gamma} (M, T))
\]
and set $F_{\alpha_i}^+ \coloneqq F^+ \circ M_{\alpha_i} \colon \Rep_E^{\la, c} (B(\mathbb{Q}_p)) \to F^+ (\varphi, \Gamma)$. 
Similar to Lemma \ref{lem_representability_left_exact}, we obtain the following lemma. 

\begin{lemma}
\label{lem_Falphai+_left_exact}
The functor $F_{\alpha_i}^+$ is left exact. 
\end{lemma}

The functor $F^+$ is also pro-representable by Theorem \ref{thm_Fpsigamma_prorep}. 
For a Fr\'echet $(\psi, \Gamma)$-module $M$, we define $D^+ (M)$ to be a pro-representing object of the functor $F^+ (M)$ in $\pro$-$\Phi\Gamma_E^+$. 
For a positive integer $1 \leq i \leq n-1$ and an object $\pi \in \Rep_E^{\la, c} (B(\mathbb{Q}_p))$, we also define $D_{\alpha_i}^+ (\pi) \coloneqq D^+ (M_{\alpha_i} (\pi))$. 

%D^+ (\pi(D))のquotientについて。
We would like to use $D_{\alpha_i}^+ (\pi(D))$ for formulating the main theorem. 
However, we did not show finiteness of $D_{\alpha_i}^+ (\pi(D))$ (Though we may show that (the dual of) the Emerton--Jacquet module $J_B (\pi(D))$ is finite dimensional, we cannot use topological Nakayama's lemma because the integral Robba ring $\mathcal{R}_E^+$ is not complete with respect to the maximal ideal $(X) \subset \mathcal{R}_E^+$). 
To allow formulations using objects that we know to be compact in place of $D_{\alpha_i}^+ (\pi(D))$, we also provide such finitely presented alternatives. 
Let $\widetilde{\pi}(D)$ be the universal extension as in the proof of Theorem \ref{thm_Dalphai_piD}. 
%Dalphapi+(tildepiD)のmod Xでよい？
%Then there exists an injective morphism of locally analytic representations $I_{B^- (\mathbb{Q}_p)}^{\GL_n (\mathbb{Q}_p)} \widetilde{\delta}_{\phi} \hookrightarrow \widetilde{\pi}(D)$, where the source is as in Theorem \ref{thm_Emeindcharext_representable}, for each refinement $\phi = (\varphi_{j_1}, \ldots, \varphi_{j_n})$ by \cite[Lemma 3.4.3]{BD25}. 
%Then each inclusion induces surjective morphisms of objects 
Consider the surjective morphism 
\begin{equation}
\label{eq_Dalphai_tildepi_to_Emeind}
%D_{\alpha_i}^+ (\widetilde{\pi} (D)) \twoheadrightarrow D_{\alpha_i}^+ (I_{B^- (\mathbb{Q}_p)}^{\GL_n (\mathbb{Q}_p)} \widetilde{\delta}_{\phi}) \twoheadrightarrow (D_{\alpha_i}^+ (I_{B^- (\mathbb{Q}_p)}^{\GL_n (\mathbb{Q}_p)} \widetilde{\delta}_{\phi}) / X)^{\sep}
D_{\alpha_i}^+ (\widetilde{\pi} (D)) \twoheadrightarrow (D_{\alpha_i}^+ (\widetilde{\pi} (D)) / X)^{\sep}
\end{equation}
in $\pro$-$\Phi\Gamma_E^+$. 
%by Lemma \ref{lem_representability_left_exact}. 
The target $(D_{\alpha_i}^+ (\widetilde{\pi} (D)) / X)^{\sep}$ of the map (\ref{eq_Dalphai_tildepi_to_Emeind}) is a compact object by Proposition \ref{prop_Malpha_modX}, Lemma \ref{lem_phienv_modX_isom}, and finiteness of the Emerton--Jacquet module $J_B (D_{\alpha_i}^+ (\widetilde{\pi} (D)))$. 
By Lemma \ref{lem_psigammaebd_cofiltered}, there exists an embeddable quotient $D_{\alpha_i}^+ (\widetilde{\pi} (D)) \twoheadrightarrow \overline{D}_{\alpha_i}^+ (\widetilde{\pi}(D))$ which the map (\ref{eq_Dalphai_tildepi_to_Emeind}) passes through. 
% a surjection $\overline{D}_{\alpha_i}^+ (\widetilde{\pi}(D)) \twoheadrightarrow D_{\alpha_i}^+ (I_{B^- (\mathbb{Q}_p)}^{\GL_n (\mathbb{Q}_p)} \widetilde{\delta}_{\phi})$ for each refinement $\phi$. 
%and we assume this in what follows for simplicity (even assuming only embeddability is valid, since the modulo $(X)$ reduction of embeddings from the embeddable object into its $\varphi$-envelop become isomorphic (cf.\ the proof of Theorem \ref{thm_partial_adjunction})). 
We note that $\overline{D}_{\alpha_i}^+ (\widetilde{\pi}(D))$ may be taken to be finitely presentation over $\mathcal{R}_E^+$, that is, a genuine generalized $(\varphi, \Gamma)$-module. 
Then for a closed subrepresentation $\pi \subset \widetilde{\pi} (D)$, we set to be the following pushout in $\pro$-$\Phi\Gamma_E^+$. 
\[
\overline{D}_{\alpha_i}^+ (\pi) \coloneqq \varinjlim \left( \overline{D}_{\alpha_i}^+ (\widetilde{\pi}(D)) \twoheadleftarrow D_{\alpha_i}^+ (\widetilde{\pi} (D)) \twoheadrightarrow D_{\alpha_i}^+ (\pi) \right). 
\]
If $\overline{D}_{\alpha_i}^+ (\widetilde{\pi}(D))$ is finitely presentation over $\mathcal{R}_E^+$, so the object $\overline{D}_{\alpha_i}^+ (\pi)$ is.

Next, we introduce $S$-diagrams, which disjointly reflect information of a (pro-)generalized $(\varphi, \Gamma)$ module at each simple root $\alpha_i$. 

\begin{definition}
An \emph{$S$-diagram} is a diagram of Fr\'echet $(\psi, \Gamma)$-modules over $\mathcal{R}_E^+$ with $(\varphi, \Gamma)$-equivariant diagram-commuting $Z(\mathbb{Q}_p)$-actions
\[
\xymatrix{
D_{1} \ar@{.}[r] \ar[rd] & D_{i} \ar@{.}[r] \ar[d] & D_{{n-1}} \ar[ld] \\ 
{} & D_0, 
}
\]
We write $S [D_{\ast}]$ for the $S$-diagram as above. 
%where $\alpha_i, \ (1 \leq i \leq n-1)$ are Fr\'echet $(\varphi, \Gamma)$-modules. 
Morphisms of $S$-diagrams $S[D_{\ast}] \to S[D'_{\ast}]$ are naturally defined (as morphisms $D_i \to D'_i$ for $0 \leq i \leq n-1$ which commute with the $S$-diagram structures of $S[D_{\ast}]$ and $S[D'_{\ast}]$). 
We define surjectivity of a morphism of $S$-diagrams $S[D_{\ast}] \to S[D'_{\ast}]$ to be surjectivity of each map $D_i \to D'_i$ for $0 \leq i \leq n-1$. 
\end{definition}

For an object $\pi$ in $\Rep_E^{\la, c} (B(\mathbb{Q}_p))$, we set the following pushouts over %$(\pi^{\vee})_{N_0}^{\sep}$ to be: 
$M_{\alpha_i} (\pi)$ to be: 
\[
D_0^+ (\pi) \coloneqq \bigoplus_{M_{\alpha_i} (\pi), \ i} (D_{\alpha_i}^+ (\pi)/X)^{\sep}, \qquad \overline{D}_0^+ (\pi) \coloneqq \bigoplus_{M_{\alpha_i} (\pi), \ i} (\overline{D}_{\alpha_i}^+ (\pi)/X)^{\sep}. 
\]
%mod X sepを取る方が主定理の議論と整合した上で簡潔そうか。
We note that there are surjections of Fr\'echet $(\psi, \Gamma)$-modules $M_{\alpha_i} (\pi) \twoheadrightarrow D_0^+ (\pi) \twoheadrightarrow \overline{D}_0^+ (\pi)$ by Lemma \ref{lem_phienv_modX_isom}. 

%$M_{\alpha_i}$よりは$D_{\alpha_i}^+$にした方が少し強い主張になりそうなので、後者のようにする。
\begin{definition}
An $S$-diagram $S[\pi]$ associated with an object $\pi$ in $\Rep_E^{\la, c} (B(\mathbb{Q}_p))$ is defined to be 
\[
\xymatrix{
D_{\alpha_1}^+ (\pi) \ar@{.}[r] \ar[rd] & D_{\alpha_i}^+ (\pi) \ar@{.}[r] \ar[d] & D_{\alpha_{n-1}}^+ (\pi) \ar[ld] \\ 
{} & D_0^+ (\pi). 
}, 
\]
where $Z(\mathbb{Q}_p)$-actions are induced by the inverse of the central action on $\pi$. 
\end{definition}

%smooth inductionのJacquet moduleに対応する$D^+$を取る必要があるという説明。
%Remark \ref{rem_smind_Falpha+}のもの(表記は$D_{\alpha}^+$でよさそうか)を定義して整合させる。

%sec. layerまで($\pi_R (D)$)をまとめて見るとよかった？

We also define a reduced version $\overline{S}[\pi]$ of $S[\pi]$ by using $\overline{D}_{\alpha_i}^+ (-)$ for $\pi \subset \widetilde{\pi}(D)$. 
Note that $S[\pi]$ is a special case of $\overline{S}[\pi]$. 

%Emerton--Jacquetのquotientが正しい。
\begin{definition}
For a closed subrepresentation $\pi \subset \widetilde{\pi} (D)$, let $\overline{S} [\pi]$ be the following $S$-diagram 
\[
\xymatrix{
\overline{D}_{\alpha_1}^+ (\pi) \ar@{.}[r] \ar[rd] & \overline{D}_{\alpha_i}^+ (\pi) \ar@{.}[r] \ar[d] & \overline{D}_{\alpha_{n-1}}^+(\pi) \ar[ld] \\ 
{} & \overline{D}_0^+ (\pi). 
}
\]
\end{definition}

%BD25の2.2.2の下の"globalization"は少なくともnot very criticalの場合にEmerton inductionとの対応があるので、一旦この場合に絞る。
%Suppose that $\rho$ is not very critical. 
%not very criticalでもよい。
%以下は$\pi_R (D)$を導入しているので不要。
%We also let 
%\[
%\Pi(\rho)_1^{\la} \coloneqq \left( \pi^{\lalg} (D) - \bigoplus_I C(I, \lambda) \right) \subset \Pi(\rho)^{\fs}. 
%\]

Finally, we formulate a main theorem. 
As stated at the beginning of this subsection, our goal is to reconstruct the injective morphism in Theorem \ref{thm_BD25_main} from the morphisms of the attached generalized $(\varphi, \Gamma)$-modules, under the assumption of the existence of an injective morphism in (\ref{eq_BH19_embedding}).
However, $\pi(D) / \pi_R (D)$ is generally a direct sum of many $\pi^{\lalg}(D)$’s, and even if we formulate main theorem simply using an extension of $\pi^{\lalg}(D)$ by $\pi_R (D)$, we can still recover the statement for the general $\pi(D)$. 
Therefore, we will adopt this plan. 
Let $s \in \Ext_{\GL_n (\mathbb{Q}_p)}^1 (\pi^{\lalg} (D), \pi_R (D))$ be an element and 
\[
\pi_{R,s} (D) \coloneqq \left( \pi^{\lalg} (D) - \bigoplus_I C(I, \lambda) - \pi^{\lalg}(D) \right)
\]
%\Pi(\rho)_1 - \pi^{\lalg} (D) =
be the corresponding locally analytic extension to $s$. 
For a continuous character $\delta \colon \mathbb{Q}_p^{\ast} \to E^{\ast}$, we define a rank one generalized $(\varphi, \Gamma)$-module $\mathcal{R}_E^+ (\delta) \coloneqq \mathcal{R}_E^+ \otimes_E \delta$ over $\mathcal{R}_E^+$, where $(\varphi, \Gamma)$ acts on the underlying one dimensional vector space of $\delta$ as $(p, \mathbb{Z}_p^{\ast})$. 
Let $\lambda \colon T(\mathbb{Q}_p) \to E^{\ast}$ be the locally algebraic character defined in (\ref{eq_lambda_lalg_character}). 
%classical Jacquetの議論より、$I$ではなく$\phi$に対して定義する方が自然か。
For $i \in \{ 1, \ldots, n-1 \}$ and a refinement $\phi = \{ \varphi_{j_1}, \ldots, \varphi_{j_n} \}$ of the set of Frobenius eigenvalues $\{ \varphi_1, \ldots, \varphi_n \}$ of $D_{\crys} (D)$, 
%For $i \in \{ 1, \ldots, n-1 \}$ and a subset $I = \{ \varphi_{j_1}, \ldots, \varphi_{j_i} \} \subset \{ \varphi_1, \ldots, \varphi_n \}$ of Frobenius eigenvalues of $D_{\crys} (D)$,  
we set 
\begin{itemize}
\item $\displaystyle \widetilde{D}_i^+(\phi, \lambda) \coloneqq \mathcal{R}_E^+ \left((-\lambda \circ \lambda_{\alpha_i^{\vee}}) \cdot  |-|^{(n-1)+\cdots+(n+1-i)+(n-i)} \unr \left( \prod_{k=1}^i \varphi_{j_k} \right)^{-1} \right)$, 
\item $\displaystyle D_i^+(\phi, \lambda) \coloneqq \mathcal{R}_E^+ \left(((-s_{\alpha_i} \cdot \lambda) \circ \lambda_{\alpha_i^{\vee}}) \cdot |-|^{(n-1)+\cdots+(n+1-i)+(n-i)} \unr \left( \prod_{k=1}^i \varphi_{j_k} \right)^{-1} \right)$,  
\item $\overline{D}_i^+(\phi, \lambda) \coloneqq \widetilde{D}_i^+(\phi, \lambda) / t^{1 + \langle \lambda, \alpha_i^{\vee} \rangle}$, 
\vspace{3mm}
\item $\displaystyle \overline{D}_i^+(\lambda) \coloneqq \bigoplus_{\phi'} \overline{D}_i^+(\phi', \lambda)$,  
\end{itemize}
where $\phi'$ runs over all $n!$ refinements of $\{ \varphi_0, \ldots, \varphi_{n-1} \}$ in the last direct sum. 
Then we have $ \widetilde{D}^+(I, \lambda) / D^+(\alpha_i, \lambda) \cong \overline{D}^+(\alpha_i, \lambda)$. 
%By the similar argument of Theorem \ref{thm_Dalphai_piD}, we obtain the following lemma. 
%For a refinement $\phi$, 
We also define the following continuous characters $T(\mathbb{Q}_p) \to E^{\ast}$: 
\begin{itemize}
\item $\unr_{\phi} \coloneqq (\unr(\varphi_{j_1})|-|^{1-n} \boxtimes \unr(\varphi_{j_2})|-|^{2-n} \boxtimes \cdots \boxtimes \unr(\varphi_{j_n}))$, 
\item $\delta_{\phi} \coloneqq \lambda \cdot \unr_{\phi}$. 
\end{itemize}

\begin{lemma}
\label{lem_Dalphai+_pilalg_surj}
For each integer $1 \leq i \leq n-1$, there is a surjective morphism in $\pro$-$\Phi\Gamma_E^+$ 
\[
D_{\alpha_i}^+ (\pi^{\lalg} (D)) \twoheadrightarrow \overline{D}_i^+(\lambda) = \bigoplus_{\phi'} \overline{D}_i^+ (\phi', \lambda).  
\]
%where $\phi$ runs over all refinements of $\{ \varphi_0, \ldots, \varphi_{n-1} \}$. 
\end{lemma}

\begin{proof}
For refinements $\phi$ and $\phi'$, we have the intertwining isomorphisms of smooth representations $(\Ind_{B^- (\mathbb{Q}_p)}^{\GL_n (\mathbb{Q}_p)} \unr_{\phi})^{\sm} \cong (\Ind_{B^- (\mathbb{Q}_p)}^{\GL_n (\mathbb{Q}_p)} \unr_{\phi'})^{\sm}$. Similar to the proof of Theorem \ref{thm_Emeindcharext_representable}, for each refinement $\phi'$, we have the following commutative diagrams of Fr\'echet $(\psi, \Gamma)$-modules 
\begin{equation}
\label{eq_smind_Malphai_EJ_diagram}
%M_{\alpha_i} ((\Ind_{B^- (\mathbb{Q}_p)}^{\GL_n (\mathbb{Q}_p)} \unr_{\phi'})^{\sm}) \twoheadrightarrow C^{\sm} (\mathbb{Z}_p, \unr_{\phi'})^{\vee} \cong \mathcal{R}_E^+ (\unr_{\phi'}^{-1} \circ \lambda_{\alpha_i^{\vee}}) / t \twoheadrightarrow \mathcal{R}_E^+ (\unr_{\phi'}^{-1} \circ \lambda_{\alpha_i^{\vee}}) / (X) \twoheadleftarrow J_B ((\Ind_{B^- (\mathbb{Q}_p)}^{\GL_n (\mathbb{Q}_p)} \unr_{\phi'})^{\sm})^{\vee}, 
\xymatrix@C=1.5em@R=0.4em{
& C^{\sm} (\mathbb{Z}_p, \unr_{\phi'})^{\vee} \ar[r]^{\sim} & \mathcal{R}_E^+ (\unr_{\phi'}^{-1} \circ \lambda_{\alpha_i^{\vee}}) / t \ar@{->>}[dd] \\ 
M_{\alpha_i} ((\Ind_{B^- (\mathbb{Q}_p)}^{\GL_n (\mathbb{Q}_p)} \unr_{\phi'})^{\sm}) \ar@{->>}[ru] \ar@{->>}[rd] \\  
& J_B ((\Ind_{B^- (\mathbb{Q}_p)}^{\GL_n (\mathbb{Q}_p)} \unr_{\phi'})^{\sm})^{\vee} \ar@{->>}[r] & \mathcal{R}_E^+ (\unr_{\phi'}^{-1} \circ \lambda_{\alpha_i^{\vee}}) / (X), 
}
\end{equation}
which provide a basis of the (Emerton--)Jacquet module $J_B ((\Ind_{B^- (\mathbb{Q}_p)}^{\GL_n (\mathbb{Q}_p)} \unr_{\phi})^{\sm})$, that is of rank $n!$, by Proposition \ref{prop_Malpha_modX}, $\varphi$-genericity, and the theory of classical Jacquet modules. 
%We note that the bottom-left arrow in (\ref{eq_smind_Malphai_EJ_diagram}) (and also (\ref{eq_laind_Malphai_EJ_diagram})) is surjective by \cite[Proposition 3.2.12]{Eme06a} and \cite[Proposition 5.1.5]{Eme06c}. 
%Hence we have a surjection 
%\[
%D_{\alpha_i}^+ ((\Ind_{B^- (\mathbb{Q}_p)}^{\GL_n (\mathbb{Q}_p)} \unr_{\phi'})^{\sm}) \twoheadrightarrow \bigoplus_{\phi} \overline{D}_i^+ (\phi, \lambda),  
%\]
By \cite[Proposition 4.3.6]{Eme06a} and the proof of \cite[Lemme 3.3.5]{BD19}, we also have the following commutative diagram of Fr\'echet $(\psi, \Gamma)$-modules 
\begin{equation}
\label{eq_laind_Malphai_EJ_diagram}
\xymatrix@C=1.2em@R=0.2em{
& C^{\sm} (\mathbb{Z}_p, \unr_{\phi'})^{\vee} \otimes_{\mathbb{Q}_p} L(\lambda)_{\alpha_i}^{\vee} \ar[r]^-{\sim} & \mathcal{R}_E^+ (\delta_{\phi'}^{-1} \circ \lambda_{\alpha_i^{\vee}}) / t^{1 + \langle \lambda, \alpha_i^{\vee} \rangle} \ar@{->>}[dd] \\ 
M_{\alpha_i} ((\Ind_{B^- (\mathbb{Q}_p)}^{\GL_n (\mathbb{Q}_p)} \delta_{\phi'})^{\la}) \ar@{->>}[ru] \ar@{->>}[rd] \\  
& J_B ((\Ind_{B^- (\mathbb{Q}_p)}^{\GL_n (\mathbb{Q}_p)} \delta_{\phi'})^{\la})^{\vee} \ar@{->>}[r] & \mathcal{R}_E^+ (\delta_{\phi'}^{-1} \circ \lambda_{\alpha_i^{\vee}}) / (X), 
}
\end{equation}
which is compatible with the diagram (\ref{eq_smind_Malphai_EJ_diagram}) tensoring with the dual of the algebraic representation $L(\lambda)_{\alpha_i}$ of the Levi subgroup $M^i$ over $\mathbb{Q}_p$ attached to $\lambda$. 
%which is associated with $\lambda$. 
Then the lemma follows since $\overline{D}_i^+ (\phi', \lambda) \cong \mathcal{R}_E^+ (\delta_{\phi'}^{-1} \circ \lambda_{\alpha_i^{\vee}}) / (t^{1 + \langle \lambda, \alpha_i^{\vee} \rangle})$ for each refinement $\phi'$. 
\end{proof}

Then we have the following lemma: 

\begin{lemma}
\label{lem_Dalphai+_piRsD}
For each integer $1 \leq i \leq n-1$, there exist a surjective morphism in $\mathrm{pro}$-$\Phi\Gamma_E^+$ 
\[
%D_{\alpha_i}^+ (\pi_{R, s} (D)) \twoheadrightarrow \left( \overline{D}^+ (\alpha_i, \lambda) \ - \ D^+(\alpha_i, \lambda) \ - \ \overline{D}^+(\alpha_i, \lambda) \right). 
\overline{D}_{\alpha_i}^+ (\pi_{R, s} (D)) \twoheadrightarrow \left( \overline{D}_i^+(\lambda) \ - \ D_{\alpha_i}^+ (\pi_R (D)) \right). 
\]
\end{lemma}

\begin{proof}
%For any extension $\widetilde{\delta}_{\phi'} \in \Ext$ by \cite[Proposition 4.3.6]{Eme06a} and the exactness of classical Jacquet functors. 
This follows from Lemma \ref{lem_Dalphai+_pilalg_surj} and a similar argument to the proof of Theorem \ref{thm_Dalphai_piD}. 
\end{proof}

%ここでも$\mathcal{R}_E^+$上ではsplitしないケースが増えることに言及すべき？

%phi-envelopはmod Xで同型なのでembeddable全体を考えてよい。

\begin{definition}[{\cite[Definition 0.12]{Eme06c}}]
%an object $\Pi$ in $\Rep_E^{\la, c} (G(\mathbb{Q}_p))$ 
An admissible locally analytic representation $\Pi$ of $\GL_n (\mathbb{Q}_p))$ over $E$ is said to be \emph{very strongly admissible} if there is a continuous $G(\mathbb{Q}_p)$-equivariant $E$-linear injection $\Pi \hookrightarrow \widetilde{\Pi}$ to an admissible continuous Banach representation $\widetilde{\Pi}$ of $G(\mathbb{Q}_p)$ over $E$. 
\end{definition}

%Let $\mathfrak{g}$, $\overline{\mathfrak{b}}$ $\mathfrak{t}$ be the Lie algebras of $G(\mathbb{Q}_p)$, $\overline{B}(\mathbb{Q}_p)$, $T(\mathbb{Q}_p)$, respectively. 

%結局adjunction関連のlemmaは一部の場合に一般のadmissible la caseで成立する議論はかなり冗長になるため省略することにする。
Recall that $\rho$ is a crystalline representation which satisfies some properties supposed as in Section \ref{subsec_global_settings} and that $D_{\rig} (\rho) = D$. 

\begin{example}
One of nontrivial examples of very strongly admissible locally analytic representations of $\GL_n (\mathbb{Q}_p)$ is $\widetilde{\pi}(D)$, when $\rho$ is not very critical (This follows from \cite[Proposition 3.5.4]{BD25}). 
\end{example}

%Frechet (psigamma) module over R_E^rは必要だったか？
We formulate and show the main theorem. 

\begin{theorem}
\label{thm_partial_adjunction}
%折角global settingを導入したため、$\pi = \Pi(\rho)^{\la}$の場合の主張も詳しく書いておく。
Suppose that $\rho$ is noncritical. 
%$\Pi$はvery strongly admissibleである必要がありそう。
%Let $\Pi$ be an object in $\Rep_E^{\la, c} (\GL_n (\mathbb{Q}_p))$ 
Let $\Pi$ be a very strongly admissible locally analytic representation of $\GL_n (\mathbb{Q}_p)$ over $E$ and let 
\[
s \in \Ext_{\GL_n (\mathbb{Q}_p)}^1 (\pi^{\lalg} (D), \pi_R (D))
\]
be an element. 
Assume that there is an injective morphism of locally analytic representations $\iota \colon \pi_R (D) \hookrightarrow \Pi$. 
There exists a surjective morphism of $S$-diagrams $S[\Pi] \to \overline{S}[\pi_{R, s}(D)]$ which is compatible with the induced map $S[\Pi] \to \overline{S}[\pi_R (D)]$ from $\iota$ if and only if there exists an injective map of locally analytic representations $\pi_{R, s}(D) \hookrightarrow \Pi$ which is an extension of $\iota$. 
%embeddabilityの仮定のみでも、mod Xによってembeddable objectからそのphi envelopへの埋め込みが同型になるため有効であるという2136あたりの記述の参照先になっているが、この議論がされているかcheck. 
\end{theorem}

\begin{proof}
Since the if part follows from Lemma \ref{lem_Dalphai+_piRsD}, it suffices to show the only if part. 
Suppose that there exists a surjective morphism of $S$-diagrams $S[\Pi] \to \overline{S}[\pi_{R, s}(D)]$ which is compatible with the induced map $S[\Pi] \to \overline{S}[\pi_R (D)]$ from $\iota$. 

%We will regard $\iota$ as the natural inclusion $\pi_R (D) \subset \Pi$. 
Let $i \in \{ 1, \ldots, n-1 \}$ and $\Pi_s \coloneqq \displaystyle \Pi \oplus_{\iota, \pi_R (D)} \pi_{R, s} (D)$ be the fibered sum. 
There are natural injective maps $\Pi \hookrightarrow \Pi_s$ and $\pi_{R, s} (D) \hookrightarrow \Pi_s$. 
Then there exists a morphism in $\pro$-$\Phi\Gamma_E^+$ by Corollary \ref{cor_phienv_preserve_surjCart}, Lemma \ref{lem_psigammaebd_cofiltered}, and Lemma \ref{lem_Dalphai+_piRsD} 
\begin{equation}
\label{eq_surj_Dalphai_fibersum}
D_{\alpha_i}^+ (\Pi_s) \ \longrightarrow \ %\left[ \vcenter{\hbox{\xymatrix@C=0.1em@R=0.9em{
%& D_{\alpha_i}^+ (\pi_R (D)) \ar@{-}[ld] \ar@{-}[rd] & \\ 
%Q & & \overline{D}^+ (\alpha_i, \lambda)   
%}}} \right].  
\left[ \vcenter{\hbox{\xymatrix@C=1.5em@R=0em{Q \ar@{-}[rd] & \\ & D_{\alpha_i}^+ (\pi_R (D)) \ar@{-}[ld] \\ \overline{D}_i^+ (\lambda) &}}}\right],  
\end{equation}
%\[
%D_{\alpha_i}^+ (\mathcal{S}) \twoheadrightarrow D_{\alpha_i}^+ \left[ \begin{tikzcd} Q \ar[-] \ar[rd] \& \& \overline{D}(\alpha_i, \lambda) \ar[ld] \\ \& D_{\alpha_i}^+ (\pi_R (D))  \end{tikzcd} \right]
%\]
where $Q$ is a generalized $(\varphi, \Gamma)$-module over $\mathcal{R}_E^+$ such that $(Q \ - \ D_{\alpha_i}^+ (\pi_R (D))) = D_{\alpha_i}^+ (\Pi)$. 
%(In fact, (\ref{eq_surj_Dalphai_fibersum}) is an isomorphism modulo $(X)$ by Lemma \ref{lem_Falphai+_left_exact}). 
%Q, R^+上
%, and Theorem \ref{thm_Dalphai_piD}. 
The map (\ref{eq_surj_Dalphai_fibersum}) induces a surjective morphism $D_{\alpha_i}^+ (\Pi_s) \to (\overline{D}_i^+ (\lambda) \ - \ D_{\alpha_i}^+ (\pi_R (D)))$ in $\pro$-$\Phi\Gamma_E^+$
(In addition, the modulo $(X)$ reduction of the map $(\ref{eq_surj_Dalphai_fibersum})$ is an isomorphism by Lemma \ref{lem_phienv_modX_isom}). 

The surjective morphism of $S$-diagrams $S[\Pi] \to \overline{S}[\pi_{R, s} (D)]$ induces a commutative diagram of surjective morphisms in $\pro$-$\Phi\Gamma_E^+$ 
\begin{equation}
\label{eq_surj_comm_progenphigamma}
\begin{aligned}
%D_{\alpha_i} (\Pi) = (Q \ - \ D_{\alpha_i} (\pi_R (D))) \twoheadrightarrow (\overline{D}^+ (\alpha_i, \lambda) - D_{\alpha_i} (\pi_R (D)))
\xymatrix{
D_{\alpha_i}^+ (\Pi) \ar@{=}[d] \ar@{->>}[r] & \overline{D}_{\alpha_i}^+ (\pi_{R, s} (D)) \ar@{->>}[d] \\ 
(Q \ - \ D_{\alpha_i}^+ (\pi_R (D))) \ar@{->>}[r] & (\overline{D}^+ (\alpha_i, \lambda) - D_{\alpha_i}^+ (\pi_R (D))). 
}
\end{aligned}
\end{equation}
Hence, we have a surjective morphism by (\ref{eq_surj_Dalphai_fibersum}) and (\ref{eq_surj_comm_progenphigamma})
\begin{equation}
\label{eq_from_Dalphai+_Pis}
D_{\alpha_i}^+ (\Pi_s) \twoheadrightarrow (\overline{D}_i^+ (\lambda) \oplus_E \overline{D}_i^+ (\lambda) \ - \ D_{\alpha_i}^+ (\pi_R (D))), 
\end{equation}
where the target is the locally analytic extension corresponding to 
\[
s^+ \oplus s^+ \in \Ext_{\GL_n (\mathbb{Q}_p)}^1 (D_{\alpha_i}^+ (\pi_R (D)), \ \overline{D}_i^+ (\lambda) \oplus_E \overline{D}_i^+ (\lambda)) 
\]
and $s^+ \in \Ext_{\GL_n (\mathbb{Q}_p)}^1 (D_{\alpha_i}^+ (\pi_R (D)), \overline{D}^+ (\alpha_i, \lambda))$ is the corresponding element to $s$ by Lemma \ref{lem_Dalphai+_piRsD}. 
Therefore, as for the target of the map (\ref{eq_from_Dalphai+_Pis}), we have the following split exact sequence in $\pro$-$\Phi\Gamma_E^+$
\begin{align}
\label{eq_doubles+_split_seq}
\begin{aligned}
0 \to \overline{D}_i^+ (\lambda) &\to (\overline{D}_i^+ (\lambda) \oplus_E \overline{D}_i^+ (\lambda) \ - \ D_{\alpha_i}^+ (\pi_R (D))) \\ 
&\to (\overline{D}_i^+ (\lambda) \ - \ D_{\alpha_i}^+ (\pi_R (D))) \to 0. 
%\to D_{\alpha_i}^+ (\pi_R (D)) \to 0, 
\end{aligned}
\end{align}
%which is compatible with the split exact sequence 
%\[
%0 \to \overline{D}_i^+ (\lambda) \xrightarrow{(\mathrm{id}, -\mathrm{id})} \overline{D}_i^+ (\lambda) \oplus_E \overline{D}_i^+ (\lambda) \xrightarrow{\mathrm{id} + \mathrm{id}} \overline{D}_i^+ (\lambda) \to 0. 
%\]
Then there exists a unique left inverse of he second map in (\ref{eq_doubles+_split_seq})
\[
l_i \ \colon \ (\overline{D}_i^+ (\lambda) \oplus_E \overline{D}_i^+ (\lambda) \ - \ D_{\alpha_i}^+ (\pi_R (D))) \ \twoheadrightarrow \ \overline{D}_i^+ (\lambda), 
\]
which is compatible with 
\[
%\overline{l}_i 
l'_i \coloneqq (\mathrm{id}, -\mathrm{id}) \colon \overline{D}_i^+ (\lambda) \oplus_E \overline{D}_i^+ (\lambda) \to \overline{D}_i^+ (\lambda)
\]
and the image of the induced map 
\[
\left( \overline{D}_i^+ (\lambda) \oplus_E \overline{D}_i^+ (\lambda) \right) / \ker(l'_i) \to \overline{D}_i^+ (\lambda)
\]
from $l_i$ is zero. 
For each refinement $\phi'$, We set 
\[
E_i (\phi', \lambda) \coloneqq \widetilde{D}^+_i (\phi', \lambda) / (X) = \overline{D}_i^+ (\phi', \lambda) / (X), \qquad E_i (\lambda) \coloneqq \overline{D}_i^+ (\lambda) / (X). 
\]
The quotients $E_i (\phi, \lambda)$, $E_i (\lambda)$ are vector spaces with $E$-linear $(\varphi, \Gamma)$-structures of dimension $1$, $n!$, respectively. 
By composing $l_i$ with the modulo $(X)$ quotient, we have the following surjective morphism in $\pro$-$\Phi\Gamma_E^+$ 
\[
\overline{l}_i \ \colon \ (\overline{D}_i^+ (\lambda) \oplus_E \overline{D}_i^+ (\lambda) \ - \ D_{\alpha_i}^+ (\pi_R (D))) \ \twoheadrightarrow \ E_i (\lambda) = \bigoplus_{\phi'} E_i (\phi', \lambda). 
\]
%and the commutative diagrams of Fr\'echet $\mathcal{R}_E^+$-modules for $i, j \in \{ 1, \ldots, n-1 \}$
%\[
%\xymatrix{
%& (\overline{D}_i^+ (\lambda) \oplus_E \overline{D}_i^+ (\lambda) \ - \ D_{\alpha_i}^+ (\pi_R (D))) \ar@{->>}[rd]^{\overline{l}_i} \\ 
%}
%\]

We fix a refinement $\phi$ of $\{ \varphi_0, \ldots, \varphi_{n-1} \}$. By the construction, Proposition \ref{prop_Malpha_modX}, Lemma \ref{lem_phienv_modX_isom}, and the property of the finite slope part functor $(-)^{\fs}$ (cf.\ \cite[Lemma 3.2.18]{Eme06a}), for the fixed refinement $\phi$ and all $i \in \{ 1, \ldots, n-1 \}$, the duals $E_i (\phi, \lambda)^{\vee}$ of the direct summands of the images of $\overline{l}_i$ are the same subspaces of the Emerton--Jacquet module $J_B (\Pi_s)$ of $\Pi_s$. 
Let $E_{\phi}^{\vee} \subset J_B (\Pi_s)$ denote such a one dimensional abstract $E$-vector subspace. 
For each $i$, the (generalized) $(\varphi, \Gamma)$-structure on $E_i (\phi, \lambda)$ yields that the subspace $E_{\phi}^{\vee} \subset J_B (\Pi_s)$ to be an eigenspace with respect to the action of the image of the composite
%dualを取り直しているので$\delta_{\phi}$の-1乗ではなくもとに戻る。
$\delta_{\phi} \circ \lambda_{\alpha_i^{\vee}} \colon \mathbb{G}_m (\mathbb{Q}_p) \to \mathbb{G}_m (\mathbb{Q}_p)$, where 
\[
\lambda_{\alpha_i^{\vee}} \colon \mathbb{G}_m (\mathbb{Q}_p) \to T(\mathbb{Q}_p), \qquad x \mapsto (x, \ldots, x, 1, \ldots, 1), 
\]
in which there are $i$ entries of $x$ in the image. 
Also considering the induced $Z(\mathbb{Q}_p)$-action on the target if the surjection $l_i$, it follows that the subspace $E_{\phi}^{\vee} \subset J_B (\Pi_s)$ is a $\delta_{\phi}$-eigenspace. 

From here on, we will proceed with a similar argument to the last half part of the proof of \cite[Proposition 4.8]{BH19}. 
By the argument in \'Etape 1 in \cite[\S 6.4]{Bre19}, we have the following associated $(\mathfrak{g}, B(\mathbb{Q}_p))$-equivariant $E$-linear map with the subspace $E_{\phi}^{\vee} \subset J_B (\Pi_s)$ 
%by Lemma \ref{lem_Breuil_adjunction_variant}
%\cite[Proposition 6.3.4]{Bre19}に対応する主張はcrystalline caseのclassicalityでよさそうか。
\begin{equation}
\label{eq_gB_eqv_map}
U(\mathfrak{g}) \otimes_{U(\mathfrak{b})} \mu_{\lambda} \otimes_E C_c^{\sm} (N(\mathbb{Q}_p), \unr_{\phi}) \to \Pi_s, 
\end{equation}
where $\mu_{\lambda} \colon U(\mathfrak{b}) \to E$ is the weight corresponding to $(\lambda_0, \ldots, \lambda_{n-1}) \in \mathbb{Z}^n$ (See (\ref{eq_lambda_lalg_character})), and the map (\ref{eq_gB_eqv_map}) factors as 
\begin{equation}
\label{eq_gB_eqv_map_factor}
U(\mathfrak{g}) \otimes_{U(\mathfrak{b})} \mu_{\lambda} \otimes_E C_c^{\sm} (N(\mathbb{Q}_p), \unr_{\phi}) \twoheadrightarrow L(\mu_{\lambda}) \otimes_E C_c^{\sm} (N(\mathbb{Q}_p), \unr_{\phi}) \to \Pi_s, 
\end{equation}
where the first map is induced from the unique simple quotient $U(\mathfrak{g}) \otimes_{U(\mathfrak{b})} \mu_{\lambda} \twoheadrightarrow L(\mu_{\lambda})$ in the BGG category $\mathcal{O}_{\alg}^{\mathfrak{b}}$ over $E$ (e.g., \cite{OS15}). 
Note that here we cannot apply Breuil's adjunction theorem \cite[Th\'eor\`eme 4.3]{Bre15} because $\Pi_s$ is not guaranteed to be a very strongly admissible locally analytic representation. 

We set $C^{\lp} \coloneqq L(\mu_{\lambda}) \otimes_E C_c^{\sm} (N(\mathbb{Q}_p), \unr_{\phi})$ (cf.\ \cite[\S 2.7]{Eme06c}. 
We have a natural inclusion $C^{\lp} \subset \pi^{\lalg} (D)$ by the proof of \cite[Proposition 4.2]{Bre15}). 
We write 
\[
\tau_1 \colon C^{\lp} = L(\mu_{\lambda}) \otimes_E C_c^{\sm} (N(\mathbb{Q}_p), \unr_{\phi}) \to \Pi_s
\]
for the second map in (\ref{eq_gB_eqv_map_factor}). 
Let $\tau_2$ be the composite 
\[
\tau_2 \colon (\pi_R (D) \ - \ C^{\lp}) \hookrightarrow \pi_{R, s} (D) \hookrightarrow \Pi_s. 
\]
Then the image of the difference 
\[
\tau \coloneqq \tau_2 - \tau_1 \colon (\pi_R (D) \ - \ C^{\lp}) \to \Pi_s
\]
lies in $\Pi \subset \Pi_s$ and the map $\tau$ restricts to $\iota$ on $\pi_R (D)$ by the construction. 
Then the map $\tau$ uniquely extends to a $G$-equivariant map $\widetilde{\tau} \colon \pi_{R, s} (D) \to \Pi$. 
The map $\widetilde{\tau}$ is injective since the map $\iota$ is. 
\end{proof}

%おそらく$D^+$のみわかっている状況ではないとあまり意味が無いので没。←やはり書くべきか。
\begin{corollary}
\label{cor_partial_adjunction}
Suppose that $\rho$, $\rho'$ are Hodge--Tate regular crystalline, $\varphi$-generic, and noncritical $n$-dimensional representations of $\Gal_{\mathbb{Q}_p}$ as in Section \ref{subsec_global_settings}. 
Let $D \coloneqq D_{\rig} (\rho)$ and $D' \coloneqq D_{\rig} (\rho')$. 
Then there exists a surjective morphism of $S$-diagrams $S[\Pi(\rho)^{\la}] \twoheadrightarrow \overline{S}[\pi(D')]$ if and only if $\rho \cong \rho'$. 
\end{corollary}

\begin{proof}
%一応BH19 partの議論から行うべきか。
This follows from Theorem \ref{thm_partial_adjunction} and \cite[Throrem 3.5.1]{BD25}. 
\end{proof}

\begin{remark}
In this paper, we only treat the case of locally analytic representations of $B(\mathbb{Q}_p)$ or $\GL_n (\mathbb{Q}_p)$ as in \cite{BD19}, not locally analytic representations of $B(K)$ or $\GL_n (K)$ for a finite extension $K/\mathbb{Q}_p$. 
The reason for this is that the construction and the deduction of the properties of the functor $F_{\alpha_i}$ rely on Amice isomorphism $D^{\la} (\mathbb{Z}_p, E) \cong \mathcal{R}_E^+ = \mathcal{R}_{E, \mathbb{Q}_p}^+$, and such an isomorphism does not exist for a general $K$ (cf.\ \cite{ST02}). 
We expect that a $p$-adic version of multivariable $(\varphi_q, \mathcal{O}_K^{\ast})$-modules (cf.\ \cite{Du25}, \cite{Du26}) will extend the discussion in this paper to general $p$-adic fields $K$. 
%However, in general cases of $K$, it seems 
\end{remark}

\end{document}